\documentclass[11pt,a4paper]{article}
\usepackage[T1]{fontenc}
\usepackage[utf8]{inputenc}
\usepackage{lmodern}
\usepackage[english]{babel}
\usepackage[margin=2.65cm]{geometry}
\usepackage{amsmath,amssymb,amsthm,mathtools}
\usepackage{microtype}
\usepackage{enumitem,booktabs,array}
\usepackage[dvipsnames]{xcolor}
\usepackage{xurl}
\usepackage{hyperref}
\hypersetup{colorlinks=true,linkcolor=MidnightBlue,citecolor=MidnightBlue,urlcolor=MidnightBlue,
 pdftitle={Concentration of positive solutions to the planar Lane--Emden system with two large exponents},
 pdfauthor={Qing Guo and Yixing Pu}}
\setlist[enumerate]{itemsep=3pt,topsep=5pt}
\numberwithin{equation}{section}
\newtheorem{theorem}{Theorem}[section]
\newtheorem{proposition}[theorem]{Proposition}
\newtheorem{lemma}[theorem]{Lemma}
\newtheorem{corollary}[theorem]{Corollary}
\theoremstyle{definition}
\newtheorem{assumption}[theorem]{Assumption}
\newtheorem{remark}[theorem]{Remark}
\newcommand{\R}{\mathbb R}
\newcommand{\Om}{\Omega}
\newcommand{\eps}{\varepsilon}
\newcommand{\dd}{\,\mathrm d}
\newcommand{\x}{\xi}
\newcommand{\K}{\mathcal K}
\newcommand{\Cc}{\mathcal C_k(\Om)}
\newcommand{\Ph}{\Phi_k}
\newcommand{\Acal}{\mathcal A}
\newcommand{\Bcal}{\mathcal B}
\newcommand{\Ucal}{\mathcal U}
\newcommand{\Vcal}{\mathcal V}
\title{Concentration of positive solutions to the planar\\
Lane--Emden system with two large exponents}
\author{Qing Guo\textsuperscript{1}\thanks{Supported by the National Natural Science Foundation of China (Grant No.~12271539).}
  \quad Yixing Pu\textsuperscript{2}\\[0.4em]
  \small\textsuperscript{1}College of Science, Minzu University of China\\
  \small Beijing 100081, China\\
  \small\href{mailto:guoqing0117@163.com}{\texttt{guoqing0117@163.com}}\\[0.4em]
  \small\textsuperscript{2}School of Mathematics and Statistics, and\\
  \small Key Laboratory of Nonlinear Analysis \& Applications\\
  \small (Ministry of Education), Central China Normal University\\
  \small\href{mailto:ypu@ccnu.edu.cn}{\texttt{ypu@ccnu.edu.cn}}}
\date{}
\begin{document}
\maketitle

\begin{abstract}
We consider positive solutions of $-\Delta u=v^p$, $-\Delta v=u^q$
with zero boundary values on a bounded planar domain $\Omega$ as $p,q\to\infty$.
Let $E=\int_\Omega\nabla u\cdot\nabla v$, $P=2pq/(p+q)$ and $m=\min\{p,q\}$.
For all sufficiently large $m$, the least energy $E_{\min}$ satisfies
\[
 c_\Omega\frac{\log m}{m}\le 8\pi e-PE_{\min}\le C_\Omega\frac{\log m}{m},
\]
where $c_\Omega,C_\Omega>0$ depend only on $\Omega$.
If $PE$ stays bounded, $Pu^{q+1}\,dx$ and $Pv^{p+1}\,dx$ converge along
a subsequence to the same finite sum of point masses, each at least $8\pi e$.
If $\limsup PE<16\pi e$, there is a single concentration point.
It is a critical point of the Robin function and is a global minimum
when $E-E_{\min}=o(P^{-2})$.

When $q/p$ stays in a compact subinterval of $(0,\infty)$ and the boundary
is of class $C^{2,\alpha}$, each peak of a sequence with bounded $PE$
carries exactly $8\pi e$.
The limiting peak locations form a critical configuration of the Kirchhoff--Routh
function. At each nondegenerate critical configuration we construct a branch
of solutions. Every sequence with bounded $PE$ concentrating there eventually
agrees with this branch at the same exponents. To identify the solutions,
we compare the rescaled components at each peak with the radial solution
having the same exponents and central values.
On simply connected domains the energy bound holds for all positive
solutions with comparable exponents.
\end{abstract}

\section{Introduction and main results}\label{sec:intro}
Let $\Omega\subset\mathbb R^2$ be a bounded connected domain of class
$C^2$. We consider positive solutions of
\begin{equation}\label{eq:LE}
\begin{cases}
 -\Delta u=v^p,\quad -\Delta v=u^q&\text{in }\Omega,\\
 u,v>0&\text{in }\Omega,\\
 u=v=0&\text{on }\partial\Omega,
\end{cases}
\end{equation}
as $p,q\to\infty$. We study where the two components concentrate when
the exponents grow at different rates, and under what conditions the
limiting peak locations determine the solution at the given exponents.

Integration by parts gives
\begin{equation}\label{eq:intro-common-energy}
 E(u,v)=\int_\Omega\nabla u\cdot\nabla v
       =\int_\Omega u^{q+1}=\int_\Omega v^{p+1}.
\end{equation}
We call $P_{p,q}E(u,v)$ the normalized energy, where
\begin{equation}\label{eq:intro-harmonic-exponent}
 P_{p,q}=\frac{2pq}{p+q}.
\end{equation}
\subsection{Related results}
When $p=q$, testing the difference equation by $u-v$ gives $u=v$.
For the scalar problem, Ren--Wei~\cite{RW1994,RW1996} proved concentration
of least-energy solutions. Esposito--Musso--Pistoia~\cite{EMP} constructed
solutions with several peaks at prescribed nondegenerate configurations.
The energy carried by each peak and the asymptotic profile were determined
in~\cite{DIP,DMGIP,Thizy}. For uniform bounds and uniqueness on convex
domains see~\cite{KSscalar,DMGIPunique}.
Grossi--Ianni--Luo--Yan~\cite{GILY} used local Pohozaev identities and
refined peak estimates to prove local uniqueness for a single peak.
Ianni--Luo--Yan~\cite{ILY} proved local uniqueness for several peaks
at a nondegenerate configuration and computed the Morse index.

For the system, Chen--Li--Zou~\cite{CLZ1} proved energy quantization
and the balance equations when $|q-p|$ and $pE$ are bounded.
They also obtained sharp multi-peak expansions and proved nondegeneracy
and local uniqueness for a single peak at a nondegenerate Robin critical
point~\cite{CLZ2}. We allow $q/p$ to approach any positive constant.
This includes $q/p\to1$ with $|q-p|\to\infty$. For concentration near
a finite point of the critical hyperbola in higher dimensions
see~\cite{Guerra,ChoiKim,KimPistoia}.

Kamburov--Sirakov~\cite{KS} obtained uniform bounds on both components
for comparable exponents and an energy bound on star-shaped domains.
On the disk they found logarithmic growth of one maximum with the other
exponent fixed. Fixed-exponent limits are also studied in~\cite{AST2025}.
In Appendix~\ref{sec:disk-all-paths} we show that the larger maximum on
the disk can be unbounded even when both exponents diverge. For
$q/p\to\infty$ its behavior depends on $(\log q)/p$.

\subsection{Concentration without a restriction on the exponent ratio}
Let $G$ be the Dirichlet Green function of $-\Delta$ on $\Omega$ and
$R$ its Robin function, with the convention
\begin{equation}\label{eq:green}
 G(x,\xi)=\frac1{2\pi}\log\frac1{|x-\xi|}-H(x,\xi),\qquad
 R(\xi)=H(\xi,\xi).
\end{equation}
Write $E_{\min}(p,q)$ for the infimum of $E$ over the positive solutions
of~\eqref{eq:LE}. At a solution the Hamiltonian defined in Subsection~\ref{sec:relative-morse} equals
$(1-(p+1)^{-1}-(q+1)^{-1})E$, so it has the same minimizers.
We write $\delta_\xi$ for the unit point mass at $\xi$. Weak convergence
in the space $\mathcal M(\overline\Omega)$ of finite measures on
$\overline\Omega$ is tested against continuous functions on $\overline\Omega$.
We use $A\Subset B$ when $\overline A$ is compact and contained in $B$.

\begin{theorem}\label{thm:general-energy-main}
For all $p,q\ge2$, a positive solution attains $E_{\min}(p,q)$.
There are constants $0<c_\Omega<C_\Omega$ such that, for
$m=\min\{p,q\}$ sufficiently large,
\begin{equation}\label{eq:intro-energy-rate}
 c_\Omega\frac{\log m}{m}
 \le 8\pi e-P_{p,q}E_{\min}(p,q)
 \le C_\Omega\frac{\log m}{m}.
\end{equation}
Let $(u_n,v_n)$ be positive solutions with $p_n,q_n\to\infty$.
Put $P_n=P_{p_n,q_n}$, $E_n=E(u_n,v_n)$ and
$E_{\min,n}=E_{\min}(p_n,q_n)$. If $\sup_n P_nE_n<\infty$, then,
after passage to a subsequence, there are $k\ge1$ distinct points
$\xi_1,\ldots,\xi_k$ in a compact set $K_\Omega\subset\Omega$
depending only on $\Omega$, and numbers $\theta_i\ge8\pi e$, such that,
as measures on $\overline\Omega$,
\[
 P_nu_n^{q_n+1}\dd x,\quad P_nv_n^{p_n+1}\dd x
 \ \rightharpoonup\ \sum_{i=1}^k\theta_i\delta_{\xi_i}.
\]
If $\limsup_{n\to\infty}P_nE_n<16\pi e$, there is just one point
$\xi$, and $\nabla R(\xi)=0$.
If $E_n-E_{\min,n}=o(P_n^{-2})$, every such concentration point
is a global minimum of $R$. In particular, this holds for least-energy
solutions whenever both exponents tend to infinity.
\end{theorem}

\begin{remark}\label{rem:intro-single-peak-profile}
Suppose $P_nE_n\to8\pi e$, and let $\xi$ be the concentration point on the
subsequence given by Theorem~\ref{thm:general-energy-main}. Then
\begin{equation}\label{eq:intro-general-single-concentration}
 P_nu_n^{q_n+1}\dd x,\quad P_nv_n^{p_n+1}\dd x
 \ \rightharpoonup\ 8\pi e\delta_\xi.
\end{equation}
Set $\alpha_n=\int_\Omega v_n^{p_n}\dd x$ and
$\beta_n=\int_\Omega u_n^{q_n}\dd x$.
Along the same subsequence,
\[
 \frac{u_n}{\alpha_n},\quad\frac{v_n}{\beta_n}
 \ \longrightarrow\ G(\cdot,\xi)
 \quad\text{in } C^1_{\mathrm{loc}}(\overline\Omega\setminus\{\xi\}),
 \qquad \frac{\alpha_n\beta_n}{E_n^2}\longrightarrow e^{-1}.
\]
\end{remark}
To estimate $E_{\min}$ we use the norm of the inverse Dirichlet Laplacian
from $L^{(p+1)/p}$ to $L^{q+1}$. Its logarithmic kernel gives the
bounds in~\eqref{eq:intro-energy-rate}. To locate a least-energy peak,
we transport both sources by an area-preserving map that translates a
neighborhood of the peak. The logarithmic singularities then cancel in
the energy comparison, leaving the difference of the two Robin values.

\subsection{Solutions concentrating at a prescribed configuration}
To construct solutions with prescribed limiting peak locations, we assume
that $\partial\Omega$ is of class $C^{2,\alpha_0}$ for some
$0<\alpha_0<1$ and that
\begin{equation}\label{eq:ratio-range}
 q=\kappa p,\qquad
 \kappa\in I=[\kappa_-,\kappa_+],\qquad
 0<\kappa_-\le\kappa_+<\infty,\qquad p\to\infty.
\end{equation}
All estimates are uniform for $\kappa\in I$. In boundary estimates
we fix $0<\alpha<\alpha_0$.

The limiting profiles solve
\begin{equation}\label{eq:entire-intro}
 -\Delta U=e^V,\qquad-\Delta V=e^U\quad\text{in }\mathbb R^2,
 \qquad\int_{\mathbb R^2}(e^U+e^V)<\infty.
\end{equation}
We write $(U_s,V_s)$ for the solution radial about the origin with
$U_s(0)=s$ and $V_s(0)=0$. For each $\kappa>0$ there is a unique
central value $s_\kappa$ for which the solution has finite mass and
\begin{equation}\label{eq:profile-normalization}
 \frac{\int_{\R^2}e^{V_{s_\kappa}}}{\int_{\R^2}e^{U_{s_\kappa}}}=\kappa.
\end{equation}
The profiles depend smoothly on $\kappa$. Every bounded solution of the linearized system at this pair is a linear
combination of the derivatives with respect to translations and dilation \cite{CSW,LZprofile,LZkernel}. Write
\begin{align}
 a_\kappa&=\frac1{2\pi}\int_{\R^2}e^{V_{s_\kappa}}=2(1+\kappa),&
 b_\kappa&=\frac1{2\pi}\int_{\R^2}e^{U_{s_\kappa}}=2(1+\kappa^{-1}),\label{eq:ab-intro}\\
 \lambda_\kappa&=\frac1{b_\kappa}=\frac{\kappa}{2(1+\kappa)},&
 A_\kappa&=e^{1/(1+\kappa)},\qquad B_\kappa=e^{\kappa/(1+\kappa)}.\label{eq:constants-intro}
\end{align}
Thus $A_\kappa B_\kappa=e$. The two profiles coincide precisely at
$\kappa=1$, where
\begin{equation}\label{eq:scalar-W}
 s_1=0,\qquad U_0=V_0=W,\qquad W(y)=-2\log\left(1+\frac{|y|^2}{8}\right),
 \qquad a_1=b_1=4.
\end{equation}
For $\kappa\ne1$ the two logarithmic slopes $a_\kappa,b_\kappa$ differ.
To match both components to the Green function, we vary the common scale
and the central value of the first radial component. We keep $p,q$ finite
in this calculation because the logarithm of the scale has order $p$.
An error of order $1/p$ in a source mass would contribute a term of order
one to the matching equations.

Fix $k\ge1$. For an ordered configuration
\begin{equation}\label{eq:configuration}
 \x=(\xi_1,\ldots,\xi_k)\in\Cc
 =\{(\xi_1,\ldots,\xi_k)\in\Om^k:\xi_i\ne\xi_j\text{ for }i\ne j\},
\end{equation}
we define the Kirchhoff--Routh function $\Ph$ by
\begin{equation}\label{eq:Phi}
 \varphi_i(\x)=R(\xi_i)-\sum_{j\ne i}G(\xi_i,\xi_j),\qquad
 \Ph(\x)=\sum_{i=1}^k\varphi_i(\x).
\end{equation}
Each pair occurs twice in $\Ph$, so
\begin{equation}\label{eq:Phi-gradient}
 \nabla_{\xi_i}\Ph(\x)=\nabla R(\xi_i)-2\sum_{j\ne i}\nabla_xG(\xi_i,\xi_j).
\end{equation}
A nondegenerate critical configuration $\x^*=(\xi_1^*,\ldots,\xi_k^*)$
satisfies
\begin{equation}\label{eq:nondegenerate-configuration}
 \nabla\Ph(\x^*)=0,\qquad \det D^2\Ph(\x^*)\ne0.
\end{equation}
Take $\rho>0$ sufficiently small that the closed balls
$\overline B_{2\rho}(\xi_i^*)$ lie in $\Omega$ and are pairwise disjoint.
We label a peak by the ball $B_\rho(\xi_i^*)$ containing it.
For the solutions constructed below, $\xi_i$ is the center and $\xi_i^*$
its limiting concentration point. The \emph{peak points} $x_i^u,x_i^v$
are the local maximum points of the two components in this ball and may
differ from $\xi_i$. We use \emph{core} for a ball around a single peak
or for its image in rescaled coordinates.

\begin{theorem}\label{thm:construction}
Let $\x^*$ satisfy~\eqref{eq:nondegenerate-configuration}. For every
sufficiently large $p$ and every $\kappa\in I$, problem~\eqref{eq:LE}
has a positive solution $(u_{p,\kappa},v_{p,\kappa})$ with centers
$\x_{p,\kappa}=(\xi_1,\ldots,\xi_k)$ tending uniformly to $\x^*$.
There are scales $\delta_i>0$ and amplitudes $A_i,B_i>0$ satisfying
\begin{equation}\label{eq:exact-prefactors-intro}
 \delta_i^2\frac{q B_i^p}{A_i}=1,\qquad
 \delta_i^2\frac{p A_i^q}{B_i}=1,
\end{equation}
\begin{equation}\label{eq:coarse-scale}
 \log\frac1{\delta_i}=p\lambda_\kappa+O(1),\qquad
 A_i=A_\kappa+o(1),\quad B_i=B_\kappa+o(1).
\end{equation}
In $C^2$ on each fixed ball of $\R^2$,
\begin{equation}\label{eq:inner-main}
\begin{aligned}
 q\left(\frac{u_{p,\kappa}(\xi_i+\delta_i y)}{A_i}-1\right)&=U_{s_\kappa}(y)+O(p^{-1}),\\
 p\left(\frac{v_{p,\kappa}(\xi_i+\delta_i y)}{B_i}-1\right)&=V_{s_\kappa}(y)+O(p^{-1}).
\end{aligned}
\end{equation}
In $B_\rho(\xi_i^*)$ the maximum values of the components are
$A_\kappa[1-(\log p)/q+O(p^{-1})]$ and
$B_\kappa[1-(\log p)/p+O(p^{-1})]$, respectively.

Along every sequence with $\kappa\to\kappa_0\in I$,
\begin{align}
 pu_{p,\kappa}&\longrightarrow 2\pi b_{\kappa_0}A_{\kappa_0}\sum_{i=1}^kG(\cdot,\xi_i^*),\label{eq:outer-main-u}\\
 pv_{p,\kappa}&\longrightarrow 2\pi b_{\kappa_0}B_{\kappa_0}\sum_{i=1}^kG(\cdot,\xi_i^*)\label{eq:outer-main-v}
\end{align}
in $C^1_{\mathrm{loc}}(\overline\Om\setminus\{\xi_1^*,\ldots,\xi_k^*\})$, and
\begin{equation}\label{eq:energy-main}
 pv_{p,\kappa}^{p+1}\dd x,\quad pu_{p,\kappa}^{q+1}\dd x
 \ \rightharpoonup\ 2\pi e b_{\kappa_0}\sum_{i=1}^k\delta_{\xi_i^*}
\end{equation}
as measures on $\overline\Omega$. In particular,
\begin{equation}\label{eq:energy-total}
 p\int_\Om\nabla u_{p,\kappa}\cdot\nabla v_{p,\kappa}
 =p\int_\Om v_{p,\kappa}^{p+1}
 =p\int_\Om u_{p,\kappa}^{q+1}
 \longrightarrow 2\pi e b_{\kappa_0}k.
\end{equation}
\end{theorem}

The same existence and asymptotic conclusions hold if $\x^*$ is the only
critical point in the closure of a neighborhood $\mathcal O$ compactly
contained in $\Cc$ and the local Brouwer degree
$\deg(\nabla\Phi_k,\mathcal O,0)$ is nonzero.
The mass identities~\eqref{eq:ab-intro} also hold at any peak normalized
by~\eqref{eq:exact-prefactors-intro} whose rescaled components converge
locally, provided both rescaled sources are tight in the sense
of~\eqref{eq:log-tightness} and the averages of $u/A$ and $v/B$ on a
fixed circle about the center tend to zero. See Theorem~\ref{thm:necessary}.

To describe the positions for a nondegenerate configuration, put
$H_*=D^2\Ph(\x^*)$ and
\[
 \mathcal S_i(\x)=\sum_{j\ne i}
      (\varphi_j(\x)-\varphi_i(\x))\nabla_xG(\xi_i,\xi_j),
 \qquad \mathcal S=(\mathcal S_1,\ldots,\mathcal S_k).
\]
Let $D$ be the Dirichlet Laplacian $-\Delta$ on $\Omega$, and put $a=qu^{q-1}$,
$b=pv^{p-1}$. Let $\mathsf S(\phi,\psi)=(\psi,\phi)$ exchange the two
components. The linearized operator and the Hamiltonian Hessian are
\begin{equation}\label{eq:ordered-linearization-hessian}
 \mathcal L=\begin{pmatrix}D&-b\\-a&D\end{pmatrix},
 \qquad
 \mathcal H=\mathsf S\mathcal L=\begin{pmatrix}-a&D\\D&-b\end{pmatrix}.
\end{equation}
We call a solution nondegenerate if $\mathcal L(\phi,\psi)=0$ with
$\phi=\psi=0$ on $\partial\Omega$ has only the zero solution. Since
$\mathcal L$ need not be selfadjoint, we use translation modes with the
two components exchanged when testing the projected equations. We write
$\|\cdot\|_\infty$ for the supremum norm on $\Omega$ unless another
domain is specified.

\begin{theorem}\label{thm:main-properties}
Suppose $\x^*$ satisfies~\eqref{eq:nondegenerate-configuration}.
For all sufficiently large $p$ and all $\kappa\in I$, the solution
$(u_{p,\kappa},v_{p,\kappa})$ of Theorem~\ref{thm:construction}
is nondegenerate. There is a constant $c>0$, independent of $p$ and
$\kappa$, such that this is the only positive solution at these exponents
in the neighborhood
\[
 \|u-u_{p,\kappa}\|_\infty+\|v-v_{p,\kappa}\|_\infty\le cp^{-2}.
\]
Its centers satisfy
\begin{equation}\label{eq:center-correction-main}
 \x_{p,\kappa}=\x^*
 +\frac{4\pi(1+\kappa^{-1})}{p}H_*^{-1}\mathcal S(\x^*)
 +O(p^{-2}).
\end{equation}
The same expansion holds for each component's vector of local maximum
points, ordered by the balls $B_\rho(\xi_i^*)$. When $k=1$, the center
and both maximum points lie within $Cpe^{-cp}$ of $\xi_1^*$ for some
$C,c>0$ independent of $\kappa$.
\end{theorem}

\subsection{Solutions with bounded normalized energy}
For comparable exponents and bounded normalized energy, rescaling at a
peak gives convergence on fixed balls. To control the source mass outside
these balls, we use a local Pohozaev identity. It shows that the limiting
profile accounts for the full mass of both sources at the peak. We then
compare the rescaled solution with the radial solution having the same
central values at the same exponents. After matching the scales, the
projected radial profiles approximate the given solution to $o(p^{-2})$
in the supremum norm.

For fixed $p,q$ and ordered centers $\x$, the construction gives a pair
$z_{\x}=\mathcal Z_{\x}+w_{\x}$. Here $\mathcal Z_{\x}$ is the sum of the
Dirichlet projections of the radial profiles centered at $\xi_1,\ldots,\xi_k$,
and $w_{\x}$ is the correction from Subsection~\ref{sec:nonlinear}.
In~\eqref{eq:projected-nonlinear} the $2k$ translation terms have coefficients
$c_{i\ell}(\x)$. The reduced equations $c_{i\ell}(\x)=0$ select precisely
the centers for which $z_{\x}$ solves~\eqref{eq:LE}.

\begin{theorem}\label{thm:multicore-identification}
Let $\partial\Omega$ be of class $C^{2,\alpha_0}$, $0<\alpha_0<1$.
Let $(u_n,v_n)$ be positive solutions with $p_n,q_n\to\infty$ and
$\kappa_n=q_n/p_n$ in a fixed compact interval $I\Subset(0,\infty)$.
Assume that
\begin{equation}\label{eq:bounded-normalized-energy}
 \sup_n P_n E_n<\infty.
\end{equation}
Every subsequence has a further subsequence with $k\ge1$ distinct
limiting points $\x^*=(\xi_1^*,\ldots,\xi_k^*)\in\Cc$ such that
\begin{equation}\label{eq:bounded-energy-quantization}
 \begin{gathered}
 P_nu_n^{q_n+1}\dd x,\quad P_nv_n^{p_n+1}\dd x
 \ \rightharpoonup\ 8\pi e\sum_{i=1}^k\delta_{\xi_i^*}
 \quad\text{in }\mathcal M(\overline\Omega),\\
 \nabla\Phi_k(\x^*)=0.
 \end{gathered}
\end{equation}
The energy on this subsequence satisfies
\begin{equation}\label{eq:quantized-energy-correction}
 \frac{P_n E_n}{8\pi e k}
 =1-\frac{2\log P_n}{P_n}+O(P_n^{-1}).
\end{equation}
Fix the order of the limiting points. For all sufficiently large $n$
on this subsequence there is a unique $\x_n$ in a fixed neighborhood
of $\x^*$ such that
$(u_n,v_n)=z_{\x_n}$ at $(p_n,q_n)$. These centers solve the reduced
equations and $\x_n\to\x^*$. If $D^2\Phi_k(\x^*)$ is invertible, then
\[
 (u_n,v_n)=(u_{p_n,\kappa_n},v_{p_n,\kappa_n})
\]
for all sufficiently large $n$ on the subsequence, where the pair on
the right is the branch constructed at $\x^*$ in
Theorem~\ref{thm:construction}.
\end{theorem}

Since $P_nE_{\min,n}\to8\pi e$, the condition $E_n/E_{\min,n}\to k_0$
for an integer $k_0\ge1$ gives $P_nE_n\to8\pi e k_0$. Every concentrating
subsequence then has $k_0$ peaks, and~\eqref{eq:quantized-energy-correction}
holds along the full sequence with $k=k_0$. The weaker condition
$\limsup E_n/E_{\min,n}<k_0+1$ allows at most $k_0$ peaks.
Along a subsequence concentrating at $\x^*$, the next energy term is
\[
 P_n^2(E_n-kE_{\min,n})
 \longrightarrow64\pi^2e\bigl(\Phi_k(\x^*)-k\min_\Omega R\bigr).
\]
Suppose this limit holds along the full sequence. If $\x^*$ is
nondegenerate and is the only critical configuration with this value
of $\Phi_k$, up to permutation, then $(u_n,v_n)$ belongs to the branch
at $\x^*$ for all sufficiently large $n$.

At a degenerate configuration the scale and peak-height expansions still
hold at $\x_n$. Two sequences concentrating there at the same exponents
eventually coincide if the reduced equations have a unique zero nearby
for all large $n$. On an annulus, for example, rotations of a single-peak
least-energy solution give a whole circle of reduced zeros.

On a simply connected domain the bound
\eqref{eq:bounded-normalized-energy} holds for every sequence of positive
solutions with comparable exponents.

\begin{corollary}\label{cor:branch-separation}
Let $(u_{p,\kappa},v_{p,\kappa})$ be the branch of
Theorem~\ref{thm:construction} at a nondegenerate critical configuration.
Fix $0<d<1$. For all sufficiently large $p$, uniformly for $\kappa\in I$,
any positive solution $(\widetilde u,\widetilde v)$ at the same
exponents satisfying
\begin{equation}\label{eq:one-component-isolation}
 \min\{\|\widetilde u-u_{p,\kappa}\|_\infty,\,
         \|\widetilde v-v_{p,\kappa}\|_\infty\}\le d
\end{equation}
equals $(u_{p,\kappa},v_{p,\kappa})$.

If $(\widetilde u,\widetilde v)$ differs from the branch at each pair
of exponents along a sequence $p\to\infty$ and
$P_{p,q}E(\widetilde u,\widetilde v)$ stays bounded, then
\begin{equation}\label{eq:branch-peak-separation}
 \|\widetilde u-u_{p,\kappa}\|_\infty=A_\kappa+o(1),\qquad
 \|\widetilde v-v_{p,\kappa}\|_\infty=B_\kappa+o(1).
\end{equation}
\end{corollary}

The distances in~\eqref{eq:branch-peak-separation} come from a peak
present in only one of the two limiting configurations. Near that peak
the other solution tends uniformly to zero.

For least-energy solutions, Theorem~\ref{thm:general-energy-main}
locates the peak at a global minimum of $R$. If all these minima are
nondegenerate, they form a finite set $\{\xi_1^{\min},\ldots,\xi_\ell^{\min}\}$. Write
$z_{p,\kappa}^{\,j}$ for the single-peak solution at $\xi_j^{\min}$.

\begin{corollary}\label{thm:groundstate-branches-main}
Let $\Omega$ and $I$ be as in Theorem~\ref{thm:multicore-identification},
and suppose all global minima of $R$ are nondegenerate. For all sufficiently
large $p$, uniformly for $\kappa=q/p\in I$, the positive least-energy
solutions are exactly
\begin{equation}\label{eq:groundstate-finite-selection}
 \left\{z_{p,\kappa}^{\,j}:1\le j\le\ell,\quad
 E(z_{p,\kappa}^{\,j})=\min_{1\le h\le\ell}E(z_{p,\kappa}^{\,h})\right\}.
\end{equation}
Each is nondegenerate and has relative Morse index one.
In particular, if $R$ has a unique nondegenerate global minimum, the positive
least-energy solution is unique.
\end{corollary}

If $\Omega$ is also convex, it admits just one positive solution for all
sufficiently large $p$, uniformly for $\kappa\in I$, and this solution
is nondegenerate. Indeed, convexity gives simple connectivity, hence the
energy bound. The Robin function has a unique nondegenerate critical
point and $\Phi_k$ has no critical configuration for $k\ge2$
\cite[Lemmas~7.2--7.3]{CLZ2}. Theorem~\ref{thm:multicore-identification}
therefore applies to every sequence of positive solutions.

\subsection{Relative Morse index}
Let $X_n$ be the span of the first $n$ Dirichlet eigenfunctions of $D$,
and let $\mathfrak h$ denote the quadratic form of $\mathcal H$ in
\eqref{eq:ordered-linearization-hessian}. On $X_n\times X_n$ the free
Hessian has $n$ negative directions, corresponding to pairs $(f,-f)$.
For a nondegenerate solution we use the relative index
\[
 m_{\rm rel}(u,v)=\lim_{n\to\infty}
     \bigl[n_-(\mathfrak h|_{X_n\times X_n})-n\bigr],
\]
where $n_-$ counts strictly negative eigenvalues with multiplicity.
For the variational setting see~\cite{BMR2012,BMT2014}.
To compute this limit, write $s=(f+g)/\sqrt2$, $t=(f-g)/\sqrt2$,
$c=(a+b)/2$ and $d=(a-b)/2$, with $a,b$ as in~\eqref{eq:ordered-linearization-hessian}.
In these variables the $t$ block is $-(D+c)$. Completing the square
in $t$ leaves the scalar quadratic form
\[
 \mathcal Q(s)=\int_\Omega (|\nabla s|^2-cs^2)
       +\big\langle d\,s,(D+c)^{-1}(d\,s)\big\rangle_{L^2(\Omega)}.
\]
The form $\mathcal Q$ has finite negative index. Its kernel is isomorphic
to the kernel of the linearized system. When the solution is nondegenerate,
the limit defining $m_{\rm rel}$ stabilizes at $n_-(\mathcal Q)$.

\begin{theorem}\label{thm:relative-index-main}
\begin{enumerate}[label=\textup{(\roman*)}]
\item Let $p,q\ge2$ and let $(u,v)$ be a positive least-energy solution on a bounded
$C^2$ domain $\Omega\subset\mathbb R^2$. Then $n_-(\mathcal Q)=1$.
If $(u,v)$ is nondegenerate, $m_{\rm rel}(u,v)=1$.
\item Suppose that $\partial\Omega$ is smooth and $\x^*$ is a nondegenerate
critical point of $\Ph$. For all sufficiently large $p$, uniformly for
$\kappa=q/p\in I$, the $k$-peak solution of Theorem~\ref{thm:construction}
concentrating at $\x^*$ satisfies
\begin{equation}\label{eq:constructed-relative-index}
 m_{\rm rel}(u_{p,\kappa},v_{p,\kappa})=k+n_-(D^2\Ph(\x^*)).
\end{equation}
\end{enumerate}
\end{theorem}

At a least-energy solution, the second variation of the Green quotient on
a subspace of codimension one gives $n_-(\mathcal Q)=1$. For the
multi-peak formula, fix $p$ and vary the exponent ratio along the branch
from $\kappa$ to $1$. Theorem~\ref{thm:main-properties} gives
nondegeneracy throughout this interval, so the index stays constant.
At $\kappa=1$ the components coincide and the scalar index formula of
Ianni--Luo--Yan~\cite[Theorem~1.1]{ILY} applies. By
Theorem~\ref{thm:multicore-identification}, the same formula holds along
every bounded-energy subsequence concentrating at a nondegenerate
configuration, for all sufficiently large indices.

Section~\ref{sec:all-paths-energy} proves Theorem~\ref{thm:general-energy-main}
by estimating the least energy and locating the concentration points for
arbitrary exponent ratios. For comparable exponents, we match the radial
profiles to the Green function in Section~\ref{sec:entire} and construct
the solutions of Theorem~\ref{thm:construction} in
Section~\ref{sec:construction-proof}. Section~\ref{sec:transport} proves
nondegeneracy and local uniqueness, classifies solutions with bounded
normalized energy, and computes the relative Morse index.
Subsection~\ref{sec:asymptotics} gives the expansions for peak locations and
heights used in Theorems~\ref{thm:construction} and~\ref{thm:main-properties}.
Appendix~\ref{sec:necessary} gives the local matching relations on a common
scale. As $q/p$ tends to zero or infinity, Appendix~\ref{sec:endpoint-profiles}
describes the radial profiles and Appendix~\ref{sec:disk-all-paths} determines
the peak heights on the disk.

\section{Least energy and concentration for general exponent ratios}
\label{sec:all-paths-energy}

The norm of the Green operator gives the asymptotic value of the least
energy. Applied on small balls, the same estimate bounds the energy
at each concentration point from below.

\subsection{Comparison of the components and bounds on their maxima}
\label{sec:pde-peak-necessary}

We use $t_+=\max\{t,0\}$ for $t\in\mathbb R$ and
$\log_+t=\max\{\log t,0\}$ for $t>0$.
Let $(u,v)$ be any positive classical solution of~\eqref{eq:LE}.
Write
\[
 M=\|u\|_\infty,\qquad N=\|v\|_\infty.
\]
Let $\tau_\Om$ solve $-\Delta\tau_\Om=1$ in $\Om$,
$\tau_\Om=0$ on $\partial\Om$, and put
$T_\Om=\|\tau_\Om\|_\infty>0$.
The comparison below holds in any dimension.

\begin{lemma}
\label{lem:pde-peak-comparison}
Suppose $q\geq p>1$, and set $r=(q+1)/(p+1)\geq1$. Then
\begin{equation}\label{eq:pde-pointwise-sandwich}
 r^{-1/(p+1)}u^r\leq v\leq M^{r-1}u
       \quad\hbox{in }\Om.
\end{equation}
Consequently,
\begin{equation}\label{eq:pde-max-sandwich}
 N^{p+1}\leq M^{q+1}\leq rN^{p+1},
\end{equation}
or equivalently
\begin{equation}\label{eq:pde-log-balance-ordered}
 0\leq(q+1)\log M-(p+1)\log N\leq\log r.
\end{equation}
For arbitrary $p,q>1$, one has
\begin{equation}\label{eq:pde-log-balance-general}
 \left|(q+1)\log M-(p+1)\log N\right|
       \leq\left|\log\frac{q+1}{p+1}\right|,
\end{equation}
and the expression inside the absolute value on the left has the
same sign as $q-p$, or is zero. Finally,
\begin{equation}\label{eq:pde-torsion-peak-lower}
 M\geq T_\Om^{-(p+1)/(pq-1)},\qquad
 N\geq T_\Om^{-(q+1)/(pq-1)}.
\end{equation}
\end{lemma}

\begin{proof}
Let $\ell=r^{-1/(p+1)}$ and $w=v-\ell u^r$.
At every interior point where $w<0$,
\begin{align*}
 -\Delta w
 &=u^q-\ell r u^{r-1}v^p
                  +\ell r(r-1)u^{r-2}|\nabla u|^2\\
 &>u^q-\ell^{p+1}r u^{r-1+rp}=0.
\end{align*}
Here $r(p+1)-1=q$ and $\ell^{p+1}r=1$.
Since $w=0$ on $\partial\Om$, a negative minimum would be attained
at an interior point and contradict the displayed inequality.
This proves $v\geq\ell u^r$, including for $1<r<2$, since all
derivatives of $u^r$ in the argument are taken where $u>0$.

For the upper comparison put $C=M^{r-1}$ and $h=v-Cu$.
Where $h>0$,
\[
 -\Delta h=u^q-Cv^p
       <u^p\big(M^{q-p}-C^{p+1}\big)=0,
\]
because $u\leq M$, $q\geq p$, and
$C^{p+1}=M^{q-p}$. The same maximum-principle argument gives
$v\leq Cu$. Taking maxima in these two pointwise inequalities
proves~\eqref{eq:pde-max-sandwich} and
\eqref{eq:pde-log-balance-ordered}. Exchanging the components and
the two exponents proves~\eqref{eq:pde-log-balance-general} with
the asserted sign.

Comparison with the torsion function gives
$u\leq N^p\tau_\Om$ and $v\leq M^q\tau_\Om$.
Thus $M\leq T_\Om N^p$ and $N\leq T_\Om M^q$.
Substitution yields
$M\leq T_\Om^{p+1}M^{pq}$ and
$N\leq T_\Om^{q+1}N^{pq}$, which prove
\eqref{eq:pde-torsion-peak-lower}.
\end{proof}

In particular, if $M$ and $N$ stay in a fixed compact subinterval of $(1,\infty)$,
then $p$ and $q$ are comparable. Indeed, for $q\ge p$,
\eqref{eq:pde-log-balance-ordered} gives
$\log M\le r^{-1}\log N+(\log r)/(q+1)$, which rules out $r\to\infty$.
Interchanging the components gives the other bound.

We use the energy identity~\eqref{eq:intro-common-energy} to estimate
both maxima.

\begin{proposition}\label{prop:pde-energy-maximum-growth}
Let $\Om\subset\R^2$ be a fixed bounded $C^2$ domain, and fix
$E_0>0$. For $q\geq p\geq2$, suppose that a positive solution satisfies
\begin{equation}\label{eq:pde-normalized-energy-hypothesis}
 pE(u,v)\leq E_0.
\end{equation}
There is a constant $C=C(\Om,E_0)$, independent of $p,q$, such that
\begin{equation}\label{eq:pde-energy-maximum-bounds}
 M\leq C,\qquad
 N\leq C\left(1+\frac{1}{p}\log\frac{q+1}{p+1}\right).
\end{equation}
Consequently, along a sequence with $p,q\to\infty$ and this energy
bound, $q/p\to\infty$ implies $M\to1$. If $N\to\infty$, it is
necessary that
\begin{equation}\label{eq:pde-energy-blowup-necessary}
 \frac{1}{p}\log\frac{q+1}{p+1}\longrightarrow\infty.
\end{equation}
In particular, a bound $\log((q+1)/(p+1))=O(p)$ gives uniform
boundedness of both components under
\eqref{eq:pde-normalized-energy-hypothesis}.
\end{proposition}

\begin{proof}
Choose $D_\Omega>\max\{1,\operatorname{diam}\Om\}$. The planar Green
function satisfies
\begin{equation}\label{eq:pde-log-green-upper}
 0\leq G(x,y)\leq\frac{1}{2\pi}\log\frac{D_\Omega}{|x-y|}.
\end{equation}
The difference between the right side and $G$ is harmonic and has
nonnegative boundary data. Integration in polar coordinates gives
$\sup_x\|G(x,\cdot)\|_{L^s(\Om)}\leq C_\Om s$ for $s\geq2$.
H\"older's inequality and the equation for $u$ yield
\[
 M\leq C_\Om(p+1)E(u,v)^{p/(p+1)}
       \leq C_\Om(p+1)(E_0/p)^{p/(p+1)}\leq C.
\]

For the second component set $f=u^q$, $M_f=\int_\Om f$, and
$L=\|f\|_\infty=M^q$. By H\"older's inequality,
\begin{equation}\label{eq:pde-source-mass-energy}
 M_f\leq |\Om|^{1/(q+1)}(E_0/p)^{q/(q+1)}\leq C/p,
\end{equation}
where $q\geq p\geq2$ makes the last constant uniform.
The logarithmic kernel also gives the estimate
\begin{equation}\label{eq:pde-logarithmic-potential-estimate}
 \left\|\int_\Om G(\cdot,y)f(y)\dd y\right\|_\infty
       \leq\frac{M_f}{4\pi}\left(1+\log\frac{\pi D_\Omega^2 L}{M_f}\right).
\end{equation}
For every $x\in\Om$, the layer-cake formula gives
\[
 \int_\Om\log\frac{D_\Omega}{|x-y|}f(y)\dd y
 \leq\int_0^\infty\min\{M_f,\pi D_\Omega^2Le^{-2t}\}\dd t
 =\frac{M_f}{2}\left(1+\log\frac{\pi D_\Omega^2L}{M_f}\right).
\]
Here $\pi D_\Omega^2L\geq M_f$, since $\Om\subset B_{D_\Omega}(x)$.
This proves~\eqref{eq:pde-logarithmic-potential-estimate}.

Apply it to $v$. By~\eqref{eq:pde-source-mass-energy},
$M_f\leq C/p\leq C/2$, and $M_f\log_+(1/M_f)\leq e^{-1}$.
It follows that
\[
 N\leq C\frac{q}{p}\log_+M+C.
\]
Let $r=(q+1)/(p+1)$.
Lemma~\ref{lem:pde-peak-comparison} implies
\[
 \log_+M\leq\frac{p+1}{q+1}\log_+N+\frac{\log r}{q+1}.
\]
Consequently,
\[
 N\leq C\log_+N+C\left(1+\frac{\log r}{p}\right).
\]
Using $C\log_+t\leq t/2+C'$ for $t>0$ proves the asserted bound
for $N$.

If $r\to\infty$ while $p\to\infty$, this bound and the logarithmic
comparison give
\[
 \log M\leq
 \frac{\log[C(1+(\log r)/p)]}{r}
       +\frac{\log r}{(p+1)r}\longrightarrow0.
\]
Together with the torsion lower bound this proves $M\to1$.
The final two conclusions follow directly from the bound for $N$.
\end{proof}

\subsection{The Green-operator estimate and least energy}
Fix $p,q\ge2$ and write $E_{\min}=E_{\min}(p,q)$.
Let $T$ be the inverse of the Dirichlet Laplacian on $\Omega$. Set
\[
 r=\frac{p+1}{p},\qquad s=q+1,\qquad
 \sigma=\frac1{p+1}+\frac1{q+1},\qquad
 d=\frac1{1-\sigma}=\frac{(p+1)(q+1)}{pq-1}.
\]
Consider the quotient
\begin{equation}\label{eq:green-variational-quotient}
 S_{p,q}=\inf_{f\in L^r(\Omega)\setminus\{0\}}
             \frac{\|f\|_{L^r}}{\|Tf\|_{L^s}}.
\end{equation}

\begin{lemma}
\label{lem:green-quotient-quantitative}
There is a constant $C_\Omega$, independent of $p,q\ge2$, such that
\begin{equation}\label{eq:green-quotient-log-rate}
 \left|\log\frac{S_{p,q}}{4\pi e\,\sigma}\right|
 \le C_\Omega\sigma\log\frac e\sigma.
\end{equation}
In particular, $S_{p,q}/\sigma\to4\pi e$ along every sequence
$p,q\to\infty$, without a restriction on their ratio.
\end{lemma}

\begin{proof}
Choose $D_\Omega>\max\{1,\operatorname{diam}\Omega\}$ and extend $f$ by
zero outside $\Omega$. The logarithmic upper bound for the Green
kernel gives
\[
 |Tf(x)|\le (K_{D_\Omega}*|f|)(x),\qquad
 K_{D_\Omega}(z)=\frac1{2\pi}\left(\log\frac{D_\Omega}{|z|}\right)_+.
\]
Put $h=1/\sigma$. Since $h\ge3/2$ and
$1+1/s=1/r+1/h$, Young's convolution inequality yields
\[
 \|Tf\|_{L^s(\Omega)}
 \le\|K_{D_\Omega}\|_{L^h(\mathbb R^2)}\|f\|_{L^r(\Omega)}.
\]
Integration in polar coordinates gives
\begin{equation}\label{eq:log-kernel-exact-norm}
 \|K_{D_\Omega}\|_{L^h(\mathbb R^2)}^h
 =\frac{\pi D_\Omega^2\Gamma(h+1)}{(4\pi)^h}.
\end{equation}
Consequently
\begin{equation}\label{eq:green-quotient-lower}
 S_{p,q}\ge\frac{4\pi}
 {\bigl(\pi D_\Omega^2\Gamma(1+\sigma^{-1})\bigr)^\sigma}.
\end{equation}

For the upper bound, fix $B_{4R}(x_0)\Subset\Omega$. Denote the indicator
of a set $Y$ by $1_Y$ and take
\[
 L=\frac1{2\sigma},\qquad \varepsilon=R e^{-L},\qquad
 f_\varepsilon=\frac{1_{B_\varepsilon(x_0)}}
                         {\pi\varepsilon^2}.
\]
Let $w$ solve $-\Delta w=f_\varepsilon$ on $B_{4R}(x_0)$ with zero
boundary values. By domain monotonicity, $Tf_\varepsilon\ge w$ there.
The function $w$ is radial and decreasing, with
$w(x)=(2\pi)^{-1}\log(4R/|x-x_0|)$ for $\varepsilon\le|x-x_0|<4R$.
Thus $Tf_\varepsilon\ge L/(2\pi)$ on
$B_\varepsilon(x_0)$. Hence
\[
 \|f_\varepsilon\|_{L^r}=(\pi\varepsilon^2)^{-1/(p+1)},
 \qquad
 \|Tf_\varepsilon\|_{L^{q+1}}
 \ge\frac{L}{2\pi}(\pi\varepsilon^2)^{1/(q+1)},
\]
and therefore
\begin{equation}\label{eq:least-energy-optimized-trial}
 S_{p,q}\le\frac{2\pi}{L}(\pi R^2)^{-\sigma}e^{2\sigma L}
          =4\pi e\,\sigma(\pi R^2)^{-\sigma}.
\end{equation}

Stirling's formula gives, uniformly for $h\ge3/2$,
\[
 \log\Gamma(h+1)
 =h\log h-h+\tfrac12\log(2\pi h)+\eta(h),
 \qquad |\eta(h)|\le C/h.
\]
After taking logarithms in \eqref{eq:green-quotient-lower} and
\eqref{eq:least-energy-optimized-trial}, this gives
\[
 -\sigma\log(\pi D_\Omega^2)
 -\frac\sigma2\log\frac{2\pi}{\sigma}-C\sigma^2
 \le\log\frac{S_{p,q}}{4\pi e\,\sigma}
 \le-\sigma\log(\pi R^2).
\]
Since $0<\sigma\le2/3$, these bounds prove
\eqref{eq:green-quotient-log-rate}. All constants depend only on
the fixed choices of $D_\Omega$ and $B_{4R}(x_0)$, and hence only on
$\Omega$.
\end{proof}

\begin{proposition}
\label{prop:least-energy-all-exponents}
For $p,q\ge2$ the least energy is attained and equals $S_{p,q}^d$.
It satisfies \eqref{eq:intro-energy-rate} for large $m$, and
$m E_{\min}\le C_\Omega$ for $m\ge2$.
\end{proposition}

\begin{proof}
By the planar $W^{2,r}$ estimate and compact embedding, $T:L^r\to L^s$ is compact. It attains its norm by weak compactness
of the unit ball. Positivity of its kernel allows a nonnegative minimizer
$f$ of \eqref{eq:green-variational-quotient}, normalized by $\|Tf\|_s=1$.
Writing $u_0=Tf$, variation gives $v_0:=f^{1/p}=S_{p,q}^rT(u_0^q)$.
The multiplier follows by testing against $f$. For
$t=S_{p,q}^{(p+1)/(pq-1)}$, the pair $(tu_0,t^{1/p}v_0)$ solves
\eqref{eq:LE}. Elliptic regularity and positivity of $G$ give a classical
positive solution. Its energy is $t^{q+1}$. For any positive solution
taking $f=v^p$ gives the quotient $E^{1-\sigma}$, so
\begin{equation}\label{eq:least-energy-quotient-identity}
 E_{\min}=S_{p,q}^{1/(1-\sigma)}.
\end{equation}
Set $\delta=\log(S_{p,q}/(4\pi e\sigma))$. Then
\[
 \log\frac{P_{p,q}E_{\min}}{8\pi e}
 =\log\frac{P_{p,q}\sigma}{2}
  +\frac{\sigma\log(4\pi e\sigma)+\delta}{1-\sigma}.
\]
Here $m/(m+1)\le P_{p,q}\sigma/2\le1$ and
$1/(m+1)\le\sigma\le2/(m+1)$. Lemma~\ref{lem:green-quotient-quantitative}
bounds the absolute value of the right side by $C_\Omega(\log m)/m$.
The trial function in \eqref{eq:least-energy-optimized-trial} also gives
$\delta\le C_\Omega\sigma$. Hence the same right side is at most
$-\sigma\log(1/\sigma)+C_\Omega\sigma$. Exponentiating yields both
bounds in \eqref{eq:intro-energy-rate}. The absolute bound gives
$m E_{\min}\le C_\Omega$ for all $m\ge2$.
\end{proof}

Since $E(u,v)\ge E_{\min}(p,q)$, every positive solution satisfies
$P_{p,q}E(u,v)\ge 8\pi e-C_\Omega(\log m)/m$ for $p,q\ge2$,
after increasing $C_\Omega$ for bounded $m$.

In particular Proposition~\ref{prop:pde-energy-maximum-growth} applies to
every least-energy solution with a constant depending only on $\Omega$.

\subsection{Finitely many concentration points}

\begin{lemma}
\label{lem:normalized-powers-boundary-tightness}
Let $\Omega\subset\mathbb R^2$ be a fixed bounded $C^2$ domain.
There exist $\delta,\gamma>0$, depending only on $\Omega$, such that
every positive solution of~\eqref{eq:LE} with $p,q\geq2$ satisfies
\begin{equation}\label{eq:normalized-power-boundary-density}
 \frac{w(x)^b}{\int_\Omega w^b\,dx}\leq\gamma^{-1}
 \qquad\bigl(w\in\{u,v\},\ b>0,\
          \operatorname{dist}(x,\partial\Omega)<2\delta\bigr).
\end{equation}
Consequently there is $C_\Omega$ such that, for $0<t<2\delta$,
\begin{equation}\label{eq:normalized-power-boundary-tightness}
 \frac{\int_{\{\operatorname{dist}(x,\partial\Omega)<t\}}w^b\,dx}
      {\int_\Omega w^b\,dx}\leq C_\Omega t.
\end{equation}
Hence every weak limit of the measures $w^b\,dx/\int_\Omega w^b$
gives zero mass to $\partial\Omega$, even if $w$ and $b$ both vary.
\end{lemma}

\begin{proof}
Write $\Omega_\delta=\{x\in\Omega:
\operatorname{dist}(x,\partial\Omega)>\delta\}$. The boundary
comparison in \cite[arXiv v3, proof of Proposition~2.1, equation~(2.3)]{KS}
provides $\delta,\gamma>0$ depending only on $\Omega$ such that,
for each $x\in\Omega\setminus\Omega_{2\delta}$, there is a
measurable set $I_x\subset\Omega_\delta$ with $|I_x|\geq\gamma$ and
\[
 u(x)\leq u(\xi),\qquad v(x)\leq v(\xi)
 \quad\hbox{for every }\xi\in I_x.
\]
The fixed superlinearity hypothesis in~\cite{KS} holds since
$pq-1\geq3$. The comparison follows from moving planes and planar
Kelvin inversion and imposes no comparability condition on $p$ and $q$.
Thus
\[
 \gamma w(x)^b\leq\int_{I_x}w^b\,d\xi
 \leq\int_\Omega w^b\,d\xi,
\]
which proves \eqref{eq:normalized-power-boundary-density}.
The boundary-strip area bound
$|\{\operatorname{dist}(x,\partial\Omega)<t\}|\leq C t$
gives \eqref{eq:normalized-power-boundary-tightness} after reducing
$\delta$ if needed. For a weak limit $\eta$, apply the Portmanteau
theorem to the relatively open set
$\{x\in\overline\Omega:\operatorname{dist}(x,\partial\Omega)<t\}$
to obtain $\eta(\partial\Omega)\leq C_\Omega t$, and let $t\downarrow0$.
\end{proof}

\begin{proposition}
\label{prop:common-concentration-all-paths}
Suppose $p_n,q_n\to\infty$ and $(u_n,v_n)$ are positive solutions with
$P_nE_n$ bounded, where $P_n=P_{p_n,q_n}$ and $E_n=E(u_n,v_n)$.
Every subsequence has a further subsequence on which $P_nE_n\to L$
and, for distinct $\xi_i$ in a compact set $K_\Omega\Subset\Omega$
depending only on $\Omega$,
\begin{equation}\label{eq:common-energy-concentration-all-paths}
 P_n v_n^{p_n+1}\,dx\rightharpoonup\sum_{i=1}^k\theta_i^v\delta_{\xi_i},
 \qquad
 P_n u_n^{q_n+1}\,dx\rightharpoonup\sum_{i=1}^k\theta_i^u\delta_{\xi_i}
 \quad\hbox{in }\mathcal M(\overline\Omega).
\end{equation}
Each $\theta_i^u,\theta_i^v$ is at least $8\pi e$, and each set of weights
sums to $L$. In particular $1\le k\le\lfloor L/(8\pi e)\rfloor$.
\end{proposition}
\begin{proof}
Take a subsequence with $P_nE_n\to L$ on which the probability measures
$\mu_n^v=v_n^{p_n+1}\,dx/E_n$ and $\mu_n^u=u_n^{q_n+1}\,dx/E_n$
have weak limits $\mu^v,\mu^u$ on $\overline\Omega$. The least-energy bound gives $L\ge8\pi e$.
Write $r_n=(p_n+1)/p_n$, $s_n=q_n+1$,
$\sigma_n=(p_n+1)^{-1}+(q_n+1)^{-1}$ and $f_n=v_n^{p_n}/E_n^{1/r_n}$.
Fix $D_\Omega>\max\{1,\operatorname{diam}\Omega\}$. With $K_{D_\Omega}$ as in the proof of
Lemma~\ref{lem:green-quotient-quantitative} and $C_n=\|K_{D_\Omega}\|_{1/\sigma_n}$,
\eqref{eq:log-kernel-exact-norm} gives $4\pi e\sigma_n C_n\to1$.
Since $P_n\sigma_n\to2$ and
$\sigma_n\log E_n\to0$, we obtain
\[
 A_n:=\|Tf_n\|_{s_n}=E_n^{\sigma_n-1},\qquad
 A_n/C_n\longrightarrow t:=8\pi e/L.
\]
Suppose $\mu^v(\{x\})<t$. Take concentric relative balls
$U\subset V$ about $x$ with separated boundaries and
$\mu^v(\overline V)<t$. Young's inequality on $V$ and the bounded
Green kernel between $U$ and $\Omega\setminus V$ give
\[
 \|Tf_n\|_{L^{s_n}(U\cap\Omega)}
       \le C_n\mu_n^v(V)^{1/r_n}+C_{U,V},
 \qquad \|f_n\|_1\le|\Omega|^{1-1/r_n}.
\]
Dividing by $A_n$, the upper limit is at most $\mu^v(\overline V)/t<1$.
Raising to the power $s_n$ gives $\mu_n^u(U)\to0$. Thus $\mu^u$
is supported on atoms of $\mu^v$ of mass at least $t$. Interchanging
the equations gives the reverse inclusion of supports and the same
lower bound for every atom of $\mu^u$. The common support is finite.
The density estimate \eqref{eq:normalized-power-boundary-density}
excludes atoms in a fixed boundary strip. Multiplying the two limits
by $L$ proves the claim.
\end{proof}

\subsection{Source masses and the balance equations}

\begin{lemma}\label{lem:local-green-smallness}
Let $(u_n,v_n)$ be positive solutions of~\eqref{eq:LE} with
$p_n,q_n\to\infty$. Set $m_n=\min(p_n,q_n)$, $P_n=P_{p_n,q_n}$
and $E_n=E(u_n,v_n)$, and suppose that $\sup_n P_n E_n<\infty$.
If $p_n/P_n\le D$, there is $\varepsilon_D>0$ depending only on $D,\Omega$
such that for each fixed $r>0$ and $x\in\overline\Omega$,
\[
 \limsup_n P_n\!\int_{B_{4r}(x)\cap\Omega}v_n^{p_n+1}<\varepsilon_D
 \quad\Longrightarrow\quad
 \sup_{B_r(x)\cap\Omega}(u_n+v_n)=O(m_n^{-1}).
\]
The implied constant may depend on $r$ and the energy bound.
The assertion also holds with the exponents and components interchanged.
\end{lemma}
\begin{proof}
Write $J_n=\int_{B_{4r}(x)\cap\Omega}v_n^{p_n+1}$. Both total source
masses are $O(m_n^{-1})$ by H\"older's inequality. Split the Green integral into
$B_{4r}(x)$ and its complement. On $B_{3r}(x)\cap\Omega$ we obtain
\[
 u_n\le C_\Omega(p_n+1)J_n^{p_n/(p_n+1)}+C_r/m_n
\]
from $\sup_y\|G(y,\cdot)\|_t\le C_\Omega t$. As
$P_n^{1/(p_n+1)}\to1$, the upper limit of the first term is at most
$C_\Omega D\limsup_n P_nJ_n$. Choose $\varepsilon_D$ to make this
less than $1/4$. Eventually $u_n\le1/2$ there. A second split gives
$v_n\le 2^{-q_n}\|\tau_\Omega\|_\infty+C_r/m_n$ on $B_{2r}(x)\cap\Omega$.
Using $v_n\le1/2$ there and splitting once more bounds $u_n$ on $B_r(x)$.
\end{proof}

\begin{proposition}
\label{prop:all-path-source-robin}
Under the assumptions of Proposition~\ref{prop:common-concentration-all-paths},
the weights at each point agree, $\theta_i^u=\theta_i^v=:\theta_i$.
After passing to a further subsequence, we obtain source masses $\gamma_i,\eta_i>0$ such that
\begin{equation}\label{eq:all-path-atomic-sources}
 P_n v_n^{p_n}\,dx\rightharpoonup\sum_i \gamma_i\delta_{\xi_i},
 \qquad
 P_n u_n^{q_n}\,dx\rightharpoonup\sum_i \eta_i\delta_{\xi_i}.
\end{equation}
The corresponding Green limits are
\begin{equation}\label{eq:all-path-atomic-fields}
 P_n u_n\longrightarrow U=\sum_i \gamma_iG(\cdot,\xi_i),\qquad
 P_n v_n\longrightarrow V=\sum_i \eta_iG(\cdot,\xi_i).
\end{equation}
With $S=\{\xi_1,\ldots,\xi_k\}$ the convergence is in
$C^1_{\mathrm{loc}}(\overline\Omega\setminus S)$. For $1\le i\le k$,
\begin{equation}\label{eq:all-path-weighted-balance}
 \begin{aligned}
 \gamma_i \eta_i&=8\pi\theta_i,\\
 \gamma_i\eta_i\nabla R(\xi_i)
 &=\sum_{j\ne i}(\gamma_i\eta_j+\eta_i\gamma_j)\nabla_xG(\xi_i,\xi_j).
 \end{aligned}
\end{equation}
\end{proposition}
\begin{proof}
H\"older's inequality and the bounds $c/P_n\le E_n\le C/P_n$ bound the total masses
of both scaled sources. Away from $S$, Lemma~\ref{lem:local-green-smallness}
applied on a finite cover with the smaller exponent gives
$u_n,v_n=O(P_n^{-1})$ on compact sets, including near the boundary.
Thus the scaled sources tend locally uniformly to zero there. After passing to a subsequence,
their weak limits have the form \eqref{eq:all-path-atomic-sources}
with nonnegative weights. Away from the diagonal the Green kernel
and its $x$-gradient are continuous up to the boundary. Near the diagonal
they are uniformly locally integrable, and the scaled sources are uniformly
small near any compact set disjoint from $S$. This proves
\eqref{eq:all-path-atomic-fields}. On a fixed ball $B$ enclosing just $\xi_i$,
Green's identity gives
\[
 \int_B(u_n^{q_n+1}-v_n^{p_n+1})=
 \int_{\partial B}(v_n\partial_\nu u_n-u_n\partial_\nu v_n)=O(P_n^{-2}).
\]
Multiplication by $P_n$ and passage to the limit prove equality of the weights.
For the remaining assertions take $B=B_r(\xi_i)$ and put
$F_n=u_n^{q_n+1}/(q_n+1)+v_n^{p_n+1}/(p_n+1)$ and
\[
 T_n=\nabla u_n\otimes\nabla v_n+\nabla v_n\otimes\nabla u_n
          -(\nabla u_n\cdot\nabla v_n)\mathrm{Id}.
\]
The equations give $\operatorname{div}(T_n+F_n\mathrm{Id})=0$. Testing this identity
with $x-\xi_i$ and with constant vectors yields, since $\operatorname{tr}T_n=0$,
\[
 r\int_{\partial B}(\nu\cdot T_n\nu+F_n)=2\int_B F_n,\qquad
 \int_{\partial B}(T_n+F_n\mathrm{Id})\nu=0.
\]
At fixed $r$, $P_n^2 F_n\to0$ uniformly on $\partial B$.
Since $P_n/(q_n+1)+P_n/(p_n+1)\to2$, we have
$2P_n^2\int_B F_n\to4\theta_i$.
Multiply both identities by $P_n^2$ and use~\eqref{eq:all-path-atomic-fields}.
Near $\xi_i$ write $U=-(\gamma_i/2\pi)\log r+h_i^u$ and
$V=-(\eta_i/2\pi)\log r+h_i^v$. As $r\downarrow0$, the dilation flux
tends to $\gamma_i\eta_i/(2\pi)$, and the translation flux tends to
$-\gamma_i\nabla h_i^v(\xi_i)-\eta_i\nabla h_i^u(\xi_i)$.
Indeed the terms with two singular gradients have zero translation flux,
and the mixed terms give the indicated regular gradients. Inserting
$h_i^u=-\gamma_i H(\cdot,\xi_i)+\sum_{j\ne i}\gamma_j G(\cdot,\xi_j)$ and the
corresponding expression for $h_i^v$, and using
$2\nabla_x H(\xi_i,\xi_i)=\nabla R(\xi_i)$, proves \eqref{eq:all-path-weighted-balance}.
In particular $\gamma_i\eta_i>0$.
\end{proof}

\begin{corollary}
\label{cor:all-path-own-mass-green}
If $P_n E_n\to L<16\pi e$, the two energy measures concentrate,
along a subsequence, at a single point $a\in K_\Omega$. Put
$\alpha_n=\int_\Omega v_n^{p_n}$, $\beta_n=\int_\Omega u_n^{q_n}$,
$\sigma_n=(p_n+1)^{-1}+(q_n+1)^{-1}$. Then
\begin{equation}\label{eq:all-path-robin-critical-product}
 \nabla R(a)=0,\qquad
 \frac{\alpha_n\beta_n}{\sigma_nE_n}\longrightarrow4\pi,\qquad
 \frac{\alpha_n\beta_n}{E_n^2}\longrightarrow\frac{8\pi}{L},
\end{equation}
\begin{equation}\label{eq:all-path-source-probability-concentration}
 \frac{v_n^{p_n}}{\alpha_n}\,dx\rightharpoonup\delta_a,\qquad
 \frac{u_n^{q_n}}{\beta_n}\,dx\rightharpoonup\delta_a.
\end{equation}
Both $u_n/\alpha_n$ and $v_n/\beta_n$ tend to $G(\cdot,a)$ in
$C^1_{\mathrm{loc}}(\overline\Omega\setminus\{a\})$.
\end{corollary}
\begin{proof}
The mass bound gives $k=1$, $\theta_1=L$. Apply
\eqref{eq:all-path-atomic-sources}--\eqref{eq:all-path-weighted-balance} and
$P_n\sigma_n\to2$. In particular
$\liminf\|u_n\|_\infty\|v_n\|_\infty\ge L/(8\pi)$, since
$E_n\le\|u_n\|_\infty\beta_n$ and $E_n\le\|v_n\|_\infty\alpha_n$.
Taking $L=8\pi e$ gives Remark~\ref{rem:intro-single-peak-profile}.
\end{proof}

\begin{corollary}
\label{cor:general-domain-endpoint-source-coefficients}
Let $(u_n,v_n)$ be positive solutions with $p_n,q_n\to\infty$,
$\sup_n P_nE_n<\infty$ and $q_n/p_n\to\infty$. At each concentration
point the source masses in \eqref{eq:all-path-atomic-sources} satisfy
$\gamma_i=8\pi$ and $\eta_i=\theta_i$. If $P_nE_n\to8\pi e$, the total source
masses $\alpha_n=\int_\Omega v_n^{p_n}$ and $\beta_n=\int_\Omega u_n^{q_n}$ satisfy
\begin{equation}\label{eq:general-domain-endpoint-source-coefficients}
 p_n\alpha_n\longrightarrow4\pi,\qquad
 p_n\beta_n\longrightarrow4\pi e,\qquad
 \liminf\|v_n\|_\infty\ge e .
\end{equation}
The coefficients are exchanged at the opposite endpoint.
\end{corollary}
\begin{proof}
The energy bound and Proposition~\ref{prop:pde-energy-maximum-growth}
give $M_n:=\|u_n\|_\infty\to1$. On a fixed ball $B$ containing only
$\xi_i$, use
\[
 \frac{1}{M_n}\int_B u_n^{q_n+1}\le\int_B u_n^{q_n}
 \le |B|^{1/(q_n+1)}\left(\int_B u_n^{q_n+1}\right)^{q_n/(q_n+1)}.
\]
Multiplying these bounds by $P_n$, and using $P_n^{1/(q_n+1)}\to1$,
gives $\theta_i=\eta_i$. Now \eqref{eq:all-path-weighted-balance} gives
$\gamma_i=8\pi$. At the lowest level $k=1$ and $P_n/p_n\to2$.
The peak bound follows from $E_n\le\|v_n\|_\infty\alpha_n$.
\end{proof}

Suppose $P_nE_n\to8\pi e$ and $q_n/p_n\to\infty$, and set
$L_n=(\log q_n)/p_n$, $M_n=\|u_n\|_\infty$, $N_n=\|v_n\|_\infty$.
The mass limits in \eqref{eq:general-domain-endpoint-source-coefficients}
hold along the full sequence, since they hold along a further subsequence
of every subsequence. Fix $D_\Omega>\max\{1,\operatorname{diam}\Omega\}$ and apply
\eqref{eq:pde-logarithmic-potential-estimate} to $u_n^{q_n}$, of mass
$\beta_n$. By \eqref{eq:pde-max-sandwich},
$M_n^{q_n+1}\le(q_n+1)N_n^{p_n+1}/(p_n+1)$. As $M_n\to1$ and
$p_n\beta_n\to4\pi e$, this gives
\[
 \frac{4\pi N_n}{p_n\beta_n}
 \le\frac{1+\log(\pi D_\Omega^2 M_n^{q_n}/\beta_n)}{p_n}
 \le L_n+(1+p_n^{-1})\log N_n+O(p_n^{-1}).
\]
If $L_n\to L<\infty$, then $N_n$ is bounded by
\eqref{eq:pde-energy-maximum-bounds}. Each limit $H$ satisfies $H\ge e$
and $H/e-\log H\le L$. Thus $\limsup N_n\le H_L$, where $H_L\ge e$
is the unique root of $H_L/e-\log H_L=L$. In particular $N_n\to e$
when $\log q_n=o(p_n)$. If $L_n\to\infty$, then $N_n=O(1+L_n)$, and
division by $L_n$ gives $\limsup N_n/L_n\le e$. The disk attains both
upper bounds by Proposition~\ref{prop:disk-endpoint-actual-inner}.
Moreover, on the scale $\varepsilon_n^2=M_n/(q_nN_n^{p_n})$,
for each fixed $R>0$,
\[
 \sup_{x\in\Omega}
 \frac{1}{\alpha_n}\int_{B_{R\varepsilon_n}(x)\cap\Omega}v_n^{p_n}
 \le\frac{\pi R^2 M_n}{q_n\alpha_n}=O(p_n/q_n)\longrightarrow0.
\]

\begin{proposition}
\label{prop:least-energy-robin-minimum}
Suppose positive solutions satisfy $P_nE_n\to8\pi e$ and concentrate at $a$.
With $E_{\min,n}=E_{\min}(p_n,q_n)$,
\begin{equation}\label{eq:robin-energy-gap-lower}
 64\pi^2 e\bigl(R(a)-\min_\Omega R\bigr)
 \le \liminf_{n\to\infty}P_n^2(E_n-E_{\min,n}).
\end{equation}
In particular $E_n-E_{\min,n}=o(P_n^{-2})$ suffices for $a$ to be a
global Robin minimum. The conclusion applies to every sequence of
least-energy solutions after taking a concentrating subsequence.
\end{proposition}

\begin{proof}
Write $f=v_n^{p_n}$, $g=u_n^{q_n}$, $r=(p_n+1)/p_n$,
$t=(q_n+1)/q_n$ and $\sigma_n=(p_n+1)^{-1}+(q_n+1)^{-1}$.
Then $\int gTf=E_n$ and
$S_{p_n,q_n}^{-1}\|f\|_r\|g\|_t=E_n(E_n/E_{\min,n})^{1-\sigma_n}$
by \eqref{eq:least-energy-quotient-identity}.
Fix $b\in\Omega$. Take an area-preserving map $\Psi$ equal to translation
by $b-a$ near $a$ and to the identity near the boundary. To obtain it,
choose a smooth interior path $\gamma$ from $a$ to $b$. At time $s$,
multiply the linear Hamiltonian with velocity $\dot\gamma(s)$ by a
smooth cutoff equal to one near $\gamma(s)$ and supported in a fixed
interior tube around the path. Its flow translates a small disk and
preserves area. Transporting $f,g$ by $\Psi$ leaves their norms unchanged,
hence
\[
 \iint [G(\Psi x,\Psi y)-G(x,y)]\,g(x)f(y)\,dx\,dy
 \le E_n\big[(E_n/E_{\min,n})^{1-\sigma_n}-1\big].
\]
The kernel difference is bounded. Indeed, $\Psi$ is bi-Lipschitz, and
whenever a point moves, that point and its image lie in a fixed compact
subset of $\Omega$. With one variable there, $H$ is bounded in the
other by its boundary values and the maximum principle. Near $(a,a)$
the logarithms cancel, leaving a continuous difference of regular parts
with value $R(a)-R(b)$. Divide by $(\int f)(\int g)$ and use
\eqref{eq:all-path-source-probability-concentration} on the left. On the right,
$E_n/E_{\min,n}\to1$, so the numerator is at most
$(E_n/E_{\min,n})(E_n-E_{\min,n})$. Since
$P_n^2(\int f)(\int g)\to64\pi^2e$ by \eqref{eq:all-path-robin-critical-product},
taking $b$ at a global Robin minimum gives \eqref{eq:robin-energy-gap-lower}.
\end{proof}

\begin{proof}[Proof of Theorem~\ref{thm:general-energy-main}]
Proposition~\ref{prop:least-energy-all-exponents} gives attainment and
the estimate for $E_{\min}$. Propositions~\ref{prop:common-concentration-all-paths}
and~\ref{prop:all-path-source-robin} give concentration with common weights.
Corollary~\ref{cor:all-path-own-mass-green} gives a single Robin critical
point below the threshold $16\pi e$. If $E_n-E_{\min,n}=o(P_n^{-2})$,
the least-energy estimate yields $P_nE_n\to8\pi e$, so
Proposition~\ref{prop:least-energy-robin-minimum} gives the last assertion.
\end{proof}

\begin{proposition}\label{prop:simply-connected-energy}
On a bounded simply connected $C^2$ planar domain every positive solution
at $p,q\ge2$ satisfies
\begin{equation}\label{eq:simply-connected-energy}
 P_{p,q} E(u,v)\le C_\Omega\|u\|_\infty\|v\|_\infty .
\end{equation}
In particular, $P_{p,q}E$ is uniformly bounded for comparable exponents.
\end{proposition}
\begin{proof}
Write $\alpha=\int v^p$, $\beta=\int u^q$ and
$\sigma=(p+1)^{-1}+(q+1)^{-1}$. Lemma~\ref{lem:normalized-powers-boundary-tightness}
places at least half of each source in a fixed compact subset of $\Omega$.
The Poisson kernel has a positive lower bound on the product of this
compact set and $\partial\Omega$. Hence $-\partial_\nu u\ge c\alpha$ and
$-\partial_\nu v\ge c\beta$ on the boundary.

Take a conformal map $F:B_1\to\Omega$. By the Kellogg--Warschawski
theorem $F'$ extends continuously to the boundary and never vanishes
there. Following the conformal Pohozaev argument in~\cite{Battaglia},
take the holomorphic vector field $X(F(z))=zF'(s z)$ for a fixed $s<1$
close to one. It is $C^1$ up to the boundary and $X\cdot\nu\ge c>0$,
since the outer unit normal at $F(z)$ is $zF'(z)/|F'(z)|$ for $|z|=1$.
Put $V=u^{q+1}/(q+1)+v^{p+1}/(p+1)$. The tensor
$T=\nabla u\otimes\nabla v+\nabla v\otimes\nabla u-
(\nabla u\cdot\nabla v)\mathrm{Id}$ is symmetric and trace free.
Thus $T:DX=0$ by the Cauchy--Riemann equations. Integrating
$\operatorname{div}(T+V\mathrm{Id})=0$ against $X$ gives
\[
 c\alpha\beta\le
 \int_{\partial\Omega}(X\cdot\nu)\partial_\nu u\,\partial_\nu v
 =\int_\Omega V\operatorname{div}X\le C\sigma E.
\]
Now $E^2\le\|u\|_\infty\|v\|_\infty\alpha\beta$ and $P_{p,q}\sigma\le2$.
For comparable exponents the two maxima are bounded by~\cite[Theorem~1.1]{KS}.
\end{proof}

\begin{remark}\label{rem:annulus-nonuniqueness}
On the annulus $\{r_-<|x|<r_+\}$ there are positive radial solutions at
$p=q$, obtained by minimizing the scalar Sobolev quotient over radial functions in $H_0^1(\Omega)$ and rescaling a minimizer. For a radial solution $(w_p,w_p)$,
Cauchy--Schwarz in the radial variable gives
$\|w_p\|_\infty^2\le (2\pi)^{-1}\log(r_+/r_-)\int|\nabla w_p|^2$.
The torsion bound \eqref{eq:pde-torsion-peak-lower} yields
$\liminf\|w_p\|_\infty\ge1$. Thus $pE(w_p,w_p)\to\infty$,
even though the exponents are equal.

Least-energy solutions on the same annulus are eventually nonradial
along every path $p,q\to\infty$. Indeed, a radial subsequence would have a rotation-invariant limit
measure supported at a single point of the annulus, which is impossible. Rotations give distinct, arbitrarily close least-energy solutions.
Differentiating with respect to the angle of rotation gives a nonzero
solution of the homogeneous linearized problem,
and the Hessian of $R$ vanishes in the tangential direction at each minimum.
For comparable exponents, Corollary~\ref{cor:annulus-orbit} shows that all solutions below the stated energy bound belong to one
orbit under rotations.
\end{remark}

\section{Limiting profiles and radial approximation}\label{sec:entire}
Throughout Sections~\ref{sec:entire}--\ref{sec:transport} we assume
\eqref{eq:ratio-range}, unless otherwise stated. The radial profiles
studied here enter both the construction at prescribed configurations
and the analysis of sequences with bounded normalized energy.

\subsection{Finite-mass solutions and the linearized system}
Consider~\eqref{eq:entire-intro}. If $U,V$ are radial about the origin, define their logarithmic slopes by
\begin{equation}\label{eq:mass-def}
a=\int_0^\infty r e^{V(r)}\dd r,\qquad
b=\int_0^\infty r e^{U(r)}\dd r.
\end{equation}
Thus $e^V$ and $e^U$ have masses $2\pi a$ and $2\pi b$, respectively.

\begin{theorem}\label{thm:known-entire}
\begin{enumerate}[label=(\roman*)]
\item The components of every finite-mass solution of~\eqref{eq:entire-intro}
are radial about the same point and strictly decreasing in the radius.
After translation to the origin, their slopes satisfy
\begin{equation}\label{eq:pohozaev-mass}
a>2,\qquad b>2,\qquad ab=2(a+b).
\end{equation}
Conversely, a finite-mass solution with slopes $(a,b)$ exists for
every pair satisfying~\eqref{eq:pohozaev-mass}.
\item Any two such solutions with the same slopes are related by a
translation and a common dilation of the form
\begin{equation}\label{eq:entire-scaling}
(U,V)(y)\longmapsto
\big(U(t(y-y_0))+2\log t,\ V(t(y-y_0))+2\log t\big),\qquad t>0.
\end{equation}
\item Suppose $(U,V)$ is a finite-mass solution centered at the origin.
Every bounded solution $(\phi,\psi)$ of
\begin{equation}\label{eq:entire-linear}
-\Delta\phi=e^V\psi,\qquad -\Delta\psi=e^U\phi\quad\hbox{in }\R^2
\end{equation}
is a linear combination of
\begin{equation}\label{eq:entire-kernel}
(2+y\cdot\nabla U,2+y\cdot\nabla V),\quad
(\partial_1U,\partial_1V),\quad(\partial_2U,\partial_2V).
\end{equation}
\end{enumerate}
\end{theorem}
\begin{proof}
Apply Theorems~A and~B and Theorem~1.1 of~\cite{LZprofile}, and
Theorem~2.1(2) of~\cite{LZkernel}, to
$A=\left(\begin{smallmatrix}0&1\\1&0\end{smallmatrix}\right)$.
This matrix is symmetric, entrywise nonnegative, irreducible and invertible. The mass condition in Theorem~B is $ab=2(a+b)$ with $a,b>0$, which is equivalent to~\eqref{eq:pohozaev-mass}. The derivatives under dilation and translation give~\eqref{eq:entire-kernel}.
\end{proof}

\subsection{Radial shooting, mass parameters and the linearized equation}

For every $s\in\mathbb R$, consider the regular radial initial-value problem
\begin{equation}\label{eq:radial-entire-ivp}
 \begin{cases}
 U_s''+r^{-1}U_s'+e^{V_s}=0,\\
 V_s''+r^{-1}V_s'+e^{U_s}=0,\\
 U_s(0)=s,\quad V_s(0)=0,\quad U_s'(0)=V_s'(0)=0.
 \end{cases}
\end{equation}
The integral equations give local existence and uniqueness. They also give
$U_s\leq s$, $V_s\leq0$, so both sources remain bounded on every finite
interval. Thus the solution exists for all $r\geq0$. Moreover,
\[
 -rU_s'(r)=\int_0^r t e^{V_s(t)}\,dt>0,\qquad
 -rV_s'(r)=\int_0^r t e^{U_s(t)}\,dt>0\qquad(r>0).
\]
Both fluxes are increasing, and both components tend to $-\infty$.
Allowing infinite values for the two integrals, set
\[
 a(s)=\int_0^\infty r e^{V_s(r)}\,dr,\qquad
 b(s)=\int_0^\infty r e^{U_s(r)}\,dr,\qquad
 \mathcal J=\{s:a(s)+b(s)<\infty\}.
\]

\begin{lemma}\label{lem:sc-ordering}
If $s_2>s_1$, then, for every $r>0$,
\[
 U_{s_2}(r)-U_{s_1}(r)>s_2-s_1,
 \qquad V_{s_1}(r)-V_{s_2}(r)>0.
\]
Both differences are strictly increasing in $r$.
For the derivatives with respect to $s$, put
$P_s=\partial_sU_s$ and $Q_s=-\partial_sV_s$. Then
\begin{equation}\label{eq:sc-positive-variation}
 \begin{cases}
 P_s''+r^{-1}P_s'=e^{V_s}Q_s,\\
 Q_s''+r^{-1}Q_s'=e^{U_s}P_s,\\
 P_s(0)=1,\quad Q_s(0)=0,\quad P_s'(0)=Q_s'(0)=0.
 \end{cases}
\end{equation}
In particular, $P_s>1$, $Q_s>0$, $P_s'>0$ and $Q_s'>0$ on $(0,\infty)$.
Each of $P_s,Q_s$ grows at least logarithmically at infinity.
\end{lemma}
\begin{proof}
Write $d_U=U_{s_2}-U_{s_1}$ and $d_V=V_{s_1}-V_{s_2}$. Their equations are
\[
 (rd_U')'=r e^{V_{s_1}}(1-e^{-d_V}),\qquad
 (rd_V')'=r e^{U_{s_1}}(e^{d_U}-1).
\]
Initially $d_U(0)>0$ and
$d_V(r)=(e^{s_2}-e^{s_1})r^2/4+o(r^2)>0$.
While $d_U,d_V>0$, both fluxes are positive. Thus $d_U$ and $d_V$ increase strictly for all $r>0$.

Local initial-value differentiation gives
\eqref{eq:sc-positive-variation}. Its integral equations imply the same
positivity and monotonicity, starting from
$Q_s(r)=e^s r^2/4+o(r^2)$ and $P_s(0)=1$.
Fix any $R>0$. Both numbers $RP_s'(R)$ and $RQ_s'(R)$ are positive.
Since the two fluxes are increasing,
\[
 \begin{aligned}
 P_s(r)&\geq P_s(R)+RP_s'(R)\log(r/R),\\
 Q_s(r)&\geq Q_s(R)+RQ_s'(R)\log(r/R)\qquad(r\geq R).
 \end{aligned}
\]

\end{proof}

\begin{proposition}\label{prop:sc-interval}
There exists $s_*>0$, with $s_*<\infty$, such that
$\mathcal J=(-s_*,s_*)$. For $s\in\mathcal J$,
\begin{equation}\label{eq:sc-mass-identity}
 a(s)>2,\qquad b(s)>2,\qquad a(s)b(s)=2(a(s)+b(s)).
\end{equation}
The endpoint solutions exist on the whole half-line and satisfy
\begin{equation}\label{eq:sc-endpoint-masses}
 a(s_*)=2,\quad b(s_*)=\infty,\qquad
 a(-s_*)=\infty,\quad b(-s_*)=2.
\end{equation}
\end{proposition}
\begin{proof}
At $s=0$, $U_0=V_0=W$ and $a(0)=b(0)=4$.
For finite masses,~\eqref{eq:sc-mass-identity} follows from
Theorem~\ref{thm:known-entire}. At a sufficiently large fixed radius
both fluxes therefore exceed some $m>2$. This persists for nearby
initial values; integration of the fluxes gives uniform bounds
$U_s,V_s\leq C-m\log r$. Hence $\mathcal J$ is open.
Lemma~\ref{lem:sc-ordering} makes it an interval, by domination between
two finite-mass solutions. Initial-value uniqueness gives
\begin{equation}\label{eq:sc-swap}
 U_{-s}(r)=V_s(e^{-s/2}r)-s,\qquad
 V_{-s}(r)=U_s(e^{-s/2}r)-s,
\end{equation}
so $a(-s)=b(s)$ and the interval is symmetric.

Its endpoint is finite. Since $V_s\leq0$, $U_s(r)\geq s-r^2/4$.
Writing $K=e^{s-1/4}$ gives $V_s(r)\leq-Kr^2/4$ on $[0,1]$
and $V_s(r)\leq-K/4-(K/2)\log r$ for $r\geq1$. For $K>4$,
\[
 a(s)\leq2/K+e^{-K/4}/(K/2-2)<2
\]
when $s$ is large, which excludes such parameters from $\mathcal J$.
Thus $\mathcal J=(-s_*,s_*)$ with $0<s_*<\infty$.
As $s\uparrow s_*$, local convergence and ordering identify the endpoint
masses by dominated convergence for $e^{V_s}\leq e^{V_0}$ and monotone
convergence for $e^{U_s}$. If $b(s_*)$ were finite, openness would give a
contradiction. Therefore $b(s_*)=\infty$, and
$a(s)=2b(s)/(b(s)-2)$ gives $a(s_*)=2$. The other endpoint follows by
\eqref{eq:sc-swap}.
\end{proof}

For a radial function, let
\begin{equation}\label{eq:log-norm}
\|z\|_{\log}=\sup_{r\geq0}\frac{|z(r)|}{1+\log(2+r)}
+\sup_{r\geq0}r|z'(r)|.
\end{equation}
For pairs, the norm means the sum of the component norms.

\begin{lemma}\label{lem:volterra}
Let $B(r)$ be a bounded matrix on bounded intervals and satisfy
$|B(r)|\leq C(1+r)^{-m}$ for $r\geq1$, with $m>2$. Suppose $h$ is locally bounded and
\[
\int_0^\infty r(1+|\log r|)|h(r)|\dd r<\infty.
\]
The regular solution of
\begin{equation}\label{eq:volterra-ode}
z''+r^{-1}z'=B(r)z+h(r),\qquad z(0)=z_0,\quad z'(0)=0
\end{equation}
satisfies
\begin{equation}\label{eq:volterra-est}
\|z\|_{\log}\leq C_B\left(|z_0|+
\int_0^\infty r(1+|\log r|)|h(r)|\dd r\right).
\end{equation}
The constant is uniform for families with common coefficient bounds. If $h(r)$ is bounded by $(1+r)^{-m}$ times a fixed polynomial in $\log(2+r)$, then
$z(r)=\gamma\log r+\eta+o(1)$ and $rz'(r)\to\gamma$.
\end{lemma}
\begin{proof}
The integral equation is
\[
z(r)=z_0+\int_0^r t\log(r/t)\big(B(t)z(t)+h(t)\big)\dd t.
\]
Fix $R\geq1$ and let $M_R=\sup_{[0,R]}|B|$. For $0<t\leq r\leq R$,
\[
 t\log(r/t)\leq t(\log R+|\log t|),\qquad
 t\log(r/t)\leq r-t\leq R.
\]
The integral equation and Gronwall's inequality bound
$\sup_{[0,R]}|z|$ by a constant depending only on $R,M_R$ times
the right-hand side of~\eqref{eq:volterra-est}. The identity
\[
 rz'(r)=\int_0^r t\big(B(t)z(t)+h(t)\big)\dd t
\]
then gives the corresponding bound for $rz'(r)$ on this interval. For $r=e^t\geq R$, write $Z(t)=z(e^t)$ and $T=\log R$. Then
\[
Z(t)=Z(T)+(t-T)Z'(T)+\int_T^t(t-s)e^{2s}
\big(B(e^s)Z(s)+h(e^s)\big)\dd s.
\]
The contribution of the coefficient, after division by $1+t-T$, is bounded by
\[
\sup_{T\leq s\leq t}\frac{|Z(s)|}{1+s-T}
\ C\int_T^\infty(1+s-T)e^{-(m-2)s}\dd s.
\]
Choose $R$ so that the last factor is less than $1/2$ and absorb it. Integrating the equation for $Z'$ gives the derivative bound. Under the additional decay assumption, $Z''$ and $tZ''$ are integrable at infinity, which gives the final assertion.
\end{proof}

For $s\in\mathcal J$ and any fixed $m<\min\{a(s),b(s)\}$, the fluxes at a sufficiently large radius exceed $m$. They are nondecreasing in radius, so
\begin{equation}\label{eq:entire-decay}
U_s(r),V_s(r)\leq C-m\log r\quad(r\geq1).
\end{equation}
By continuity of both fluxes at this radius, the same bound holds in a neighborhood of $s$ with a common $m>2$, as in Proposition~\ref{prop:sc-interval}.

Integrating the radial equations yields
\begin{align}
U_s(r)&=-a(s)\log r+c(s)+O(r^{2-m}),&
c(s)&=s+\int_0^\infty r\log r\,e^{V_s(r)}\dd r,\label{eq:entire-tail-u}\\
V_s(r)&=-b(s)\log r+d(s)+O(r^{2-m}),&
d(s)&=\int_0^\infty r\log r\,e^{U_s(r)}\dd r.\label{eq:entire-tail-v}
\end{align}
The radial derivatives of the remainders are $O(r^{1-m})$.

\begin{proposition}\label{prop:mass-coordinate}
The functions $a,b$ are smooth on $\mathcal J$, and
\begin{equation}\label{eq:sc-mass-derivatives}
 a'(s)=-\int_0^\infty r e^{V_s}Q_s\,dr<0,
 \qquad
 b'(s)=\int_0^\infty r e^{U_s}P_s\,dr>0.
\end{equation}
Consequently $s\mapsto a(s)/b(s)$ is a smooth, strictly decreasing
bijection from $(-s_*,s_*)$ onto $(0,\infty)$, with nonzero derivative.
For each $\kappa>0$, its inverse $s_\kappa$ specifies the unique radial
finite-mass solution with $V(0)=0$ and mass ratio $\kappa$. Its masses are
\[
 a_\kappa=2(1+\kappa),\qquad b_\kappa=2(1+\kappa^{-1}).
\]
In particular, prescribed finite masses determine a radial solution
up to common dilation.
\end{proposition}
\begin{proof}
On each compact $J\Subset\mathcal J$, the two exponential sources are bounded by $C(1+r)^{-m}$ for some $m>2$. Differentiating on finite intervals and applying Lemma~\ref{lem:volterra} bounds $(P_s,Q_s)$ in the logarithmic norm. Each further differentiation gives the same linear system with right-hand sides involving the sources and products of lower derivatives. Decreasing $m$ slightly absorbs their logarithmic growth. Induction bounds each fixed-order derivative, and the bound at the next order gives continuity in the same norm. We can therefore differentiate under the mass and logarithmic-moment integrals. This gives smoothness of $a,b,c,d$ and~\eqref{eq:sc-mass-derivatives}. The strict inequalities follow from Lemma~\ref{lem:sc-ordering}, hence $(a/b)'=(a'b-ab')/b^2<0$.
The endpoint masses give the range $(0,\infty)$, and the inverse function
theorem gives the smooth inverse $s_\kappa$. Combining $a/b=\kappa$
with~\eqref{eq:sc-mass-identity} gives the stated masses. The uniqueness
assertion is also contained in Theorem~\ref{thm:known-entire}(ii).
\end{proof}

By Theorem~\ref{thm:known-entire}(iii), every bounded radial solution of
the linearized system is a multiple of $(2+rU_s',2+rV_s')$, since the
translation modes have angular frequency one. Varying $s$ gives the
radial solution $(P_s,-Q_s)$, which grows logarithmically at infinity
by Lemma~\ref{lem:sc-ordering} and the logarithmic norm estimate above.

On each compact ratio interval $I$, the inverse image of $I$ under
the mass-ratio map is a compact subinterval of $\mathcal J$.
Consequently all fixed-order parameter estimates above are uniform,
and the decay estimates hold uniformly for every fixed exponent $m$ with
\begin{equation}\label{eq:decay-allowed}
 2<m<\min_{\kappa\in I}\{a_\kappa,b_\kappa\}.
\end{equation}

For the matching equations, define
\begin{equation}\label{eq:Dkappa}
\mathcal D_\kappa=a_\kappa b'(s_\kappa)-b_\kappa a'(s_\kappa)
=-b_\kappa^2\left.\frac{\dd}{\dd s}\frac{a(s)}{b(s)}\right|_{s=s_\kappa}.
\end{equation}
Proposition~\ref{prop:mass-coordinate} gives $\mathcal D_\kappa>0$,
uniformly bounded away from zero on $I$. Primes here denote derivatives
with respect to the initial value $s$.

At $s=0$, radial initial-value uniqueness gives $U_0=V_0=W$.
More generally, a finite-mass solution with $U-V\in L^\infty(\R^2)$
has equal logarithmic slopes by~\eqref{eq:entire-tail-u}--\eqref{eq:entire-tail-v}
after the common-center normalization. The mass identity gives $a=b=4$,
and Theorem~\ref{thm:known-entire}(ii) identifies the pair with a
common transform~\eqref{eq:entire-scaling} of $(W,W)$; hence $U=V$. Unequal masses instead
give an unbounded logarithmic difference.

To compute the parameter derivatives at the symmetric profile, let
\begin{equation}\label{eq:Z0-and-D}
Z_0(r)=\frac{8-r^2}{8+r^2},\qquad
Z_{\mathrm a}''+r^{-1}Z_{\mathrm a}'=e^WZ_{\mathrm a},\quad Z_{\mathrm a}(0)=1,\quad Z_{\mathrm a}'(0)=0.
\end{equation}
The radial integral equation and Lemma~\ref{lem:volterra} show
\begin{equation}\label{eq:D-tail}
Z_{\mathrm a}>0,\quad Z_{\mathrm a}'>0\ (r>0),\qquad
Z_{\mathrm a}(r)=d_*\log r+e_*+O(r^{-2}\log r),\quad
rZ_{\mathrm a}'(r)=d_*+O(r^{-2}\log r),
\end{equation}
where
\begin{equation}\label{eq:dstar}
d_*=\int_0^\infty r e^{W(r)}Z_{\mathrm a}(r)\dd r>0.
\end{equation}
Indeed, $rZ_{\mathrm a}'(r)=\int_0^r t e^WZ_{\mathrm a}$; the logarithmic bound makes the tail of this integral $O(r^{-2}\log r)$, and one more integration proves~\eqref{eq:D-tail}. Differentiating~\eqref{eq:radial-entire-ivp} at $s=0$ gives
\begin{equation}\label{eq:shape-derivative-symmetric}
\partial_sU_s\big|_{s=0}=\frac{Z_0+Z_{\mathrm a}}{2},\qquad
\partial_sV_s\big|_{s=0}=\frac{Z_0-Z_{\mathrm a}}{2}.
\end{equation}
Consequently,
\begin{equation}\label{eq:mass-derivative-symmetric}
a'(0)=-\frac{d_*}{2},\quad b'(0)=\frac{d_*}{2},\quad
\left.\frac{\dd}{\dd s}\frac ab\right|_{s=0}=-\frac{d_*}{4},\quad
\left.\frac{\dd s_\kappa}{\dd\kappa}\right|_{\kappa=1}=-\frac4{d_*}.
\end{equation}
The logarithmically growing pair $(Z_{\mathrm a},-Z_{\mathrm a})$ also appears in~\cite[Lemma~2.2]{CLZ2}.

\subsection{Finite-exponent radial profiles}\label{sec:radial}

For $m>1$, define
\begin{equation}\label{eq:Fm}
F_m(z)=\left(1+\frac zm\right)_+^m.
\end{equation}
For $q=\kappa p$ and an initial value $s>-q$, consider
\begin{equation}\label{eq:finite-cell}
\begin{cases}
-U''-r^{-1}U'=F_p(V),\\
-V''-r^{-1}V'=F_q(U),\\
U(0)=s,\quad V(0)=0,\quad U'(0)=V'(0)=0.
\end{cases}
\end{equation}
We denote this radial solution by $(U_{p,\kappa,s},V_{p,\kappa,s})$. Both components become negative for large $r$, so we use the powers of the positive parts in~\eqref{eq:finite-cell}.

\begin{lemma}\label{lem:finite-global}
Problem~\eqref{eq:finite-cell} has a unique regular solution on $[0,\infty)$. Both components are strictly decreasing on $(0,\infty)$ and eventually cross their respective levels $-q$ and $-p$. Once both crossings have occurred,
\begin{equation}\label{eq:finite-exact-tail}
U_{p,\kappa,s}(r)=-a_{p,\kappa}(s)\log r+c_{p,\kappa}(s),\qquad
V_{p,\kappa,s}(r)=-b_{p,\kappa}(s)\log r+d_{p,\kappa}(s),
\end{equation}
where
\begin{align}
a_{p,\kappa}(s)&=\int_0^\infty rF_p(V_{p,\kappa,s})\dd r,&
b_{p,\kappa}(s)&=\int_0^\infty rF_q(U_{p,\kappa,s})\dd r,\label{eq:finite-masses}\\
c_{p,\kappa}(s)&=s+\int_0^\infty r\log r\,F_p(V_{p,\kappa,s})\dd r,&
d_{p,\kappa}(s)&=\int_0^\infty r\log r\,F_q(U_{p,\kappa,s})\dd r.\label{eq:finite-tail-constants}
\end{align}
Both slopes are positive.
\end{lemma}
\begin{proof}
The integral formulation is
\[
U(r)=s-\int_0^r t\log(r/t)F_p(V(t))\dd t,\qquad
V(r)=-\int_0^r t\log(r/t)F_q(U(t))\dd t.
\]
The integral equations give a unique solution near zero by contraction. Since $s>-q$ and $V(0)=0$, both sources are positive near zero and nonnegative elsewhere. Thus $-rU'$ and $-rV'$ are positive and nondecreasing for $r>0$. In particular, $U\leq s$ and $V\leq0$. These bounds keep the sources bounded, so the solution extends to all finite radii.

For fixed $r_0>0$, the fluxes have positive lower bounds on $[r_0,\infty)$, so $U(r),V(r)\leq C-c\log r$. Both decreasing components cross their respective levels at a finite radius. Beyond the larger radius the sources vanish. Integrating gives~\eqref{eq:finite-exact-tail} and~\eqref{eq:finite-masses}--\eqref{eq:finite-tail-constants}.
\end{proof}

The crossing radii may diverge as $p\to\infty$. To control the tails
uniformly in $p$, we estimate the derivatives of $F_p$.

\subsubsection{Differentiation with respect to the exponent}\label{app:powers}

\begin{lemma}\label{lem:power-parameters}
Let $C_0$ and a positive integer $N$ be fixed, and let $\zeta\in(0,1)$. For $\rho\geq0$ define
\[
f(\rho,z)=(1+\rho z)_+^{1/\rho}\quad(\rho>0),\qquad f(0,z)=e^z.
\]
For sufficiently small $\rho_0>0$, the mixed derivatives of order at most $N$ are continuous across $1+\rho z=0$ and satisfy, for $0\leq\rho\leq\rho_0$ and $z\leq C_0$,
\begin{equation}\label{eq:power-parameter-bound}
|\partial_\rho^j\partial_z^\ell f(\rho,z)|
\leq C(1+|z|^{M_N})e^{(1-\zeta)z},\qquad j+\ell\leq N,
\end{equation}
for some integer $M_N$. At $\rho=0$ these are understood as right parameter derivatives. In particular,
\begin{equation}\label{eq:power-first-derivative}
\partial_\rho f(0,z)=-\tfrac12e^zz^2.
\end{equation}
\end{lemma}
\begin{proof}
For $z$ in a fixed bounded interval, the statement follows by the power series
\[
\rho^{-1}\log(1+\rho z)=z-\frac{\rho z^2}{2}+\frac{\rho^2z^3}{3}-\cdots,
\]
with its removable value at $\rho=0$. Only negative unbounded $z$ requires a uniform argument. Put $t=\rho z$.

On $-1/2\leq t\leq0$, write
\[
\rho^{-1}\log(1+\rho z)=z+\rho z^2 g(\rho z),
\qquad g(t)=\frac{\log(1+t)-t}{t^2}.
\]
After extension at $t=0$, $g$ and its derivatives of each fixed order are
bounded on this interval. Repeated differentiation of the exponential gives
terms bounded by $f$ times a polynomial in $|z|$, uniformly down to
$\rho=0$. Since $f\leq e^z$ for $z\leq0$, this proves~\eqref{eq:power-parameter-bound} there.

On $-1<t<-1/2$, set $a=1+t\in(0,1/2)$. Differentiating $f=a^{1/\rho}$ a fixed number of times gives finite sums bounded by
\[
C\rho^{-M}a^{-M}(1+|\log a|^M)a^{1/\rho}
\]
for an integer $M$ depending only on $N$. Here $|z|\geq(2\rho)^{-1}$, so powers of $\rho^{-1}$ can be bounded by powers of $|z|$. Split
$a^{1/\rho}=a^{\zeta/(2\rho)}a^{(1-\zeta/2)/\rho}$.
For small enough $\rho_0$, the first factor absorbs $a^{-M}(1+|\log a|^M)$ uniformly. The inequality $\log a\leq a-1$ gives
\[
a^{(1-\zeta/2)/\rho}\leq e^{(1-\zeta/2)z}\leq e^{(1-\zeta)z}
\quad(z<0).
\]
Taking $1/\rho_0$ sufficiently large relative to $N$ makes these derivatives tend to zero at $a=0$, where they agree with the derivatives of the zero extension. The bounded-$z$ expansion at $\rho=0$ gives~\eqref{eq:power-first-derivative}.
\end{proof}

Choose a compact interval $J\Subset\mathcal J$ containing all $s_\kappa$, $\kappa\in I$, in its interior. We take $J$ small enough that the sources have a common decay exponent greater than two.

\begin{proposition}\label{prop:finite-expansion}
Fix $m$ with $2<m<\min_{\kappa\in I}\{a_\kappa,b_\kappa\}$. The interval $J$ can be chosen so that, uniformly for $s\in J$, $\kappa\in I$ and large $p$,
\begin{equation}\label{eq:finite-decay}
F_p(V_{p,\kappa,s})+F_q(U_{p,\kappa,s})\leq C(1+r)^{-m}.
\end{equation}
For each integer $N\ge0$ and each $M>0$, the same decay holds for
$|F_p^{(j)}(V_{p,\kappa,s}(r)+h)|$ and $|F_q^{(j)}(U_{p,\kappa,s}(r)+h)|$,
uniformly for $0\le j\le N$ and $|h|\le M$, once $p$ is sufficiently large
depending also on $N$ and $M$.
In the norm defined by~\eqref{eq:log-norm}, the profiles satisfy
\begin{equation}\label{eq:finite-profile-expansion}
 \left\|(U_{p,\kappa,s},V_{p,\kappa,s})-(U_s,V_s)
       -p^{-1}(X_{\kappa,s},Y_{\kappa,s})\right\|_{\log}\le Cp^{-2}.
\end{equation}
The same bound holds for the $s$ derivative of the remainder.
The first corrections are the unique regular solutions of
\begin{equation}\label{eq:first-corrector}
\begin{cases}
-\Delta X_{\kappa,s}=e^{V_s}\big(Y_{\kappa,s}-\tfrac12V_s^2\big),\\
-\Delta Y_{\kappa,s}=e^{U_s}\big(X_{\kappa,s}-\tfrac1{2\kappa}U_s^2\big),\\
X_{\kappa,s}(0)=Y_{\kappa,s}(0)=0,\quad
X_{\kappa,s}'(0)=Y_{\kappa,s}'(0)=0.
\end{cases}
\end{equation}
In particular, in $C^1(J)$, uniformly for $\kappa\in I$,
\begin{align}
a_{p,\kappa}(s)&=a(s)+\frac{a^{(1)}(\kappa,s)}p+O(p^{-2}),&
b_{p,\kappa}(s)&=b(s)+\frac{b^{(1)}(\kappa,s)}p+O(p^{-2}),\label{eq:finite-mass-expansion}\\
c_{p,\kappa}(s)&=c(s)+O(p^{-1}),&
d_{p,\kappa}(s)&=d(s)+O(p^{-1}),\label{eq:finite-constant-expansion}
\end{align}
with
\begin{align}
a^{(1)}(\kappa,s)&=\int_0^\infty r e^{V_s}\big(Y_{\kappa,s}-V_s^2/2\big)\dd r,\label{eq:a-first}\\
b^{(1)}(\kappa,s)&=\int_0^\infty r e^{U_s}\big(X_{\kappa,s}-U_s^2/(2\kappa)\big)\dd r.\label{eq:b-first}
\end{align}
The limiting coefficients are smooth in the parameters. For each fixed order, the finite-exponent coefficients have continuous derivatives of that order once $p$ is sufficiently large.
\end{proposition}
\begin{proof}
Choose $m<m_1<m_2<\min_{\kappa\in I}\{a_\kappa,b_\kappa\}$.
At a common fixed radius both fluxes of the compact entire family exceed
$m_2$. Local continuous dependence, followed by flux monotonicity, gives
\begin{equation}\label{eq:finite-pointwise-log}
 U_{p,\kappa,s}(r),V_{p,\kappa,s}(r)\leq C-m_1\log r\qquad(r\geq1).
\end{equation}
Since $F_p(z)\leq e^z$, this proves the source bound. Integration gives
$|U|+|V|\leq C(1+\log(2+r))$. For each fixed $j$,
$|F_p^{(j)}(z)|\leq C_j e^{(1-j/p)z}$ for $z\leq C$ and large $p$.
Since $m_1>m$, this bounds the derivatives of $F_p$ and $F_q$ by $C(1+r)^{-m}$ at the profile values and after any bounded shift of those values.

Set $\rho=p^{-1}$ and write the sources as $f(\rho,V)$ and
$f(\rho/\kappa,U)$, with $f$ as in Lemma~\ref{lem:power-parameters}.
A dot denotes differentiation in $\rho$. On each finite radial interval,
\begin{equation}\label{eq:rho-derivative-equations}
 \begin{aligned}
 -\Delta\dot U&=f_z(\rho,V)\dot V+f_\rho(\rho,V),\\
 -\Delta\dot V&=f_z(\rho/\kappa,U)\dot U+
                         \kappa^{-1}f_\rho(\rho/\kappa,U),
 \end{aligned}
\end{equation}
with zero initial data. All coefficients have uniform integrable power
tails. The forcing terms, including their radial logarithmic moments,
are uniformly integrable by the power-parameter lemma and
\eqref{eq:finite-pointwise-log}. Lemma~\ref{lem:volterra} thus bounds
$(\dot U,\dot V)$ in $\|\cdot\|_{\log}$ independently of the finite
interval. At each further parameter differentiation the principal
coefficients are unchanged; the new forcing is a sum of power derivatives
times lower-order profile derivatives. Induction gives the same bound for
any prescribed finite number of derivatives in $(\rho,\kappa,s)$.
For each fixed order the logarithmic factors are absorbed by slightly decreasing the decay exponent. For differentiation in $s$ the initial data are $(1,0)$, to which the same Volterra estimate applies. The derivatives of the powers extend continuously by zero at their cutoffs.

In particular the second $\rho$ derivatives, also after one $s$
derivative, are bounded in $\|\cdot\|_{\log}$. The fundamental theorem
of calculus on finite intervals, followed by the uniform estimate, gives
\[
 \|\partial_\rho(U,V)(\rho_2)-\partial_\rho(U,V)(\rho_1)\|_{\log}
       \leq C|\rho_2-\rho_1|.
\]
Thus these derivatives converge in the full logarithmic norm as
$\rho\downarrow0$; local initial-value theory identifies their limit.
Taylor's formula in that norm now gives~\eqref{eq:finite-profile-expansion},
including its $s$ derivative. Since $f_\rho(0,z)=-\tfrac12z^2e^z$,
the first derivatives at zero solve~\eqref{eq:first-corrector}.
Finally integrate the source expansions against $r$ and $r\log r$.
The same uniform domination proves~\eqref{eq:finite-mass-expansion}--
\eqref{eq:b-first} and all stated parameter regularity.
\end{proof}

\begin{corollary}\label{cor:finite-tail-uniform}
Under the preceding assumptions, for all sufficiently large $r$,
\begin{equation}\label{eq:finite-uniform-tail}
\begin{aligned}
U_{p,\kappa,s}(r)&=-a_{p,\kappa}(s)\log r+c_{p,\kappa}(s)+O(r^{2-m}),\\
V_{p,\kappa,s}(r)&=-b_{p,\kappa}(s)\log r+d_{p,\kappa}(s)+O(r^{2-m}),
\end{aligned}
\end{equation}
with radial derivative errors $O(r^{1-m})$. The estimates are uniform and remain valid after a fixed finite number of parameter derivatives if the decay exponent is slightly decreased.
\end{corollary}
\begin{proof}
Subtract the infinite integrals in~\eqref{eq:finite-masses}--\eqref{eq:finite-tail-constants} from the integral equations. The remainder in the first component is bounded by
$C\int_r^\infty t\log(t/r)(1+t)^{-m}\dd t\leq Cr^{2-m}$.
The derivative formula follows by integrating the tail mass. Parameter derivatives introduce only logarithmic factors, which are absorbed by a smaller exponent.
\end{proof}

At $\kappa=1$ and $s=0$, the two corrections agree with the regular solution $w_1$ of
\begin{equation}\label{eq:w1}
-\Delta w_1-e^Ww_1=-\tfrac12e^WW^2,\qquad w_1(0)=w_1'(0)=0.
\end{equation}
Write $w_1(r)=\gamma\log r+O(1)$, which follows from Lemma~\ref{lem:volterra}. Since $-\Delta Z_0=e^WZ_0$, the Wronskian identity gives
\[
\left[r(w_1'Z_0-w_1Z_0')\right]'=\tfrac12r e^WW^2Z_0.
\]
The left-hand side integrates to $-\gamma$ at infinity. With $t=1+r^2/8$,
\[
\tfrac12\int_0^\infty r e^WW^2Z_0\dd r
=8\int_1^\infty(\log t)^2(2t^{-3}-t^{-2})\dd t=-12.
\]
Thus
\begin{equation}\label{eq:scalar-correction-constants}
w_1(r)=12\log r+O(1),\qquad
 a^{(1)}(1,0)=b^{(1)}(1,0)=-12,\qquad c(0)=d(0)=2\log8.
\end{equation}
These constants determine the constant term in the scalar concentration scale.

\subsection{Projection of the radial profiles}
Choose a compact configuration neighborhood $\K\Subset\Cc$ containing $\x^*$ in its interior. Fix $\rho_0>0$ such that $B_{4\rho_0}(\xi_i)$ are disjoint and contained in $\Om$ for all $\x\in\K$. Define
\begin{equation}\label{eq:eps-and-parameters}
\eps=\exp(-p\lambda_\kappa),\qquad
L_i=p\lambda_\kappa+\ell_i,\quad \delta_i=e^{-L_i},\qquad
s_i=s_\kappa+\frac{t_i}{p}.
\end{equation}
Initially $\ell_i,t_i$ range over fixed bounded sets, to be selected below. Thus $\delta_i/\eps$ stays between positive constants, uniformly on $I$.

The two equations~\eqref{eq:exact-prefactors-intro} determine the amplitudes uniquely:
\begin{align}
A_i&=\exp\left(\frac{2(p+1)L_i-p\log p-\log q}{pq-1}\right),\label{eq:Ai}\\
B_i&=\exp\left(\frac{2(q+1)L_i-q\log q-\log p}{pq-1}\right).\label{eq:Bi}
\end{align}
Abbreviate the radial solution at $s_i$ by $(U_i,V_i)$, with tail coefficients $a_i,b_i,c_i,d_i$, and set
\begin{equation}\label{eq:physical-cell}
\widehat u_i(x)=\frac{A_i}{q}\left(q+U_i\left(\frac{x-\xi_i}{\delta_i}\right)\right),\qquad
\widehat v_i(x)=\frac{B_i}{p}\left(p+V_i\left(\frac{x-\xi_i}{\delta_i}\right)\right).
\end{equation}
In the original variables they satisfy
\begin{equation}\label{eq:physical-cell-equation}
-\Delta\widehat u_i=(\widehat v_i)_+^p,\qquad
-\Delta\widehat v_i=(\widehat u_i)_+^q.
\end{equation}
Let $Pw$ be the Dirichlet projection, defined by $-\Delta Pw=-\Delta w$ in $\Om$ and $Pw=0$ on $\partial\Om$. The approximate solution is
\begin{equation}\label{eq:approximate}
\Ucal=\sum_iP\widehat u_i,\qquad \Vcal=\sum_iP\widehat v_i.
\end{equation}
Both functions are strictly positive, since every projected source is nonnegative and nonzero.

\begin{lemma}\label{lem:projection}
For any admissible decay exponent $m>2$,
\begin{align}
P\widehat u_i(x)
&=\frac{A_i}{q}\left[U_i\left(\frac{x-\xi_i}{\delta_i}\right)-c_i+a_iL_i-2\pi a_iH(x,\xi_i)\right]
+O(\eps^{m-2}/p),\label{eq:projection-u}\\
P\widehat v_i(x)
&=\frac{B_i}{p}\left[V_i\left(\frac{x-\xi_i}{\delta_i}\right)-d_i+b_iL_i-2\pi b_iH(x,\xi_i)\right]
+O(\eps^{m-2}/p).\label{eq:projection-v}
\end{align}
The errors are harmonic in $\Om$. For each $0<\alpha<\alpha_0$, their $C^{2,\alpha}(\overline\Om)$ norms are $O(\eps^{m-2}/p)$, after decreasing $m$ slightly if necessary. All derivatives here are in $x$ with the centers fixed. Away from $\xi_i$, the leading terms are
\begin{equation}\label{eq:projection-outer}
\frac{2\pi A_i a_i}{q}G(x,\xi_i),\qquad
\frac{2\pi B_i b_i}{p}G(x,\xi_i),
\end{equation}
with $C^1$ errors of the same order on closed sets a positive distance from the center, including fixed neighborhoods of the boundary.
\end{lemma}
\begin{proof}
On $\partial\Om$, Corollary~\ref{cor:finite-tail-uniform} gives
\[
\widehat u_i=\frac{A_i}{q}\left(q+c_i-a_iL_i+a_i\log\frac1{|x-\xi_i|}\right)
+O(\eps^{m-2}/p).
\]
Since $2\pi H(x,\xi_i)=\log(1/|x-\xi_i|)$ on the boundary, subtracting the corresponding harmonic function leaves boundary data of the indicated size. The maximum principle and interior estimates give~\eqref{eq:projection-u} and~\eqref{eq:projection-v}. Substitution of~\eqref{eq:finite-uniform-tail} gives the outer expansion.
For either radial remainder in~\eqref{eq:finite-uniform-tail}, its derivative
of order $j$ is bounded by $Cr^{2-m-j}$ for $0\leq j\leq3$.
The first derivative estimate follows from the tail integral and the second
from the radial equation. Differentiating that equation once more gives the
third, using $|U_i'|+|V_i'|\leq C/r$ and the bound on the derivatives of the powers.
On a fixed collar of $\partial\Omega$ all centers stay a positive distance away.
The radial remainder, after multiplication by $A_i/q$ and substitution
of $r=|x-\xi_i|/\delta_i$, has ambient derivatives through order three
bounded by $C\eps^{m-2}/p$ there. Its restriction to the
$C^{2,\alpha_0}$ boundary therefore has $C^{2,\alpha}$ norm of the same order.
The Laplacians on the two sides of~\eqref{eq:projection-u} agree. The boundary Schauder estimate for their harmonic difference gives the result, and the same argument proves~\eqref{eq:projection-v}.
\end{proof}

\subsection{Matching the two components}\label{sec:matching}
The constant parts of the two local projection errors vanish when
\begin{align}
0=\mathcal M_i^u={}&q+c_i-a_iL_i+2\pi a_iR(\xi_i)
-2\pi\sum_{j\ne i}\frac{A_j}{A_i}a_jG(\xi_i,\xi_j),\label{eq:matching-u}\\
0=\mathcal M_i^v={}&p+d_i-b_iL_i+2\pi b_iR(\xi_i)
-2\pi\sum_{j\ne i}\frac{B_j}{B_i}b_jG(\xi_i,\xi_j).\label{eq:matching-v}
\end{align}
We solve the two equations for the common scale and the initial value $s_i$ of the radial solution.

In the following formulas the coefficients of the entire solution and their $s$ derivatives are evaluated at $s=s_\kappa$. Set
\begin{align}
J_\kappa^u&=c(s_\kappa)-\frac{a^{(1)}(\kappa,s_\kappa)}{b_\kappa},&
J_\kappa^v&=d(s_\kappa)-\frac{b^{(1)}(\kappa,s_\kappa)}{b_\kappa},\label{eq:Jkappa}\\
\Lambda_\kappa&=\frac{J_\kappa^u b'(s_\kappa)-J_\kappa^v a'(s_\kappa)}{\mathcal D_\kappa},&
T_\kappa&=\frac{b_\kappa(a_\kappa J_\kappa^v-b_\kappa J_\kappa^u)}{\mathcal D_\kappa}.\label{eq:Lambda-T}
\end{align}
They are smooth for $\kappa>0$ and uniformly bounded on $I$. Equivalently,
\begin{equation}\label{eq:Lambda-T-system}
a_\kappa\Lambda_\kappa+\frac{a'(s_\kappa)}{b_\kappa}T_\kappa=J_\kappa^u,
\qquad
b_\kappa\Lambda_\kappa+\frac{b'(s_\kappa)}{b_\kappa}T_\kappa=J_\kappa^v.
\end{equation}
At the scalar value,~\eqref{eq:scalar-correction-constants} gives
\begin{equation}\label{eq:Lambda-scalar}
\Lambda_1=\frac32\log2+\frac34,\qquad T_1=0.
\end{equation}

\begin{proposition}\label{prop:matching}
For all sufficiently large $p$, equations~\eqref{eq:matching-u}--\eqref{eq:matching-v} have a unique solution near
\begin{equation}\label{eq:matching-leading}
\ell_i^0=2\pi\varphi_i(\x)+\Lambda_\kappa,\qquad t_i^0=T_\kappa.
\end{equation}
It satisfies
\begin{equation}\label{eq:matching-solution}
\ell_i=2\pi\varphi_i(\x)+\Lambda_\kappa+O(p^{-1}),\qquad
 t_i=T_\kappa+O(p^{-1}),
\end{equation}
uniformly on $\K\times I$. For fixed $p$ it is continuously differentiable in the configuration; the error in~\eqref{eq:matching-solution} is also $O(p^{-1})$ after one configuration derivative.
\end{proposition}
\begin{proof}
By Proposition~\ref{prop:finite-expansion},
\[
a_i=a_\kappa+\frac{a'(s_\kappa)t_i+a^{(1)}(\kappa,s_\kappa)}p+O(p^{-2}),
\]
and similarly for $b_i$. Also $c_i=c(s_\kappa)+O(p^{-1})$, $d_i=d(s_\kappa)+O(p^{-1})$. The amplitude formulas give $A_j/A_i=1+O(p^{-1})$, $B_j/B_i=1+O(p^{-1})$, with the same bounds for the relevant parameter derivatives. Using $a_\kappa/b_\kappa=\kappa$ and $L_i=p/b_\kappa+\ell_i$, we obtain
\begin{align}
\mathcal M_i^u&=J_\kappa^u-a_\kappa\ell_i-\frac{a'(s_\kappa)}{b_\kappa}t_i
+2\pi a_\kappa\varphi_i(\x)+O(p^{-1}),\label{eq:Mu-expanded}\\
\mathcal M_i^v&=J_\kappa^v-b_\kappa\ell_i-\frac{b'(s_\kappa)}{b_\kappa}t_i
+2\pi b_\kappa\varphi_i(\x)+O(p^{-1}).\label{eq:Mv-expanded}
\end{align}
The remainders are $O(p^{-1})$ in $C^1$ with respect to
$(\ell,t,\x)$, uniformly for $\kappa\in I$. Indeed, write
$a_{p,\kappa}(s)=a(s)+p^{-1}a^{(1)}(\kappa,s)+e_{p,\kappa}(s)$,
where $\|e_{p,\kappa}\|_{C^1(J)}\leq Cp^{-2}$.
Substituting $s=s_\kappa+t_i/p$ and differentiating in $t_i$ gives
\[
 a_{p,\kappa}(s_\kappa+t_i/p)
 =a_\kappa+p^{-1}\big(a'(s_\kappa)t_i+
       a^{(1)}(\kappa,s_\kappa)\big)+O(p^{-2}).
\]
The remainder and its $t_i$ derivative are both bounded by $Cp^{-2}$.
Multiplication by $L_i=p/b_\kappa+\ell_i$ therefore leaves a
$C^1$ error of order $p^{-1}$. The same argument applies to $b_i$,
and the tail constants have $C^1$ errors of order $p^{-1}$.
Set $\alpha_{p,q}=2(p+1)/(pq-1)$ and $\beta_{p,q}=2(q+1)/(pq-1)$.
The ratios $A_j/A_i=\exp[\alpha_{p,q}(\ell_j-\ell_i)]$ and
$B_j/B_i=\exp[\beta_{p,q}(\ell_j-\ell_i)]$ give the same error bound for
the interaction terms and their derivatives, since both exponents are
$O(p^{-1})$. The limiting Jacobian for $(\ell_i,t_i)$ is
\begin{equation}\label{eq:matching-Jacobian}
\begin{pmatrix}
-a_\kappa&-a'(s_\kappa)/b_\kappa\\
-b_\kappa&-b'(s_\kappa)/b_\kappa
\end{pmatrix},\qquad
\det=\frac{\mathcal D_\kappa}{b_\kappa}>0.
\end{equation}
The off-diagonal blocks coupling distinct centers are $O(p^{-1})$. The limiting matrix is uniformly invertible on $I$, so the implicit function theorem gives a solution near
\eqref{eq:matching-leading}. For its derivative estimate, write
$z=(\ell_1,t_1,\ldots,\ell_k,t_k)$, let $z^0(\x)$ be the vector in
\eqref{eq:matching-leading}, and let $\mathbb B_\kappa$ be the
block diagonal matrix whose blocks are the negatives of
\eqref{eq:matching-Jacobian}. The matching system takes the form
\[
 \mathbb B_\kappa(z-z^0(\x))=\mathcal E_p(z,\x),
 \qquad \|\mathcal E_p\|_{C^1}\leq C/p.
\]
For a configuration coordinate $\nu$, differentiation gives
\[
 (\mathbb B_\kappa-D_z\mathcal E_p)
       (\partial_\nu z-\partial_\nu z^0)
 =\partial_\nu\mathcal E_p+
       D_z\mathcal E_p\,\partial_\nu z^0,
\]
where $\partial_\nu\mathcal E_p$ holds $z$ fixed. The matrix on
the left is uniformly invertible and the right side is $O(p^{-1})$.
This proves the stated $C^1$ error. Since $t_i^0=T_\kappa$ is
independent of the configuration, it also gives
$\partial_\nu L_i=2\pi\partial_\nu\varphi_i+O(p^{-1})$ and
$\partial_\nu s_i=O(p^{-2})$.
\end{proof}

In what follows we take the parameters from Proposition~\ref{prop:matching}.

\begin{lemma}\label{lem:geometric-error}
For $x\in B_{3\rho_0}(\xi_i)$,
\begin{equation}\label{eq:local-matched}
\Ucal(x)=\widehat u_i(x)+\frac{A_i}{q}E_i^u(x)+O(\eps^{m-2}/p),\qquad
\Vcal(x)=\widehat v_i(x)+\frac{B_i}{p}E_i^v(x)+O(\eps^{m-2}/p),
\end{equation}
where $E_i^u(\xi_i)=E_i^v(\xi_i)=0$ and
\begin{equation}\label{eq:E-lipschitz}
|E_i^u(x)|+|E_i^v(x)|\leq C|x-\xi_i|,\qquad
|\nabla E_i^u(x)|+|\nabla E_i^v(x)|\leq C.
\end{equation}
One may take
\begin{equation}\label{eq:Eu-formula}
\begin{aligned}
E_i^u(x)={}&-2\pi a_i\big(H(x,\xi_i)-R(\xi_i)\big)\\
&+2\pi\sum_{j\ne i}\frac{A_j}{A_i}a_j
\big(G(x,\xi_j)-G(\xi_i,\xi_j)\big),
\end{aligned}
\end{equation}
with the analogous expression using $B,b$ for $E_i^v$.
\end{lemma}
\begin{proof}
In $B_{3\rho_0}(\xi_i)$ use~\eqref{eq:projection-u}--\eqref{eq:projection-v}
for the $i$th profile and~\eqref{eq:projection-outer} for the others.
The matching equations cancel the constant terms. The derivatives of $H$
and of $G(\cdot,\xi_j)$ for $j\ne i$ are uniformly bounded there, which
gives~\eqref{eq:E-lipschitz}.
\end{proof}

\section{Construction of multi-peak solutions}
\label{sec:construction-proof}\label{sec:errors}
\subsection{Error estimates and exterior convergence}

Fix $\sigma_0,m,m_1,m_2$ and $\eta$ satisfying
\begin{equation}\label{eq:exponent-choices}
0<\sigma_0<1,\qquad
2+\sigma_0<m<m_1<m_2<\min_{\kappa\in I}\{a_\kappa,b_\kappa\},\qquad
0<\eta<\min\{1,m-2-\sigma_0\}.
\end{equation}
We use $m_2$ for the radial flux estimates, leaving decay of order
$(1+|y|)^{-m}$ after differentiating the powers. Set
\begin{equation}\label{eq:weight}
\omega_\eps(x)=1+\sum_{i=1}^k
\frac1{\delta_i^2(1+|x-\xi_i|/\delta_i)^{2+\sigma_0}},\qquad
\|h\|_* =\sup_{x\in\Om}\frac{|h(x)|}{\omega_\eps(x)}.
\end{equation}
The norm of a pair is the sum of the component norms. Elementary integration gives
\begin{equation}\label{eq:weight-integrals}
\int_\Om\omega_\eps\leq C,\qquad
\int_\Om(1+|\log|x-\xi_i||)\omega_\eps(x)\dd x\leq Cp.
\end{equation}
The factor $p$ comes from $\log(1/\delta_i)=O(p)$.

Write $\mathcal R=(\mathcal R_1,\mathcal R_2)$ for the residual, where
\begin{equation}\label{eq:residual-def}
\mathcal R_1=-\Delta\Ucal-\Vcal^p,\qquad
\mathcal R_2=-\Delta\Vcal-\Ucal^q,
\end{equation}
and set
\begin{equation}\label{eq:potentials}
\Acal=p\Vcal^{p-1},\qquad \Bcal=q\Ucal^{q-1}.
\end{equation}
For an exact local radial profile write
\begin{equation}\label{eq:local-potentials}
\Acal_i=p(\widehat v_i)_+^{p-1},\qquad
\Bcal_i=q(\widehat u_i)_+^{q-1}.
\end{equation}

\begin{lemma}\label{lem:residual}
Uniformly for $\x\in\K$, $\kappa\in I$ and all large $p$,
\begin{equation}\label{eq:residual-est}
\|\mathcal R_1\|_*+\|\mathcal R_2\|_*\leq C\eps^\eta/p.
\end{equation}
Moreover,
\begin{equation}\label{eq:potential-bound}
\Acal+\Bcal\leq C\sum_i\delta_i^{-2}
(1+|x-\xi_i|/\delta_i)^{-m}+r_p(x),
\end{equation}
where $r_p\geq0$ is supported away from the smaller core neighborhoods and
$\|r_p\|_\infty=o(\eps^M)$ for every fixed $M>0$. The local discrepancy satisfies
\begin{equation}\label{eq:potential-difference}
\int_{B_{3\rho_0}(\xi_i)}\big(|\Acal-\Acal_i|+|\Bcal-\Bcal_i|\big)\dd x
\leq C\eps^\eta.
\end{equation}
\end{lemma}
\begin{proof}
In $B_{3\rho_0}(\xi_i)$, write $y=(x-\xi_i)/\delta_i$ and
$e_i=p\Vcal/B_i-p-V_i(y)$. By~\eqref{eq:local-matched},
$e_i=E_i^v+O(\eps^{m-2})$. The difference $(\widehat v_i)_+^p-\Vcal^p$ is
\[
B_i^p\big(F_p(V_i)-F_p(V_i+e_i)\big).
\]
Here $B_i^p=A_i/(q\delta_i^2)$ and
$|e_i|\leq C(\delta_i|y|+\eps^{m-2})$. By the derivative estimate in
Proposition~\ref{prop:finite-expansion}, dividing by the $i$th term of
$\omega_\eps$ bounds the quotient by
\begin{equation}\label{eq:residual-inner-calculation}
\frac Cp\frac{\delta_i|y|+\eps^{m-2}}{(1+|y|)^{m-2-\sigma_0}}
\leq C\eps^\eta/p,\qquad |y|\leq 3\rho_0/\delta_i.
\end{equation}
Indeed, $\sup_{0\leq r\leq C/\delta}\delta r/(1+r)^{m-2-\sigma_0}$ is bounded by a constant times $\delta^{\min\{1,m-2-\sigma_0\}}$. The strict upper bound in the choice of $\eta$ then gives the required estimate.
The other radial sources on this ball are $O(\eps^{m-2}/p)$ by their far-field decay. Outside the fixed balls around the centers, $\Ucal,\Vcal=O(p^{-1})$, so their powers are smaller than every fixed exponential in $p$, whereas the unprojected radial sources are $O(\eps^{m-2}/p)$. This proves~\eqref{eq:residual-est}. The second component is treated with $q=\kappa p$ and the same constants.

The local exact coefficients obey
\[
\delta_i^2\Acal_i=\frac{pA_i}{qB_i}F_p'(V_i),\qquad
\delta_i^2\Bcal_i=\frac{qB_i}{pA_i}F_q'(U_i).
\]
The factors $pA_i/(qB_i)$ and $qB_i/(pA_i)$ are uniformly bounded above and away from zero. Using~\eqref{eq:local-matched} and the bounds on $F_p''$ and $F_q''$, we obtain
\begin{equation}\label{eq:potential-pointwise-difference}
|\Acal-\Acal_i|+|\Bcal-\Bcal_i|
\leq C\delta_i^{-2}\big(\delta_i|y|+\eps^{m-2}\big)(1+|y|)^{-m}.
\end{equation}
Integrating gives a bound by
\[
C\delta_i\int_0^{C/\delta_i}r^2(1+r)^{-m}\dd r+C\eps^{m-2}.
\]
The first term is $O(\delta_i)$ for $m>3$, $O(\delta_i\log(1/\delta_i))$ for $m=3$, and $O(\delta_i^{m-2})$ for $2<m<3$. Each is $O(\eps^\eta)$ by~\eqref{eq:exponent-choices}, which proves~\eqref{eq:potential-difference}. The same local estimates give~\eqref{eq:potential-bound} inside the balls. Outside them, $\Ucal,\Vcal=O(p^{-1})$, so $p\Vcal^{p-1}$ and $q\Ucal^{q-1}$ decay faster than any exponential in $p$.
\end{proof}

\begin{remark}\label{rem:slow-tails}
When the smaller of $a_\kappa,b_\kappa$ is at most three, as can occur for $\kappa\ne1$, the corresponding source of the limiting profile has infinite first moment. Truncating the integral in~\eqref{eq:potential-pointwise-difference} gives the bound $\eps^\eta$, which still tends to zero after multiplication by the factor $p$ in the linear estimate.
\end{remark}

\begin{lemma}\label{lem:signed-green}
Suppose $\xi_{i,n}\to\xi_i$ for $1\le i\le k$, where the $\xi_i$ are
distinct points of $\Omega$. Let
$f_n\in L^\infty(\Om)$ satisfy $\int_\Om|f_n|\leq C$.
Suppose $f_n\,\dd x\rightharpoonup0$ as finite signed measures on
$\overline\Om$, and, for every fixed $r>0$,
\[
 \|f_n\|_{L^\infty(\Om\setminus\bigcup_i B_r(\xi_i))}\longrightarrow0.
\]
Then $(-\Delta_D)^{-1}f_n\to0$ in $C^1$ on every closed set a positive
distance from all $\xi_i$, including portions of $\partial\Om$.
The assumed weak convergence also follows if $\delta_{i,n}\to0$,
\begin{equation}\label{eq:absolute-source-tightness}
 \lim_{R\to\infty}\limsup_{n\to\infty}
 \int_{\Om\setminus\bigcup_iB_{R\delta_{i,n}}(\xi_{i,n})}
             |f_n(x)|\dd x=0,
\end{equation}
and the integral of $f_n$ on each of the fixed disjoint balls around the centers tends to zero.
\end{lemma}
\begin{proof}
Fix a closed set $K$ away from the centers. Choose smooth functions $\zeta_i$ supported in mutually disjoint balls away from $K$ and equal to one on smaller balls about $\xi_i$. Since $(1-\sum_i\zeta_i)f_n$ tends to zero in $L^\infty$, its Green potential tends to zero in $C^1(\overline\Om)$ by the $W^{2,r}$ estimate with $r>2$. For $j=0,1$ the kernel
$D_x^jG(x,y)\zeta_i(y)$ is smooth and uniformly continuous on the
product of $K$ and the cutoff support. Weak convergence of the signed
measures, the uniform total-variation bound and a finite uniform
approximation of this family of kernels imply
\[
 \sup_{x\in K}\left|\int D_x^jG(x,y)\zeta_i(y)f_n(y)\dd y\right|
 \longrightarrow0.
\]
Away from the pole the same kernels extend continuously to the boundary.
To deduce weak convergence from~\eqref{eq:absolute-source-tightness},
test against a continuous function. Replacing it on each rescaled ball
by its value at $\xi_i$ introduces an error tending to zero for fixed
$R$, by uniform continuity and the total-variation bound. The remaining
mass outside these balls tends to zero as $R\to\infty$, while the signed
mass on each fixed ball tends to zero by hypothesis.
\end{proof}

\subsection{The linear projected problem}\label{sec:linear}
Choose a smooth radial cutoff $0\le\chi\le1$ equal to one for $r\leq\rho_0$
and zero for $r\geq2\rho_0$. Write $\chi_i(x)=\chi(|x-\xi_i|)$ and set
\begin{equation}\label{eq:translation-weights}
Z_\ell(y)=\frac{y_\ell}{8+|y|^2},\qquad
Q_{i\ell}(x)=\chi_i(x)\delta_i^{-2}e^{W((x-\xi_i)/\delta_i)}
Z_\ell((x-\xi_i)/\delta_i),\quad \ell=1,2.
\end{equation}
The weights defined using $W$ have a nonzero pairing with the common translation modes of every radial profile in the compact family.

For a pair $h=(h_1,h_2)$, consider
\begin{equation}\label{eq:projected-linear}
\begin{cases}
-\Delta\phi-\Acal\psi=h_1+\displaystyle\sum_{i,\ell}c_{i\ell}Q_{i\ell},&x\in\Om,\\
-\Delta\psi-\Bcal\phi=h_2+\displaystyle\sum_{i,\ell}c_{i\ell}Q_{i\ell},&x\in\Om,\\
\phi=\psi=0,&x\in\partial\Om,\\
\displaystyle\int_\Om Q_{i\ell}(\phi+\psi)\dd x=0,&i=1,\ldots,k,\quad\ell=1,2.
\end{cases}
\end{equation}
The two equations share the multiplier for each translation. If $(T^u,T^v)$ solves the local linearized system, $(T^v,T^u)$ solves its adjoint by~\eqref{eq:ordered-linearization-hessian}.

\begin{proposition}\label{prop:linear-inverse}
For all sufficiently large $p$ and every $h\in C(\overline\Om)^2$, problem~\eqref{eq:projected-linear} has a unique solution. Its components $\phi,\psi$ belong to $W^{2,r}(\Om)\cap H_0^1(\Om)$ for every finite $r>1$ and satisfy
\begin{align}
\|\phi\|_\infty+\|\psi\|_\infty&\leq Cp(\|h_1\|_*+\|h_2\|_*),\label{eq:linear-inverse-est}\\
\sum_{i,\ell}|c_{i\ell}|&\leq C\big(\|h_1\|_*+\|h_2\|_*+
\eps^\eta(\|\phi\|_\infty+\|\psi\|_\infty)\big).\label{eq:multiplier-est}
\end{align}
The constants are uniform on $\K\times I$. For fixed $p$ the solution operator in these spaces and the multipliers depend continuously on $(\x,\kappa)$.
\end{proposition}

\begin{proof}[Proof of Proposition~\ref{prop:linear-inverse}]
We first estimate the multipliers using the translation derivatives
\begin{equation}\label{eq:exact-translations}
T_{i\ell}^u=p\delta_i\partial_{x_\ell}\widehat u_i,\qquad
T_{i\ell}^v=p\delta_i\partial_{x_\ell}\widehat v_i.
\end{equation}
Differentiating~\eqref{eq:physical-cell-equation} gives
\[
-\Delta T_{i\ell}^u=\Acal_iT_{i\ell}^v,\qquad
-\Delta T_{i\ell}^v=\Bcal_iT_{i\ell}^u.
\]
Both functions are uniformly bounded. On each fixed annulus about $\xi_i$ they and their first derivatives are $O(\eps)$. In the rescaled variables they converge to
\begin{equation}\label{eq:translation-limits}
(c_\kappa^u\partial_\ell U_{s_\kappa},
 c_\kappa^v\partial_\ell V_{s_\kappa}),\qquad
c_\kappa^u=\frac{A_\kappa}{\kappa},\quad c_\kappa^v=B_\kappa.
\end{equation}
Test the first equation of~\eqref{eq:projected-linear} against $\chi_iT_{i\ell}^v$, the second against $\chi_iT_{i\ell}^u$, and add. The exact local potentials cancel. The coefficient discrepancies are bounded by~\eqref{eq:potential-difference} times the supremum norm of $(\phi,\psi)$. Terms containing derivatives of $\chi_i$ are $O(\eps)$ times that norm, after integration by parts places all derivatives on the test functions. The source contribution is at most $C(\|h_1\|_*+\|h_2\|_*)$, since the testing functions are bounded and~\eqref{eq:weight-integrals} holds.

Since the cutoffs have disjoint supports, the matrix of coefficients of the multipliers is block diagonal. Its $i$th block converges to a diagonal matrix with both entries equal to
\begin{equation}\label{eq:translation-Gram}
g_\kappa=\int_{\R^2}e^W Z_1
\big(c_\kappa^u\partial_1U_{s_\kappa}+c_\kappa^v\partial_1V_{s_\kappa}\big)\dd y<0.
\end{equation}
Radiality makes the off-diagonal entries zero and the two diagonal entries equal. Strict negativity follows from the strict radial decrease of both profiles. Continuity and compactness give $\inf_{\kappa\in I}|g_\kappa|>0$. The matrix is therefore invertible for large $p$, proving~\eqref{eq:multiplier-est}.

For the exterior estimate, choose $R_0$ large, independently of $p$, and put
\[
D_{R_0}=\Om\setminus\bigcup_i\overline{B_{R_0\delta_i}(\xi_i)}.
\]
Using the torsion function $\tau_\Om$ from
Subsection~\ref{sec:pde-peak-necessary}, define on $D_{R_0}$ the barrier
\begin{equation}\label{eq:barrier-function}
\mathfrak b_{R_0}(x)=1+\tau_\Om(x)+\sum_i
\left[1-\left(\frac{R_0\delta_i}{|x-\xi_i|}\right)^{\sigma_0}\right].
\end{equation}
The barrier is bounded above and below by positive constants independent of $p$, and
\[
-\Delta\left[1-(R_0\delta_i/r)^{\sigma_0}\right]
=\sigma_0^2(R_0\delta_i)^{\sigma_0} r^{-2-\sigma_0}.
\]
By~\eqref{eq:potential-bound}, first taking $R_0$ sufficiently large and then $p$ large gives
\begin{equation}\label{eq:barrier-inequality}
[-\Delta-(\Acal+\Bcal)]\mathfrak b_{R_0}\geq c\omega_\eps
\quad\hbox{on }D_{R_0}.
\end{equation}
Indeed, for the $i$th tail the ratio of the negative potential contribution to the corresponding positive radial term is at most
$C R_0^{-\sigma_0}(|x-\xi_i|/\delta_i)^{-(m-2-\sigma_0)}\leq C R_0^{-(m-2)}$.
The remaining terms on the fixed region are absorbed by $-\Delta\tau_\Om=1$.

Kato's inequality gives a scalar differential inequality for $|\phi|+|\psi|$. The positive supersolution~\eqref{eq:barrier-inequality} supplies the comparison principle; equivalently one divides by $\mathfrak b_{R_0}$ to obtain an operator with positive zeroth-order coefficient. Since $|Q_{i\ell}|\leq C\omega_\eps$, this yields
\begin{equation}\label{eq:outer-linear-control}
\|(\phi,\psi)\|_\infty\leq C\left[
\max_i\|(\phi,\psi)\|_{L^\infty(B_{R_0\delta_i}(\xi_i))}
+\|h\|_*+\sum_{i,\ell}|c_{i\ell}|\right].
\end{equation}

Suppose~\eqref{eq:linear-inverse-est} fails. By normalization there are sequences such that
\begin{equation}\label{eq:linear-contradiction}
\|\phi\|_\infty+\|\psi\|_\infty=1,\qquad
p(\|h_1\|_*+\|h_2\|_*)\longrightarrow0.
\end{equation}
After passing to a subsequence, $\kappa\to\bar\kappa\in I$ and the configurations converge in $\K$. The multiplier estimate gives
\begin{equation}\label{eq:multipliers-small}
p\sum|c_{i\ell}|\longrightarrow0.
\end{equation}
In rescaled coordinates about $\xi_i$,
\[
\delta_i^2\Acal\longrightarrow\frac{c_{\bar\kappa}^u}{c_{\bar\kappa}^v}e^{V_{s_{\bar\kappa}}},\qquad
\delta_i^2\Bcal\longrightarrow\frac{c_{\bar\kappa}^v}{c_{\bar\kappa}^u}e^{U_{s_{\bar\kappa}}}.
\]
Local elliptic estimates give a bounded limiting solution. Dividing the two components respectively by $c_{\bar\kappa}^u,c_{\bar\kappa}^v$ reduces its equation to~\eqref{eq:entire-linear}. Theorem~\ref{thm:known-entire}(iii) applies. The orthogonality conditions pass to the limit by the integrable tail of the fixed weights and remove the translations, using~\eqref{eq:translation-Gram}. Thus, for some $\gamma_i\in\R$,
\begin{equation}\label{eq:linear-inner-radial}
\begin{aligned}
\phi(\xi_i+\delta_i y)&\longrightarrow\gamma_i c_{\bar\kappa}^u Z_U(y),\\
\psi(\xi_i+\delta_i y)&\longrightarrow\gamma_i c_{\bar\kappa}^v Z_V(y),
\end{aligned}\qquad
Z_U=2+y\cdot\nabla U_{s_{\bar\kappa}},\quad
Z_V=2+y\cdot\nabla V_{s_{\bar\kappa}}.
\end{equation}
The convergence holds in $C^1$ on compact sets.

Let the full right-hand sides of the Laplace equations be
\begin{equation}\label{eq:total-linear-sources}
f_1=\Acal\psi+h_1+\sum c_{i\ell}Q_{i\ell},\qquad
f_2=\Bcal\phi+h_2+\sum c_{i\ell}Q_{i\ell}.
\end{equation}
They have uniformly bounded $L^1$ norms. For a radial entire profile,
\begin{equation}\label{eq:zero-dilation-masses}
\int_{\R^2} e^V(2+rV')=0,\qquad
\int_{\R^2} e^U(2+rU')=0,
\end{equation}
because these integrands are $\operatorname{div}(ye^V)$ and $\operatorname{div}(ye^U)$ and the boundary terms tend to zero. The potential tails are uniformly integrable, so~\eqref{eq:linear-inner-radial} implies
\begin{equation}\label{eq:individual-masses-o1}
M_i^1:=\int_{B_{3\rho_0}(\xi_i)}f_1\longrightarrow0,\qquad
M_i^2:=\int_{B_{3\rho_0}(\xi_i)}f_2\longrightarrow0.
\end{equation}
The absolute tails of the potential terms are uniformly integrable, and the $h$ and multiplier terms have vanishing $L^1$ norms by~\eqref{eq:weight-integrals}, \eqref{eq:linear-contradiction} and~\eqref{eq:multipliers-small}. Hence the signed sources converge weakly to zero. They are small uniformly on fixed sets away from all centers. Applying Lemma~\ref{lem:signed-green} gives
\begin{equation}\label{eq:linear-outer-zero}
\phi,\psi\longrightarrow0\quad\hbox{in }C^1
\text{ on every fixed set away from the centers.}
\end{equation}
The circles $\partial B_{3\rho_0}(\xi_i)$ stay a fixed distance from the
limiting centers, so the convergence also holds there.

To determine $\gamma_i$ we use the scaling of the radial equations at finite $p,q$. Its exponents are
\begin{equation}\label{eq:finite-scaling-exponents}
\alpha_{p,q}=\frac{2(p+1)}{pq-1},\qquad
\beta_{p,q}=\frac{2(q+1)}{pq-1}.
\end{equation}
Set
\begin{equation}\label{eq:exact-dilations}
S_i^u=p\big[\alpha_{p,q}\widehat u_i+(x-\xi_i)\cdot\nabla\widehat u_i\big],\qquad
S_i^v=p\big[\beta_{p,q}\widehat v_i+(x-\xi_i)\cdot\nabla\widehat v_i\big].
\end{equation}
The identities $\alpha_{p,q}+2=p\beta_{p,q}$ and $\beta_{p,q}+2=q\alpha_{p,q}$ show that this pair solves the exact local linearized system. It is uniformly bounded on $B_{3\rho_0}(\xi_i)$. At its boundary the two functions are constant, denoted by $s_i^u,s_i^v$, and
\begin{equation}\label{eq:dilation-boundary}
\begin{aligned}
s_i^u&\longrightarrow-c_{\bar\kappa}^u a_{\bar\kappa},&
s_i^v&\longrightarrow-c_{\bar\kappa}^v b_{\bar\kappa},\\
\partial_\nu S_i^u&=O(p^{-1}),&
\partial_\nu S_i^v&=O(p^{-1}).
\end{aligned}
\end{equation}
Indeed the radial expansions at the fixed radius $\rho_*=3\rho_0$ give
\begin{equation}\label{eq:exact-boundary-dilation-formula}
\begin{aligned}
 s_i^u&=\frac{pA_i}{q}
  \left[\alpha_{p,q}\big(q+c_i-a_iL_i-a_i\log\rho_*\big)-a_i\right]
       +O(\eps^{m-2}),\\
 s_i^v&=B_i
  \left[\beta_{p,q}\big(p+d_i-b_iL_i-b_i\log\rho_*\big)-b_i\right]
       +O(\eps^{m-2}).
\end{aligned}
\end{equation}
The bracketed expressions involving $q+c_i-a_iL_i$ and
$p+d_i-b_iL_i$ are bounded by the matching equations. Since
$\alpha_{p,q},\beta_{p,q}=O(p^{-1})$, the limiting values in
\eqref{eq:dilation-boundary} follow. Differentiating the radial tails
at this fixed physical radius gives
\[
 \partial_\nu S_i^u=-\frac{pA_i}{q}\frac{\alpha_{p,q}a_i}{\rho_*}
       +O(\eps^{m-2}),\qquad
 \partial_\nu S_i^v=-B_i\frac{\beta_{p,q}b_i}{\rho_*}
       +O(\eps^{m-2}).
\]
Taking the inner limit first and then sending the rescaled radius to
infinity would give $c_{\bar\kappa}^u(2-a_{\bar\kappa})$ and
$c_{\bar\kappa}^v(2-b_{\bar\kappa})$. Green's identity on the physical
ball uses the values in~\eqref{eq:exact-boundary-dilation-formula}.

Test the two equations of~\eqref{eq:projected-linear} on $B_{3\rho_0}(\xi_i)$ against $S_i^v,S_i^u$, respectively, and add. The local exact potentials cancel. The coefficient discrepancy is $O(\eps^\eta)=o(p^{-1})$; the $h$ terms are $o(p^{-1})$ by~\eqref{eq:linear-contradiction}. Every multiplier integral associated with the $i$th peak vanishes exactly by oddness of $Q_{i\ell}$ and radiality of the test functions. Other multipliers have disjoint support. Green's identity therefore yields
\[
s_i^vM_i^1+s_i^uM_i^2
+\int_{\partial B_{3\rho_0}(\xi_i)}
\big(\phi\partial_\nu S_i^v+\psi\partial_\nu S_i^u\big)\dd s=o(p^{-1}).
\]
The boundary integral is $o(p^{-1})$ by~\eqref{eq:linear-outer-zero} and~\eqref{eq:dilation-boundary}. Hence
\begin{equation}\label{eq:weighted-mass-small}
s_i^vM_i^1+s_i^uM_i^2=o(p^{-1}).
\end{equation}

To pass to the limit in Green's formula, we need the following local estimate.

\begin{lemma}
\label{lem:core-logarithmic-integrability}
Let $D_i=B_{3\rho_0}(\xi_i)$ and write
$\vartheta_i(x)=\log(|x-\xi_i|/\delta_i)$. For $R\geq2$,
\begin{align}
 &\int_{D_i\setminus B_{R\delta_i}(\xi_i)}
       (1+|\vartheta_i|)(\Acal+\Bcal)\dd x
 \leq C R^{2-m}(1+\log R)+C p\eps^{m-2},
 \label{eq:core-logarithmic-tail}\\
 &\int_{D_i}|\vartheta_i|\,|h|\dd x\leq Cp\|h\|_*,
 \qquad
 \int_{D_i}|\vartheta_i|\,|Q_{i\ell}|\dd x\leq C.
 \label{eq:core-logarithmic-forcing}
\end{align}
The constants are uniform on the fixed compact parameter sets.
Fix $i$ and take $c_p=\Acal$ or $\Bcal$. Suppose $w_p$ is uniformly
bounded, $w_p(\xi_i+\delta_i\,\cdot)\to w$ locally uniformly and
$\delta_i^2 c_p(\xi_i+\delta_i\,\cdot)\to c$ in $L^1_{\mathrm{loc}}(\R^2)$. Then
\[
 \int_{D_i}\vartheta_i c_p w_p\dd x
 \longrightarrow \int_{\R^2}\log|y|\,c(y)w(y)\dd y .
\]
\end{lemma}
\begin{proof}
For the term with index $i$ in~\eqref{eq:potential-bound}, set $x=\xi_i+\delta_i y$ to bound the integral by
\[
 C\int_R^\infty (1+\log r)r(1+r)^{-m}\dd r
 \leq C R^{2-m}(1+\log R).
\]
Every other center is a fixed positive distance from $D_i$, so its
potential contribution on this ball is $O(\eps^{m-2})$.
Moreover,
\[
 \int_{D_i}(1+|\vartheta_i(x)|)\dd x\leq C(1+L_i)\leq Cp.
\]
The remainder $r_p$ in~\eqref{eq:potential-bound} satisfies the same
bound after increasing $p$, by its stated decay for every fixed
power of $\eps$. This proves~\eqref{eq:core-logarithmic-tail}.
For the $i$th term of the weight, the same change of variables gives the finite integral
\[
 \int_{\mathbb R^2}|\log|y||
                  (1+|y|)^{-2-\sigma_0}\dd y<\infty.
\]
The constant and the terms with $j\ne i$ contribute at most $Cp$, which proves the bound for $h$. The estimate for $Q_{i\ell}$ follows from $0\leq\chi_i\leq1$ and integrability of $e^W|Z_\ell|$ with the logarithmic weight.
To justify convergence of a logarithmic moment, first restrict to
$\{\epsilon<|y|<R\}$. Local convergence applies there.
The omitted inner disk is bounded uniformly by
$C\int_0^\epsilon r|\log r|\dd r$, and the outer part is controlled
by~\eqref{eq:core-logarithmic-tail}. Let $p\to\infty$, then
$R\to\infty$ and $\epsilon\downarrow0$.
\end{proof}

Returning to Proposition~\ref{prop:linear-inverse}, we now determine the dilation coefficients. For any radial entire profile with slopes $a,b$, integration by parts gives
\begin{equation}\label{eq:dilation-log-moments}
\int_{\R^2}\log|y|\,e^V(2+y\cdot\nabla V)\dd y=-2\pi a,\qquad
\int_{\R^2}\log|y|\,e^U(2+y\cdot\nabla U)\dd y=-2\pi b.
\end{equation}
Indeed, the first integrand is $\log|y|\operatorname{div}(ye^V)$, and
$y\cdot\nabla\log|y|=1$. Both the inner and outer boundary terms vanish; the logarithmic moments are integrable since $a,b>2$.

Apply Green's representation formula at $\xi_i$ to the combination
$s_i^v\phi+s_i^u\psi$, using the exact finite-$p$ boundary weights from~\eqref{eq:dilation-boundary}. The singular logarithm of $G$ contributes
\[
\frac{L_i}{2\pi}(s_i^vM_i^1+s_i^uM_i^2)
-\frac1{2\pi}\int_{B_{3\rho_0/\delta_i}}
\log|y|\,\delta_i^2\big(s_i^v f_1+s_i^u f_2\big)(\xi_i+\delta_i y)\dd y.
\]
The first term tends to zero by~\eqref{eq:weighted-mass-small} and $L_i=O(p)$. The regular part of $G$ and the other centers give $o(1)$, because their signed masses tend to zero and their sources are tight. The contribution of $h$ to any local logarithmic moment is bounded by $Cp\|h\|_*=o(1)$; the same holds for the multiplier terms by~\eqref{eq:multipliers-small}. The potential terms have uniformly integrable logarithmic moments by Lemma~\ref{lem:core-logarithmic-integrability}. They may therefore be passed to the inner limit.

Write $a=a_{\bar\kappa}$, $b=b_{\bar\kappa}$, $c_u=c_{\bar\kappa}^u$ and
$c_v=c_{\bar\kappa}^v$. The value of $s_i^v\phi+s_i^u\psi$ at $\xi_i$ tends to
$-2\gamma_i c_uc_v(a+b)$, since $Z_U(0)=Z_V(0)=2$. The normalized sources tend to
$\gamma_i c_u e^VZ_V$ and $\gamma_i c_v e^UZ_U$. The logarithmic term, including the factor from Green's formula,
has limit
\[
 -\frac{\gamma_i c_uc_v}{2\pi}
 \big[(-b)(-2\pi a)+(-a)(-2\pi b)\big]
 =-2\gamma_i c_uc_vab.
\]
Equating the two limits gives
\begin{equation}\label{eq:radial-coefficient-zero}
\gamma_i\big(ab-a-b\big)=0.
\end{equation}
The mass identity gives $ab-a-b=a+b>0$, so $\gamma_i=0$ for every $i$. Formula~\eqref{eq:outer-linear-control} now contradicts the normalization in~\eqref{eq:linear-contradiction}. This proves~\eqref{eq:linear-inverse-est}.

For fixed $p$, work in $C_0(\overline\Om)^2\times\R^{2k}$, where
$C_0(\overline\Om)$ consists of continuous functions vanishing on the
boundary. Applying the inverse Dirichlet Laplacian $T$ to the first two
equations in~\eqref{eq:projected-linear} gives the operator
\[
 (\phi,\psi,c)\longmapsto
 \begin{pmatrix}
 \phi-T(\Acal\psi)-\sum c_{i\ell}TQ_{i\ell}\\
 \psi-T(\Bcal\phi)-\sum c_{i\ell}TQ_{i\ell}\\
 \left(\int Q_{i\ell}(\phi+\psi)\right)_{i,\ell}
\end{pmatrix}.
\]
This operator is a compact perturbation of $\operatorname{diag}(\mathrm{Id},\mathrm{Id},0)$, whose kernel and cokernel both have dimension $2k$. Its Fredholm index is therefore zero. For large $p$ the a priori estimates give a trivial kernel, so the operator is invertible. Elliptic regularity gives the asserted $W^{2,r}$ regularity and higher regularity for H\"older data.

For fixed $p$ the coefficients, cutoffs and constraints vary continuously
with the parameters. The operator on the product space and its inverse
therefore depend continuously on $(\x,\kappa)$ in operator norm.
\end{proof}

\subsection{The nonlinear projected problem}\label{sec:nonlinear}

Write $u=\Ucal+\phi$, $v=\Vcal+\psi$ and
$N(\phi,\psi)=(N_1(\psi),N_2(\phi))$, where
\begin{equation}\label{eq:nonlinear-remainder}
\begin{aligned}
N_1(\psi)&=(\Vcal+\psi)_+^p-\Vcal^p-p\Vcal^{p-1}\psi,\\
N_2(\phi)&=(\Ucal+\phi)_+^q-\Ucal^q-q\Ucal^{q-1}\phi.
\end{aligned}
\end{equation}

\begin{lemma}\label{lem:nonlinear}
For every fixed $C_0>0$ and every radius $0<r_p\leq C_0/p$, if $\|\phi\|_\infty+\|\psi\|_\infty\leq r_p$, then
\begin{align}
\|N_1(\psi)\|_*+\|N_2(\phi)\|_*&\leq Cp(\|\phi\|_\infty+\|\psi\|_\infty)^2,\label{eq:nonlinear-quadratic}\\
\|N(w_1)-N(w_2)\|_*&\leq Cp r_p\|w_1-w_2\|_\infty\label{eq:nonlinear-lipschitz}
\end{align}
for pairs $w_1,w_2$ in the same ball.
\end{lemma}
\begin{proof}
In $B_{3\rho_0}(\xi_i)$, formula~\eqref{eq:local-matched} expresses the argument of the first power as
\[
\Vcal+t\psi=\frac{B_i}{p}\big(p+V_i+E_i^v+O(\eps^{m-2})+pt\psi/B_i\big).
\]
The additive perturbation of $V_i$ is uniformly bounded because $p r_p\leq C_0$. The power derivative estimate, the prefactor $B_i^p=A_i/(q\delta_i^2)$ and $q=\kappa p$ imply
\[
p(p-1)(\Vcal+t\psi)_+^{p-2}
\leq Cp\delta_i^{-2}(1+|x-\xi_i|/\delta_i)^{-m}\leq Cp\omega_\eps.
\]
The second component satisfies the same estimate. Outside the fixed balls the approximation and the corrections are $O(p^{-1})$, so the second derivatives of the powers are superexponentially small. Taylor's formula with integral remainder gives~\eqref{eq:nonlinear-quadratic} and, applied to the difference of the remainders,~\eqref{eq:nonlinear-lipschitz}.
\end{proof}

Let $\mathcal T_{p,\kappa,\x}$ map a given right-hand side to the pair $(\phi,\psi)$ in Proposition~\ref{prop:linear-inverse}. We solve
\begin{equation}\label{eq:nonlinear-fixed-point}
(\phi,\psi)=\mathcal T_{p,\kappa,\x}
\big(-\mathcal R_1+N_1(\psi),-\mathcal R_2+N_2(\phi)\big).
\end{equation}
On the closed ball of radius $M\eps^\eta$, the right-hand side has
supremum norm bounded by
\[
Cp\left(C\eps^\eta/p+CpM^2\eps^{2\eta}\right)
\leq C_0\eps^\eta+C_1p^2M^2\eps^{2\eta}.
\]
Fix $M>2C_0$. For sufficiently large $p$, the map sends this ball into
itself and has Lipschitz constant at most $Cp^2M\eps^\eta<1/2$.
The contraction theorem gives a unique small correction satisfying the
projected constraints, with
\begin{equation}\label{eq:nonlinear-correction-est}
\|\phi\|_\infty+\|\psi\|_\infty\leq C\eps^\eta,
\qquad \sum|c_{i\ell}|\leq C\eps^\eta/p.
\end{equation}
For the multiplier estimate, use~\eqref{eq:multiplier-est} and note that $p\eps^{2\eta}=o(\eps^\eta/p)$.

The corrected pair satisfies
\begin{equation}\label{eq:projected-nonlinear}
-\Delta u=v_+^p+\sum_{i,\ell}c_{i\ell}Q_{i\ell},\qquad
-\Delta v=u_+^q+\sum_{i,\ell}c_{i\ell}Q_{i\ell},\qquad
u=v=0\text{ on }\partial\Om.
\end{equation}
For fixed $p$ the substitution $(\phi,\psi)=\eps^\eta\widetilde w$
gives a contraction on a ball of radius $M$ independent of $\kappa$.
Its Lipschitz constant is less than $1/2$ and its dependence on
$(\x,\kappa)$ is continuous. Thus the correction and the multipliers
depend continuously on $(\x,\kappa)$.
On fixed sets away from the centers, including the circles used in
the reduced equations, we have
\begin{equation}\label{eq:outer-correction}
\|\phi\|_{C^1}+\|\psi\|_{C^1}\leq C\eps^\eta.
\end{equation}
Here the radial residual is $O(\eps^{m-2}/p)$ and the potential and
nonlinear terms are smaller. The estimate follows by interior or boundary
elliptic regularity.

\begin{lemma}\label{lem:correction-spatial}
For fixed $R>0$ and $0<\alpha<\alpha_0$,
\begin{equation}\label{eq:inner-correction-C2}
 \|\phi(\xi_i+\delta_i\,\cdot)\|_{C^{2,\alpha}(B_R)}+
 \|\psi(\xi_i+\delta_i\,\cdot)\|_{C^{2,\alpha}(B_R)}
 \leq C_R\eps^\eta.
\end{equation}
For a sufficiently large fixed $R$ and
$R\delta_i\leq r=|x-\xi_i|\leq\rho_0$,
\begin{equation}\label{eq:annular-correction-gradient}
 r\big(|\nabla\phi(x)|+|\nabla\psi(x)|\big)\leq C\eps^\eta.
\end{equation}
On every fixed closed region separated from the centers, including
boundary regions, one also has
\begin{equation}\label{eq:exterior-correction-C2}
 \|\phi\|_{C^{2,\alpha}}+\|\psi\|_{C^{2,\alpha}}
       \leq C\eps^\eta.
\end{equation}
The centers are fixed in these estimates.
\end{lemma}
\begin{proof}
On a fixed rescaled ball, express each difference of powers by its integral
mean-value formula. The resulting coefficients are uniformly bounded,
because $p\|(\phi,\psi)\|_\infty\to0$, and the rescaled residual has
$C^{0,\alpha}$ norm $O(\eps^\eta/p)$. Interior $W^{2,t}$ estimates with
$t>2/(1-\alpha)$ first bound the correction in $C^{1,\alpha}$ by $C_R\eps^\eta$.
The power formula then controls the coefficient H\"older norms, and
Schauder estimates give~\eqref{eq:inner-correction-C2}. Apply these
estimates on nested balls beginning with $B_{R+2}$.

For $R\delta_i\leq r=|x-\xi_i|\leq\rho_0$, use a ball of radius $r/4$
about $x$. The weight satisfies $r^2\omega_\eps\leq C$ there. The
potential, residual, multiplier and nonlinear terms in the correction
equation are bounded, respectively, by
\[
 C\eps^\eta\omega_\eps,\qquad
 C\eps^\eta\omega_\eps/p,\qquad
 C\eps^\eta\omega_\eps/p,\qquad
 Cp\eps^{2\eta}\omega_\eps.
\]
The scaled interior gradient estimate and the supremum bound therefore
give~\eqref{eq:annular-correction-gradient}.

On fixed regions separated from the centers, the approximation and its
spatial derivatives are $O(p^{-1})$, the residual is
$O(\eps^{m-2}/p)$ in $C^{0,\alpha}$, and the multiplier weights have
bounded spatial derivatives of each fixed order. The coefficients involving the powers are superexponentially small. Interior $W^{2,t}$ and Schauder estimates on nested regions give~\eqref{eq:exterior-correction-C2}. Near $\partial\Om$, the zero boundary values and $\partial\Om\in C^{2,\alpha_0}$ allow the corresponding boundary estimates.
\end{proof}

\subsection{The reduced equations and the choice of concentration points}

For a smooth pair $(u,v)$, define
\begin{equation}\label{eq:stress}
T_{\ell j}=\partial_\ell u\,\partial_jv+\partial_\ell v\,\partial_ju
-\delta_{\ell j}\nabla u\cdot\nabla v,\qquad
F=\frac{u_+^{q+1}}{q+1}+\frac{v_+^{p+1}}{p+1}.
\end{equation}
A direct differentiation gives
\[
\sum_j\partial_jT_{\ell j}
=\partial_\ell u\,\Delta v+\partial_\ell v\,\Delta u.
\]
Thus the projected nonlinear system satisfies
\begin{equation}\label{eq:stress-divergence}
\operatorname{div}(T+F\mathrm{Id})
=-\sum_{i,\ell}c_{i\ell}Q_{i\ell}\nabla(u+v).
\end{equation}
For each $i$, let
\begin{equation}\label{eq:force}
\mathcal P_i(\x)=\int_{\partial B_{3\rho_0}(\xi_i)}
(T+F\mathrm{Id})\nu\dd s\in\R^2.
\end{equation}
We omit $p,\kappa$ from the notation. All $Q_{j\ell}$ with $j\ne i$ vanish on this ball, so
\begin{equation}\label{eq:force-multiplier}
\mathcal P_i=-\sum_{\ell=1}^2c_{i\ell}
\int_{B_{3\rho_0}(\xi_i)}Q_{i\ell}\nabla(u+v)\dd x.
\end{equation}

The matrix in this identity is invertible. Indeed, the local radial approximation gives
\begin{equation}\label{eq:nonlinear-translation-Gram}
\int Q_{i\ell}\partial_j(u+v)\dd x
=\frac1{p\delta_i}\big(g_\kappa\delta_{\ell j}+o(1)\big),
\end{equation}
where $g_\kappa<0$ is defined in~\eqref{eq:translation-Gram}. To control the correction without differentiating its parameters, integrate by parts:
\[
\left|\int Q_{i\ell}\partial_j(\phi+\psi)\right|
\leq\|\phi+\psi\|_\infty\int|\partial_jQ_{i\ell}|
\leq C\eps^\eta/\delta_i=o((p\delta_i)^{-1}).
\]
Geometric and projection errors give smaller contributions by~\eqref{eq:local-matched}. Consequently,
\begin{equation}\label{eq:force-zero-equivalence}
\mathcal P_i=0\quad\Longleftrightarrow\quad c_{i1}=c_{i2}=0.
\end{equation}

Define the two outer coefficients
\begin{equation}\label{eq:outer-coefficients}
C_\kappa^u=2\pi b_\kappa A_\kappa,\qquad
C_\kappa^v=2\pi b_\kappa B_\kappa.
\end{equation}
From the projection formula and~\eqref{eq:outer-correction}, on every fixed set away from the centers,
\begin{equation}\label{eq:outer-projected-limit}
pu=C_\kappa^u\sum_jG(\cdot,\xi_j)+o(1),\qquad
pv=C_\kappa^v\sum_jG(\cdot,\xi_j)+o(1)
\end{equation}
in $C^1$, uniformly on $\K\times I$. On the fixed boundary circles, $p^2F\to0$.

\begin{lemma}\label{lem:reduced-limit}
The reduced map is continuous and satisfies
\begin{equation}\label{eq:reduced-limit}
\frac{p^2}{C_\kappa^uC_\kappa^v}\mathcal P_i(\x)
=\nabla_{\xi_i}\Ph(\x)+O\bigl((\log p)/p\bigr),\qquad i=1,\ldots,k,
\end{equation}
uniformly for $\x\in\K$ and $\kappa\in I$, with
$C_\kappa^uC_\kappa^v=(2\pi b_\kappa)^2e$.

\end{lemma}
\begin{proof}
Evaluate the tensor in~\eqref{eq:stress} at
$u_0=C_\kappa^u\sum_jG(x,\xi_j)$ and $v_0=C_\kappa^v\sum_jG(x,\xi_j)$.
Near $\xi_i$, write
\[
u_0=\frac{C_\kappa^u}{2\pi}\log\frac1r+h_u(x),\qquad
v_0=\frac{C_\kappa^v}{2\pi}\log\frac1r+h_v(x),\qquad r=|x-\xi_i|.
\]
The integral of $T\nu$ on the circle of radius $r$ about $\xi_i$ is
\begin{equation}\label{eq:pole-stress}
-C_\kappa^u\nabla h_v(\xi_i)-C_\kappa^v\nabla h_u(\xi_i)+o(1)
 \qquad(r\to0).
\end{equation}
Indeed, $\nabla u_0=-C_\kappa^u\nu/(2\pi r)+\nabla h_u$, with the
corresponding expression for $\nabla v_0$. The product of the two
singular gradients has zero flux, and the regular terms contribute
$O(r)$. The two mixed terms give~\eqref{eq:pole-stress}. Since the
stress is divergence-free in the punctured ball, its flux is
independent of the radius.

In the present case,
\[
h_u=C_\kappa^u\left[-H(x,\xi_i)+\sum_{j\ne i}G(x,\xi_j)\right],
\]
and similarly for $h_v$. Since the symmetry of $H$ gives $\nabla R(\xi_i)=2\nabla_xH(\xi_i,\xi_i)$, equation~\eqref{eq:pole-stress} is
$C_\kappa^uC_\kappa^v\nabla_{\xi_i}\Ph(\x)$.
For the error, the exact amplitude formulas and the mass expansion give
\[
 \frac{pA_i a_i}{q}=b_\kappa A_\kappa+O(\log p/p),\qquad
 B_i b_i=b_\kappa B_\kappa+O(\log p/p).
\]
By the estimates for the projections and corrections, the remaining errors in $pu,pv$ and their first derivatives on the fixed circles are $O(\eps^{m-2}+p\eps^\eta)$. The entries of $T$ are quadratic in these bounded derivatives, so the error is $O(\log p/p+\eps^{m-2}+p\eps^\eta)=O(\log p/p)$. Also $p^2F$ is superexponentially small there. Division by $C_\kappa^uC_\kappa^v$, bounded away from zero on $I$, proves the estimate.
\end{proof}

\subsubsection{Choice of centers and positivity}\label{sec:locations}
Take a small open neighborhood $\mathcal O\Subset\K$ of $\x^*$ containing no other critical point of $\Ph$. The gradient is nonzero on $\partial\mathcal O$, and
\[
\deg(\nabla\Ph,\mathcal O,0)=\operatorname{sgn}\det D^2\Ph(\x^*)\ne0.
\]
By~\eqref{eq:reduced-limit}, the normalized reduced map has this degree for every $\kappa\in I$ and all sufficiently large $p$. Take a zero $\x_{p,\kappa}\in\mathcal O$. Along any sequence of ratios in $I$, each limit of these zeros is a critical point in $\overline{\mathcal O}$, hence equals $\x^*$. This gives uniform convergence of the centers.

At the selected centers the multipliers vanish by~\eqref{eq:force-zero-equivalence}.
The corrected pair therefore solves $-\Delta u=v_+^p\geq0$,
$-\Delta v=u_+^q\geq0$ with zero boundary values. Both components
are positive near the centers by~\eqref{eq:local-matched}
and~\eqref{eq:nonlinear-correction-est}. The strong maximum principle
then gives $u,v>0$ throughout $\Omega$.

\begin{corollary}
\label{cor:centers-degree}
For the nondegenerate configuration in Theorem~\ref{thm:construction},
the chosen centers satisfy
\begin{equation}\label{eq:center-rate}
 |\x_{p,\kappa}-\x^*|\leq C\frac{\log p}{p}.
\end{equation}
The existence result and the profile and scale estimates also hold at
an isolated critical configuration $\x^*$ of nonzero local Brouwer
degree for $\nabla\Ph$.
\end{corollary}
\begin{proof}
Near a nondegenerate zero, differentiability and the invertible Hessian
give $|\nabla\Ph(\x)|\geq c|\x-\x^*|$ after shrinking the neighborhood.
At a zero of the reduced map, Lemma~\ref{lem:reduced-limit} bounds this
gradient by $C\log p/p$, proving the rate. For an isolated zero of
nonzero degree, the same fixed degree neighborhood and the uniform
$C^0$ estimate provide a zero of the reduced map for every large $p$.
Every limit of these zeros equals $\x^*$. The profile and scale
estimates hold uniformly on its compact configuration neighborhood.
\end{proof}

For $J$ distinct unordered $k$-point configurations satisfying either
condition of Corollary~\ref{cor:centers-degree}, the construction gives
at least $J$ distinct positive solutions for all large $p$, uniformly
for $\kappa\in I$. Indeed, choose disjoint configuration neighborhoods
modulo permutations. If two resulting solutions coincided along a
sequence, a subsequence with convergent $\kappa$ and
\eqref{eq:energy-main} would give the same limiting support, a
contradiction. Since $J$ is finite, one threshold for $p$ suffices.

\section{Properties and classification of concentrating solutions}
\label{sec:transport}

We differentiate with respect to the centers at fixed $p$ and $\kappa$.
The estimates are uniform for $\kappa\in I$ and for configurations in
the fixed neighborhood $\K\Subset\Cc$.
We write
\[
 \mathcal Z_{\x}=(\Ucal,\Vcal),\qquad w_{\x}=(\phi,\psi),
 \qquad z_{\x}=\mathcal Z_{\x}+w_{\x}.
\]
Let $c(\x)=(c_{i\ell}(\x))_{i,\ell}$ denote the multipliers of the
projected solution $z_{\x}$. By~\eqref{eq:force-zero-equivalence},
$z_{\x}$ solves the original system precisely when $c(\x)=0$.

\subsection{Parameter derivatives in moving coordinates}

For the corrected pair $(u,v)=z_{\x}$ use the linearization
\eqref{eq:ordered-linearization-hessian} with the positive parts,
\begin{equation}\label{eq:sharp-potentials}
 a=qu_+^{q-1},\qquad b=pv_+^{p-1},\qquad
 \mathcal L(f,g)=(-\Delta f-bg,-\Delta g-af).
\end{equation}
The power derivative estimate used in Lemma~\ref{lem:nonlinear} gives
\begin{equation}\label{eq:sharp-small-perturbation}
 \|b-\Acal\|_*+\|a-\Bcal\|_*\leq Cp\eps^\eta.
\end{equation}

\begin{lemma}
\label{lem:sharp-inverse}
Given $h\in C(\overline\Om)^2$ and numbers $r_{j\ell}$,
$1\le j\le k$, $\ell=1,2$, the problem
\begin{equation}\label{eq:sharp-augmented}
 \mathcal L(f,g)=h+
           \sum_{j,\ell}d_{j\ell}(Q_{j\ell},Q_{j\ell}),\qquad
 f=g=0\ \hbox{on }\partial\Om,\qquad
 \int Q_{j\ell}(f+g)=r_{j\ell}
\end{equation}
has a unique solution with
$(f,g)\in(W^{2,t}(\Om)\cap H_0^1(\Om))^2$ for every finite $t>1$.
With $|r|=\sum_{j,\ell}|r_{j\ell}|$, it satisfies
\begin{align}
 \|(f,g)\|_\infty&\leq Cp(\|h\|_*+|r|),\label{eq:sharp-inverse-est}\\
 \sum_{j,\ell}|d_{j\ell}|&\leq C(\|h\|_*+|r|).
 \label{eq:sharp-multiplier-est}
\end{align}
For fixed $p$ the same augmented operator is an isomorphism from
$(C^{2,\alpha}(\overline\Om)\cap C_0(\overline\Om))^2\times\R^{2k}$
to $C^{0,\alpha}(\overline\Om)^2\times\R^{2k}$.
\end{lemma}
\begin{proof}
First take $r=0$. Apply the inverse of
Proposition~\ref{prop:linear-inverse} with the extra forcing
$((b-\Acal)g,(a-\Bcal)f)$. The resulting operator on $(f,g)$ has norm
at most $Cp^2\eps^\eta<1/2$. A Neumann series therefore proves
existence, uniqueness and~\eqref{eq:sharp-inverse-est} for zero moments.
The original multiplier estimate, together with
\eqref{eq:sharp-small-perturbation}, gives
\[
 \sum_{j,\ell}|d_{j\ell}|\leq C\{\|h\|_*+(\eps^\eta+p\eps^\eta)\|(f,g)\|_\infty\}
       \leq C\|h\|_*.
\]

To prescribe nonzero moments, choose a nonnegative radial
$\tau\in C_c^\infty(B_2)$ equal to one on $B_1$, and put
\[
 d_0=2\int_{\R^2}e^W\tau Z_1^2>0,\qquad
 V_{j\ell}(x)=d_0^{-1}\big(\tau Z_\ell,\tau Z_\ell\big)
                         ((x-\xi_j)/\delta_j).
\]
For large $p$ the support lies where $\chi_j=1$. By radial symmetry
and disjointness of the supports,
\[
 \int Q_{i\ell'}(V_{j\ell}^u+V_{j\ell}^v)=\delta_{ij}\delta_{\ell'\ell}.
\]
Both $\|V_{j\ell}\|_\infty$ and $\|\mathcal L V_{j\ell}\|_*$
are uniformly bounded. Subtracting $\sum r_{j\ell}V_{j\ell}$ gives
zero moments and forcing of norm at most $C(\|h\|_*+|r|)$, with the
same multipliers. The zero-moment estimates apply.
For fixed $p$ the potentials are bounded and H\"older continuous.
The Schauder estimate and the supremum bound give a bounded inverse
between the stated H\"older spaces.
\end{proof}

For fixed large $p$ the augmented equations are $C^1$ in the centers,
the correction, and the multipliers, by differentiability of the radial
profiles, the matching parameters, and the powers $t_+^p,t_+^q$. The
derivative in the last two variables is the isomorphism of
Lemma~\ref{lem:sharp-inverse}. Thus $w_{\x}$ and $c(\x)$ depend
differentiably on the centers by the implicit function theorem.

Choose radial cutoffs $\zeta_i(x)=\zeta(|x-\xi_i|)$ such that
\[
 \zeta=1\ \hbox{on }[0,13\rho_0/4],\qquad
 \zeta=0\ \hbox{on }[7\rho_0/2,\infty).
\]
Their supports are disjoint and contained in $\Om$. Write $\xi_{i\ell}$
for the $\ell$th coordinate of $\xi_i$ and, for $\nu=(i,\ell)$, set
\begin{equation}\label{eq:transport-definition}
 \partial_\nu=\partial_{\xi_{i\ell}},\qquad
 \mathcal D_\nu=\partial_\nu+\zeta_i(x)\partial_{x_\ell}.
\end{equation}
With $e_\ell$ the $\ell$th coordinate vector, the flow of
$\zeta_i e_\ell$ translates a neighborhood of $\xi_i$
and fixes a neighborhood of $\partial\Om$. In particular, $\zeta_i=1$
on the supports of $Q_{ih}$ and on the circle of radius $3\rho_0$
used in the equations for the centers.

\begin{lemma}
\label{lem:transport-data}
For every $\nu$, uniformly on the parameter set,
\begin{align}
 |\partial_\nu L_j|+p^2|\partial_\nu s_j|&\leq C,\label{eq:matching-derivative-bounds}\\
 \|\mathcal D_\nu\Ucal\|_\infty+
 \|\mathcal D_\nu\Vcal\|_\infty&\leq C/p,
 \label{eq:transport-approx-bound}\\
 \|\mathcal D_\nu\mathcal R\|_*&\leq C\eps^\eta/p,
 \label{eq:transport-residual-bound}\\
 \|\mathcal D_\nu Q_{jh}\|_*+
 \int_\Om|\mathcal D_\nu Q_{jh}|&\leq C.
 \label{eq:transport-Q-bound}
\end{align}
On fixed sets away from the centers the ordinary parameter derivatives
of the projection remainders have the same $C^1$ spatial bound
$C\eps^{m-2}/p$, with a slightly smaller decay exponent if necessary.
\end{lemma}
\begin{proof}
The $C^1$ matching expansions give
$|\partial_\nu L_j|+p^2|\partial_\nu s_j|\leq C$, since the common
coefficient $T_\kappa$ is independent of the centers. The amplitude
identities give
\begin{equation}\label{eq:amplitude-center-derivatives}
 \partial_\nu\log A_j=\alpha_{p,q}\partial_\nu L_j,
 \qquad \partial_\nu\log B_j=\beta_{p,q}\partial_\nu L_j.
\end{equation}
For $y_j=(x-\xi_j)/\delta_j$ near the $j$th center the translation terms
cancel, so
\begin{equation}\label{eq:transport-inner-variable}
 \mathcal D_\nu y_j=(\partial_\nu L_j)y_j,
 \qquad
 \mathcal D_\nu U_j=(\partial_\nu L_j)y_j\cdot\nabla U_j
                         +(\partial_\nu s_j)\partial_sU_j.
\end{equation}
Here the radial flux is bounded, and
$|\partial_sU_j|+|\partial_sV_j|\leq C(1+\log(2+|y_j|))\leq Cp$.
In particular,
\begin{equation}\label{eq:transport-physical-cell}
 \mathcal D_\nu\widehat u_j
 =\frac{\partial_\nu L_j}{p}S_j^u
       +\frac{A_j}{q}(\partial_\nu s_j)\partial_sU_j,
\end{equation}
and the analogous expression for $\widehat v_j$ is $O(p^{-1})$.

We also differentiate the projection error itself. Its harmonic remainder
$h_j^u$ has boundary trace
\begin{equation}\label{eq:projection-remainder-trace}
 h_j^u(x)=\frac{A_j}{q}\int_{\varrho_j}^\infty
          t\log(t/\varrho_j)F_p(V_j(t))\dd t,
 \qquad \varrho_j=|x-\xi_j|/\delta_j.
\end{equation}
On $\partial\Om$, $\partial_\nu\log\varrho_j$ is bounded. Differentiation gives
\begin{align*}
 \partial_\nu h_j^u={}&(\partial_\nu\log A_j)h_j^u
 -\frac{A_j}{q}(\partial_\nu\log\varrho_j)\int_{\varrho_j}^\infty tF_p(V_j)\dd t\\
 &+\frac{A_j}{q}(\partial_\nu s_j)
       \int_{\varrho_j}^\infty t\log(t/\varrho_j)F_p'(V_j)\partial_sV_j\dd t.
\end{align*}
The integrand vanishes at the lower limit. The bounds on the powers
and their derivatives, with a slightly larger decay exponent than $m$,
bound the boundary trace and its spatial derivatives by $C\eps^{m-2}/p$.
Harmonic extension preserves this estimate. The same calculation applies to the other
component and to far-field errors of radial profiles whose centers are separated
from the region under consideration. Together with the regular Green
terms and~\eqref{eq:transport-physical-cell}, this proves
\eqref{eq:transport-approx-bound} and the stated projection-error bound.
On transition annuli the ordinary far-field formulas apply directly.

Differentiating $E_j^u(\xi_j)=E_j^v(\xi_j)=0$ with the center and
using the Green functions in~\eqref{eq:Eu-formula} give
\begin{equation}\label{eq:transport-E-bound}
 |\mathcal D_\nu E_j^u(x)|+|\mathcal D_\nu E_j^v(x)|
       \leq C|x-\xi_j|\qquad(x\in B_{3\rho_0}(\xi_j)).
\end{equation}
Indeed, these derivatives vanish at $\xi_j$ and have bounded spatial
gradients. Applying $\mathcal D_\nu$ to
$B_j^p\{F_p(V_j)-F_p(V_j+e_j)\}$ gives a bounded multiple of this
expression, from the derivative of $B_j^p$, plus
\[
 B_j^p\{[F_p'(V_j)-F_p'(V_j+e_j)]\mathcal D_\nu V_j
                    -F_p'(V_j+e_j)\mathcal D_\nu e_j\}.
\]
We have $|\mathcal D_\nu V_j|\leq C$ and
$|e_j|+|\mathcal D_\nu e_j|\leq
C(\delta_j|y_j|+\eps^{m-2})$. The mean-value formula and the bound
on $\delta_j|y_j|/(1+|y_j|)^{m-2-\sigma_0}$ in~\eqref{eq:residual-inner-calculation}
give~\eqref{eq:transport-residual-bound}. The sources from the other
peaks are $O(\eps^{m-2}/p)$. Outside the fixed balls the projected
powers and their derivatives are superexponentially small.

Write $K_h=e^WZ_h$. Since $\zeta_j=1$ on the support of $Q_{jh}$,
\begin{equation}\label{eq:transport-Q-formula}
 \mathcal D_\nu Q_{jh}=(\partial_\nu L_j)\chi_j\delta_j^{-2}
                      [2K_h+y_j\cdot\nabla K_h].
\end{equation}
The bracket is $O((1+|y_j|)^{-5})$. Change of variables proves both
bounds in~\eqref{eq:transport-Q-bound}; the same support property gives
$(\partial_{x_\ell}\zeta_i)Q_{jh}=0$.
\end{proof}

\begin{proposition}\label{prop:transport-correction}
The correction and its multipliers satisfy
\begin{equation}\label{eq:transport-correction-bound}
 \|\mathcal D_\nu w_{\x}\|_\infty\leq Cp\eps^\eta,
 \qquad |\partial_\nu c(\x)|\leq C\eps^\eta.
\end{equation}
On fixed neighborhoods of the integration circles the first bound also
holds in the spatial $C^1$ norm.
\end{proposition}
\begin{proof}
The exact commutator is
\begin{equation}\label{eq:transport-commutator}
 \mathcal D_\nu(-\Delta f)=-\Delta(\mathcal D_\nu f)+\mathcal C_\nu f,
 \qquad
 \mathcal C_\nu f=2\nabla\zeta_i\cdot\nabla\partial_{x_\ell}f
                         +(\Delta\zeta_i)\partial_{x_\ell}f.
\end{equation}
Its support is a fixed annulus outside the cores and multiplier supports.
Lemma~\ref{lem:correction-spatial} therefore bounds the commutator of
the correction by $C\eps^\eta$ in the starred norm. For
$(f,g)=\mathcal D_\nu(\phi,\psi)$, direct differentiation gives
\begin{equation}\label{eq:transport-correction-equation}
 \mathcal L(f,g)=H_\nu+
                \sum_{j,h}(\partial_\nu c_{jh})(Q_{jh},Q_{jh}),
\end{equation}
where
\begin{align}
 H_\nu^u={}&(b-\Acal)\mathcal D_\nu\Vcal
      -\mathcal D_\nu\mathcal R_1-\mathcal C_\nu\phi
      +\sum_{j,h}c_{jh}\mathcal D_\nu Q_{jh},
          \label{eq:transport-forcing-u}\\
 H_\nu^v={}&(a-\Bcal)\mathcal D_\nu\Ucal
      -\mathcal D_\nu\mathcal R_2-\mathcal C_\nu\psi
      +\sum_{j,h}c_{jh}\mathcal D_\nu Q_{jh}.
          \label{eq:transport-forcing-v}
\end{align}
Equations~\eqref{eq:sharp-small-perturbation},
\eqref{eq:nonlinear-correction-est} and Lemma~\ref{lem:transport-data}
bound these four contributions by $C\eps^\eta$, $C\eps^\eta/p$,
$C\eps^\eta$, and $C\eps^\eta/p$, respectively.

Differentiating the constraints and integrating the transport field by
parts gives the prescribed moments
\begin{equation}\label{eq:transport-moments}
 \int Q_{jh}(f+g)
 =-\int[\mathcal D_\nu Q_{jh}
           +(\partial_{x_\ell}\zeta_i)Q_{jh}](\phi+\psi)
 =-\int\mathcal D_\nu Q_{jh}(\phi+\psi).
\end{equation}
The last equality holds since $\partial_{x_\ell}\zeta_i=0$ on the support
of $Q_{jh}$. The sum of the absolute values is $O(\eps^\eta)$, and
$(f,g)$ vanishes on the boundary since $\zeta_i$ vanishes there.
Lemma~\ref{lem:sharp-inverse} gives the estimates.

On two nested fixed neighborhoods of each integration circle, the
transport cutoff is constant and all multipliers vanish. The potentials
are superexponentially small and the displayed forcing is
$O(\eps^\eta)$ in supremum norm. Combining the local $W^{2,t}$ estimate for $t>2$ with $\|(f,g)\|_\infty\leq Cp\eps^\eta$ gives
the asserted spatial $C^1$ bound on the smaller neighborhood.
There the spatial and transported derivatives commute.
\end{proof}

\subsection{The reduced equations and the displacement of the centers}
\begin{proposition}\label{prop:reduced-C1}
On every fixed configuration neighborhood used in the construction,
\begin{equation}\label{eq:reduced-C1}
 \left\|\mathcal F_{p,\kappa}-\nabla\Ph\right\|_{C^1(\K)}
     \leq C\frac{\log p}{p},\qquad
 \mathcal F_{p,\kappa}:=
       \left(\frac{p^2\mathcal P_j}{C_\kappa^uC_\kappa^v}\right)_{j=1}^k.
\end{equation}
The derivatives in this norm are taken with respect to the $2k$ center
coordinates. We may shrink $\K$ so that they are defined on a neighborhood
of $\K$.
\end{proposition}
\begin{proof}
The $C^0$ part is Lemma~\ref{lem:reduced-limit}. Differentiate the
outer projection formulas on a fixed neighborhood of each circle
$|x-\xi_j|=3\rho_0$. For the coefficients,
\[
 \frac{pA_j a_j}{q}=b_\kappa A_\kappa+O(\log p/p),\qquad
 B_j b_j=b_\kappa B_\kappa+O(\log p/p),
\]
with center derivatives of order $O(p^{-1})$ by
\eqref{eq:amplitude-center-derivatives} and the matching expansions.
The projection remainders and their center derivatives are
$O(\eps^{m-2})$ in the spatial $C^1$ norm.
Proposition~\ref{prop:transport-correction} gives the bound
$Cp^2\eps^\eta$ in the same norm for $\mathcal D_\nu(p\phi,p\psi)$.
Writing $u_0=C_\kappa^u\sum_hG(\cdot,\xi_h)$ and
$v_0=C_\kappa^v\sum_hG(\cdot,\xi_h)$, we obtain
\begin{equation}\label{eq:differentiated-outer-fields}
 \|pu-u_0\|_{C^1}+\|pv-v_0\|_{C^1}
 \le C\bigl((\log p)/p+p^2\eps^\eta+\eps^{m-2}\bigr).
\end{equation}
The same estimate holds for $\mathcal D_\nu(pu-u_0)$ and
$\mathcal D_\nu(pv-v_0)$ on these neighborhoods.

Parameterize the $j$th circle by $x=\xi_j+3\rho_0\omega$, $|\omega|=1$.
At fixed $\omega$, differentiation in $\xi_{i\ell}$ is $\mathcal D_\nu$.
The normal and the arclength element are independent of $\xi_j$, and
$\nabla\zeta_i=0$ near the circle, so $\mathcal D_\nu$ commutes with
the spatial derivatives in the stress. Since the stress is quadratic in
first derivatives, \eqref{eq:differentiated-outer-fields} also bounds
the errors in its integral and the center derivative of that integral.
On the circle $u,v$ and $\mathcal D_\nu u,\mathcal D_\nu v$ are
$O(p^{-1})$, so $p^2F$ and its derivative decay faster than any
exponential in $p$.

For $(u_0,v_0)$ the integral equals
$C_\kappa^uC_\kappa^v\nabla_{\xi_j}\Ph$ by Lemma~\ref{lem:reduced-limit}.
Differentiating this identity gives the corresponding derivative of
$\nabla_{\xi_j}\Ph$ after normalization. Since
$p^2\eps^\eta+\eps^{m-2}=o(p^{-1})$ uniformly on $I$, we obtain
\eqref{eq:reduced-C1}.
\end{proof}

\begin{corollary}
\label{cor:unique-reduced-zero}
For a nondegenerate critical configuration $\x^*$, there is a fixed
small convex neighborhood $\mathcal O$ in which $\mathcal F_{p,\kappa}$
has exactly one zero for every large $p$ and every $\kappa\in I$.
Its derivative at that zero is invertible. The selected center and
solution depend continuously on $\kappa$ for fixed $p$.
\end{corollary}
\begin{proof}
Let $H_*=D^2\Ph(\x^*)$. Choose $\mathcal O$ sufficiently small that
$\|H_*^{-1}(D^2\Ph-H_*)\|<1/4$ there. By
Proposition~\ref{prop:reduced-C1}, the same expression with
$D\mathcal F_{p,\kappa}$ in place of $D^2\Ph$ is less than $1/2$
for large $p$. Integration along a segment in the convex neighborhood
gives
\[
 |H_*^{-1}(\mathcal F_{p,\kappa}(\x)-\mathcal F_{p,\kappa}(\widetilde\x))|
       \geq \tfrac12|\x-\widetilde\x|.
\]
Thus the zero given by the degree argument is unique, and its derivative
is invertible. Continuous dependence of the projected solutions and
uniqueness of the zero give continuity in $\kappa$.
\end{proof}

For the first correction to the centers we keep the individual
coefficients in the Green expansion. Set
\begin{equation}\label{eq:exact-outer-coefficients}
 \alpha_{i,p}=\frac{2\pi pA_i a_i}{q},\qquad
 \beta_{i,p}=2\pi B_i b_i,
 \qquad
 \widehat{\mathcal F}_{p,\kappa,i}(\x)
       =\frac{p^2\mathcal P_i(\x)}{\alpha_{i,p}\beta_{i,p}}.
\end{equation}
The factors $\alpha_{i,p},\beta_{i,p}$ are positive and bounded above and
away from zero uniformly on the parameter set. Thus
$\widehat{\mathcal F}_{p,\kappa}$ and
$\mathcal F_{p,\kappa}$ have precisely the same zeros.
Put
\begin{equation}\label{eq:location-correction-vector}
 \mathcal S_i(\x)=
 \sum_{j\ne i}\big(\varphi_j(\x)-\varphi_i(\x)\big)
                     \nabla_xG(\xi_i,\xi_j),
 \qquad
 \mathcal S=(\mathcal S_1,\ldots,\mathcal S_k).
\end{equation}

\begin{proposition}\label{prop:refined-reduced-map}
Uniformly for $\kappa\in I$, the reduced map satisfies
\begin{equation}\label{eq:refined-reduced-expansion}
 \widehat{\mathcal F}_{p,\kappa}(\x)
 =\nabla\Ph(\x)
  -\frac{4\pi(1+\kappa^{-1})}{p}\mathcal S(\x)
  +O(p^{-2}).
\end{equation}
The remainder is $O(p^{-2})$ in $C^1(\K)$ with respect to the centers.
Before expanding the coefficient ratios we have
\begin{equation}\label{eq:exact-coefficient-reduction}
 \widehat{\mathcal F}_{p,\kappa,i}
 =\nabla R(\xi_i)
  -\sum_{j\ne i}\left(\frac{\alpha_{j,p}}{\alpha_{i,p}}
                        +\frac{\beta_{j,p}}{\beta_{i,p}}\right)
                    \nabla_xG(\xi_i,\xi_j)
  +\mathcal E_i,
\end{equation}
where
\begin{align}
 \|\mathcal E\|_{C^0(\K)}
   &\leq C\big(\eps^{m-2}+p\eps^\eta\big),
       \label{eq:exact-force-error-C0}\\
 \|\mathcal E\|_{C^1(\K)}
   &\leq C\big(\eps^{m-2}+p^2\eps^\eta\big).
       \label{eq:exact-force-error-C1}
\end{align}
\end{proposition}

\begin{proof}
Put $u_0=\sum_j\alpha_{j,p}G(\cdot,\xi_j)$ and
$v_0=\sum_j\beta_{j,p}G(\cdot,\xi_j)$. On fixed neighborhoods of the
integration circles, the projection formula and correction estimates give
\begin{equation}\label{eq:exact-outer-field-errors}
 \|pu-u_0\|_{C^1}+\|pv-v_0\|_{C^1}
       \leq C(\eps^{m-2}+p\eps^\eta),
\end{equation}
and Lemma~\ref{lem:transport-data} with
Proposition~\ref{prop:transport-correction} gives
\begin{equation}\label{eq:exact-outer-field-derivative-errors}
 \|\mathcal D_\nu(pu-u_0)\|_{C^1}
 +\|\mathcal D_\nu(pv-v_0)\|_{C^1}
       \leq C(\eps^{m-2}+p^2\eps^\eta).
\end{equation}
As in the proof of Proposition~\ref{prop:reduced-C1}, these spatial
$C^1$ bounds also control the flux and its center derivative on each
circle. The contributions from $p^2F$ and its derivatives decay
faster than any exponential in $p$.

At the $i$th pole write
$u_0=\alpha_{i,p}(2\pi)^{-1}\log(1/r)+h_u$, with
$h_u=-\alpha_{i,p}H(\cdot,\xi_i)+\sum_{j\ne i}\alpha_{j,p}G(\cdot,\xi_j)$,
and similarly for $v_0$. Integrating the stress around the pole gives
\[
 \int_{\partial B_{3\rho_0}(\xi_i)}T(u_0,v_0)\nu\dd s
 =\alpha_{i,p}\beta_{i,p}\nabla R(\xi_i)
 -\sum_{j\ne i}(\alpha_{i,p}\beta_{j,p}+\beta_{i,p}\alpha_{j,p})
                                    \nabla_xG(\xi_i,\xi_j).
\]
The flux is independent of the radius in the punctured ball. Division
by $\alpha_{i,p}\beta_{i,p}$, whose reciprocal and center derivatives are
bounded, proves~\eqref{eq:exact-coefficient-reduction} and both error
estimates.

In the following expansions the remainders satisfy the stated bounds
also after one center derivative. By Proposition~\ref{prop:matching},
\begin{equation}\label{eq:matching-differences-refined}
 s_i=s_\kappa+T_\kappa/p+O(p^{-2}),\qquad
 L_j-L_i=2\pi(\varphi_j-\varphi_i)+O(p^{-1}).
\end{equation}
The common first-order shape term, positivity of the masses and the
uniform parameter bounds imply
\begin{equation}\label{eq:finite-mass-ratios-refined}
 a_j/a_i=1+O(p^{-2}),\qquad b_j/b_i=1+O(p^{-2}).
\end{equation}
Now $\log(A_j/A_i)=2(p+1)(L_j-L_i)/(pq-1)$, and
$\log(B_j/B_i)=2(q+1)(L_j-L_i)/(pq-1)$. Thus the terms depending
only on $p,\kappa$ cancel before expansion, giving
\begin{align}
 \alpha_{j,p}/\alpha_{i,p}
 &=1+\frac{4\pi}{\kappa p}(\varphi_j-\varphi_i)+O(p^{-2}),
       \label{eq:alpha-ratio-refined}\\
 \beta_{j,p}/\beta_{i,p}
 &=1+\frac{4\pi}{p}(\varphi_j-\varphi_i)+O(p^{-2}).
       \label{eq:beta-ratio-refined}
\end{align}
Insert these formulas into~\eqref{eq:exact-coefficient-reduction} and
use $\nabla_{\xi_i}\Ph=\nabla R(\xi_i)-2\sum_{j\ne i}\nabla_xG(\xi_i,\xi_j)$.
Since $\eps^{m-2}+p^2\eps^\eta=o(p^{-2})$, the claimed expansion follows.
\end{proof}

\begin{corollary}
\label{cor:center-first-correction}
Let $\x^*$ be a nondegenerate critical point of $\Ph$ and write
$H_*=D^2\Ph(\x^*)$. The centers of the solution constructed at $\x^*$ satisfy
\begin{equation}\label{eq:center-first-correction}
 \x_{p,\kappa}
 =\x^*+\frac{4\pi(1+\kappa^{-1})}{p}
             H_*^{-1}\mathcal S(\x^*)+O(p^{-2}),
\end{equation}
uniformly for $\kappa\in I$. For a single peak we have
\begin{equation}\label{eq:single-center-exponential}
 |\xi_{p,\kappa}-\xi^*|
       \leq C\big(\eps^{m-2}+p\eps^\eta\big)
       \leq Cp\eps^\eta,
 \qquad \nabla R(\xi^*)=0.
\end{equation}
\end{corollary}

\begin{proof}
The normalized maps have the same zero, and
\eqref{eq:refined-reduced-expansion} gives
$|\nabla\Ph(\x_{p,\kappa})|\leq C/p$.
Invertibility of $H_*$ and convergence to $\x^*$ imply
$h:=\x_{p,\kappa}-\x^*=O(p^{-1})$.
The Green and Robin functions are smooth on the fixed interior
configuration neighborhood. Taylor expansion at $\x^*$ therefore gives
\[
 0=H_*h-\frac{4\pi(1+\kappa^{-1})}{p}\mathcal S(\x^*)
       +O\big(|h|^2+p^{-1}|h|+p^{-2}\big).
\]
Solving for $h$ proves~\eqref{eq:center-first-correction}.
For $k=1$ the interaction sum in
\eqref{eq:exact-coefficient-reduction} is empty. At the selected zero,
\eqref{eq:exact-force-error-C0} bounds
$|\nabla R(\xi_{p,\kappa})|$ by
$C(\eps^{m-2}+p\eps^\eta)$. The invertible Hessian of $R$ gives
the first inequality in~\eqref{eq:single-center-exponential};
the second uses $\eta<m-2$.
\end{proof}

\begin{remark}\label{rem:peak-location-first-correction}
By Proposition~\ref{prop:individual-peaks} in Subsection~\ref{sec:asymptotics},
$|x_i^u-\xi_i|+|x_i^v-\xi_i|=O(p\delta_i\eps^\eta)=o(p^{-2})$.
Consequently~\eqref{eq:center-first-correction} also holds for either
ordered vector of component peak points. In the single-peak case both
component peak points satisfy~\eqref{eq:single-center-exponential} as well.
\end{remark}

\subsection{The kernel of the linearized problem}
\begin{theorem}
\label{thm:constructed-nondegenerate}
Fix a compact configuration neighborhood $\K\Subset\Cc$. For all sufficiently
large $p$, every $\kappa\in I$ and every zero $\x\in\K$ of
$\mathcal F_{p,\kappa}$, set $(u,v)=z_{\x}$. The map
$t\mapsto D_{\x}z_{\x}[t]$ is an isomorphism from
$\ker D\mathcal F_{p,\kappa}(\x)$ onto the space of solutions of
\begin{equation}\label{eq:constructed-kernel}
 -\Delta f=pv^{p-1}g,\qquad -\Delta g=qu^{q-1}f
\end{equation}
with zero Dirichlet data. In particular, a simple zero gives an isolated,
nondegenerate solution of~\eqref{eq:LE}.
\end{theorem}
\begin{proof}
At a zero of the reduced equations let $Y_\nu=\partial_\nu z_{\x}$,
where the physical coordinate is held fixed. Differentiating the
projected equations gives
\begin{equation}\label{eq:tangent-linear-equation}
 \mathcal L Y_\nu
       =\sum_\mu (\partial_\nu c_\mu)(Q_\mu,Q_\mu),
 \qquad Y_\nu=0\quad\hbox{on }\partial\Om.
\end{equation}
The terms $c_\mu\partial_\nu Q_\mu$ vanish because $c=0$ here.

The matrix of moments of these tangents is invertible. Indeed define
\[
 E_{\mu\nu}=\int Q_\mu(Y_\nu^u+Y_\nu^v),\qquad \mu=(j,h).
\]
On the support of $Q_{jh}$,
$Y_\nu=\mathcal D_\nu z_{\x}-\delta_{ij}\partial_{x_\ell}z_{\x}$.
The first term has size $O(p^{-1}+p\eps^\eta)$ by
Lemma~\ref{lem:transport-data} and Proposition~\ref{prop:transport-correction}.
The second has the moment in~\eqref{eq:nonlinear-translation-Gram}.
It follows that
\begin{equation}\label{eq:tangent-moment-matrix}
 p\delta_j E_{(j,h),(i,\ell)}
       =-g_\kappa\delta_{ij}\delta_{h\ell}+o(1).
\end{equation}
The error is uniform and $g_\kappa$ is bounded away from zero, so $E$
is invertible.

At a zero of $c$, differentiation of the exact identity
\eqref{eq:force-multiplier} gives
$D\mathcal P=-\mathcal G\,Dc$, where $\mathcal G$ is the invertible
block diagonal matrix in~\eqref{eq:nonlinear-translation-Gram}.
The normalization in~\eqref{eq:reduced-C1} is nonzero, so
$\ker D\mathcal F_{p,\kappa}(\x)=\ker Dc(\x)$.

Let $w=(f,g)$ solve~\eqref{eq:constructed-kernel}. Choose numbers $t_\nu$
so that $w_0=w-\sum_\nu t_\nu Y_\nu$ has zero moments; this is possible
uniquely by~\eqref{eq:tangent-moment-matrix}. Equation
\eqref{eq:tangent-linear-equation} shows
\[
 \mathcal L w_0=-\sum_\mu(Dc\,t)_\mu(Q_\mu,Q_\mu).
\]
Thus $(w_0,-Dc\,t)$ solves the homogeneous augmented problem.
Lemma~\ref{lem:sharp-inverse} gives
$w_0=0$ and $Dc\,t=0$. Conversely, each $t\in\ker Dc$ gives a kernel
element by~\eqref{eq:tangent-linear-equation}, and the invertible moment
matrix makes this correspondence injective. At a simple zero the
linearized operator is invertible since it is Fredholm of index zero.
The implicit function theorem gives isolation. Elliptic regularity
extends the argument to weak solutions of the linearized problem.
\end{proof}

\subsection{Local uniqueness near the constructed solutions}
Fix any $\x^*\in\Cc$ and take nested product neighborhoods
$\mathcal O_0\Subset\mathcal O\Subset\Cc$ about it. Choose each disk
in $\mathcal O$ of radius less than $\rho_0/4$ to fix the order of the
centers. For a pair $z$ with zero boundary values we choose $\x$ by the
moment conditions
\begin{equation}\label{eq:explicit-tube}
 \int_\Omega Q_{jh}
 \big[(z-\mathcal Z_{\x})^u+(z-\mathcal Z_{\x})^v\big]\dd x=0,
 \qquad j=1,\ldots,k,\quad h=1,2.
\end{equation}
Here $Q_{jh}$ and $\mathcal Z_{\x}$ are evaluated at $\x$, with the
parameters from Proposition~\ref{prop:matching}.

\begin{lemma}
\label{lem:tube-modulation}
There is a constant $r_0>0$ such that if $z$ and $\x^0\in\mathcal O_0$ satisfy
$d=\|z-\mathcal Z_{\x^0}\|_\infty\leq r_0/p$, then for large $p$
there is
$\widetilde\x\in\mathcal O$ with
\begin{equation}\label{eq:modulation-bound}
 |\widetilde\xi_i-\xi_i^0|\leq Cp\delta_i(\x^0)d,\qquad
 \|z-\mathcal Z_{\widetilde\x}\|_\infty\leq Cd,
\end{equation}
such that~\eqref{eq:explicit-tube} holds at $\widetilde\x$.
This center is unique in the
corresponding sufficiently small scaled ball.
\end{lemma}
\begin{proof}
Use variables $t=(t_{i\ell})$ with
$\xi_{i\ell}(t)=\xi_{i\ell}^0+p\delta_i(\x^0)t_{i\ell}$, and set
\[
 H_{jh}(t)=\int Q_{jh,\x(t)}
       \big[(z-\mathcal Z_{\x(t)})^u+(z-\mathcal Z_{\x(t)})^v\big].
\]
Then $|H(0)|\leq Cd$. For the approximate family, the proof of
\eqref{eq:tangent-moment-matrix}, without the correction, gives
\[
 p\delta_j\int Q_{jh}\partial_{\xi_{i\ell}}
                   (\Ucal+\Vcal)
          =-g_\kappa\delta_{ij}\delta_{h\ell}+o(1).
\]
To differentiate the test functions with respect to the centers, set $K_h=e^WZ_h$. Direct differentiation
at the current configuration gives
\[
\begin{aligned}
 \partial_{\xi_{i\ell}}Q_{jh}
 ={}&(\partial_{\xi_{i\ell}}L_j)\chi_j\delta_j^{-2}
          (2K_h+y_j\cdot\nabla K_h)\\
 &-\delta_{ij}\big[(\partial_{x_\ell}\chi_j)\delta_j^{-2}K_h
           +\chi_j\delta_j^{-3}\partial_\ell K_h\big].
\end{aligned}
\]
Thus
\[
 \int|\partial_{\xi_{i\ell}}Q_{jh}|
       \leq C(1+\delta_{ij}\delta_j^{-1}),\qquad
 p\delta_i(\x^0)\int
       |\partial_{\xi_{i\ell}}Q_{jh,\x(t)}|\leq Cp
       \quad(|t|\leq C_0d).
\]
All scale ratios remain bounded on this ball. The translation term
is the contribution of order $p$ in the second estimate. The explicit
radial formulas and the projection estimates give
$\|\mathcal Z_{\x(t)}-\mathcal Z_{\x^0}\|_\infty\leq C|t|$.
Differentiating $H$ therefore yields
\begin{equation}\label{eq:modulation-Jacobian}
 DH(t)=g_\kappa\mathrm{Id}+o(1)+O(p(d+|t|))
                       \qquad(|t|\leq C_0d).
\end{equation}
Here $\delta_j(\x(t))/\delta_j(\x^0)=1+o(1)$ because the matching
scale derivatives are bounded. Choose $C_0$ using the bound on $H(0)$.
Then take $r_0$ small and $p$ large so that
$\|\mathrm{Id}-g_\kappa^{-1}DH(t)\|<1/2$ throughout this ball,
uniformly in $\kappa$. The map $t\mapsto t-g_\kappa^{-1}H(t)$ is
a contraction of the ball of radius $C_0d$ into itself. Its unique
fixed point gives~\eqref{eq:modulation-bound}, and $p\delta_i d\leq
r_0\delta_i$ keeps $\widetilde\x$ in $\mathcal O$. When $d=0$, $t=0$
satisfies the moment conditions. On $|t|\le r_1/p$ the error in the
derivative estimate is then $o(1)+O(r_1)$. Choosing $r_1>0$ small and
integrating $DH$ along segments proves local uniqueness in this case.
\end{proof}

\begin{theorem}
\label{thm:tube-uniqueness}
There exist $c_*>0$ and $p_0$ such that, for every $p\ge p_0$ and
$\kappa\in I$, any positive solution $(u,v)$ of~\eqref{eq:LE} satisfying
\begin{equation}\label{eq:polynomial-neighborhood}
 \|(u,v)-\mathcal Z_{\x^0}\|_\infty\leq c_*p^{-2}
       \quad\hbox{for some }\x^0\in\mathcal O_0
\end{equation}
has the form $(u,v)=z_{\widetilde\x}$ for exactly one zero
$\widetilde\x\in\mathcal O$ of $\mathcal F_{p,\kappa}$.
If $\x^*$ is a nondegenerate critical point of $\Ph$, the supremum-norm
ball of radius $c_*p^{-2}/2$ about the solution of
Theorem~\ref{thm:construction} contains no other positive solution.
\end{theorem}
\begin{proof}
Lemma~\ref{lem:tube-modulation} gives a center $\widetilde\x\in\mathcal O$
and a correction $w$ satisfying the moment conditions and $\|w\|_\infty\leq C_1c_*p^{-2}$.
Proposition~\ref{prop:linear-inverse} and Lemma~\ref{lem:nonlinear} give
\[
 \|w\|_\infty\leq C_2\eps^\eta+C_3p^2\|w\|_\infty^2.
\]
Choose $c_*$ so that $C_3C_1c_*<1/2$ and absorb the quadratic term;
then $\|w\|_\infty\leq2C_2\eps^\eta$. Since the given pair solves
the original equations, $w$ solves the projected nonlinear problem
at $\widetilde\x$ with all multipliers zero. The contraction in
Subsection~\ref{sec:nonlinear} applies on this ball of radius
$2C_2\eps^\eta$ for large $p$, so $w=w_{\widetilde\x}$.
To prove uniqueness of the centers, suppose
$z_{\widetilde\x}=z_{\x'}$. By Proposition~\ref{prop:individual-peaks}
in Subsection~\ref{sec:asymptotics},
the second component has a unique maximum in each fixed ball around a
concentration point. At either zero it lies within $Cp\delta_i\eps^\eta$
of the center. The labels fixed by $\mathcal O$ thus identify the same
maximum in both representations. In the coordinates of
Lemma~\ref{lem:tube-modulation} based at $\widetilde\x$ the other
zero satisfies $|t|=O(\eps^\eta)$, since $c\eps\le\delta_i\le C\eps$ uniformly in the centers.
Both centers give vanishing moments. On the segment joining them,
the derivative calculation in~\eqref{eq:modulation-Jacobian} gives
$DH=g_\kappa\mathrm{Id}+o(1)$, since
$d+|t|=O(\eps^\eta)$. Integration along the segment gives $t=0$.
For a nondegenerate critical point,
Corollary~\ref{cor:unique-reduced-zero} gives just one zero in
$\mathcal O$ after shrinking it. Its projected correction is
$O(\eps^\eta)=o(p^{-2})$, which gives the stated radius.
\end{proof}

\subsection{Energy quantization and classification of concentrating solutions}
\label{sec:single-core-identification}

We first allow $q_n/p_n$ to vary without restriction.
For positive solutions $(u_n,v_n)$ of~\eqref{eq:LE} with
$p_n,q_n\to\infty$, take interior centers $\xi_n$, scales
$\delta_n\to0$ and amplitudes $A_n,B_n>0$ such that
\begin{equation}\label{eq:identification-prefactors}
 \delta_n^2q_nB_n^{p_n}/A_n
 =\delta_n^2p_nA_n^{q_n}/B_n=1.
\end{equation}
The inner variables are
\begin{equation}\label{eq:identification-inner-variables}
 U_n(y)=q_n\bigl(u_n(\xi_n+\delta_n y)/A_n-1\bigr),\qquad
 V_n(y)=p_n\bigl(v_n(\xi_n+\delta_n y)/B_n-1\bigr).
\end{equation}
In the next lemma and proposition, local convergence means convergence of
$(U_n,V_n)$ in $C^2_{\rm loc}(\R^2)$ to a finite-mass solution $(U,V)$
of~\eqref{eq:entire-intro}. Write $a=(2\pi)^{-1}\int_{\R^2} e^V$ and
$b=(2\pi)^{-1}\int_{\R^2}e^U$.

\begin{lemma}
\label{lem:Pohozaev-no-additional-mass}
Assume local convergence and fix $\rho>0$ with $B_\rho(\xi_n)\subset\Omega$.
Suppose that the masses of $(1+V_n/p_n)^{p_n}$ and $(1+U_n/q_n)^{q_n}$
in $B_{\rho/\delta_n}$, divided by $2\pi$, converge to finite limits
$\bar a$ and $\bar b$, respectively. If
\[
 \bar a\bar b\leq2(\bar a+\bar b),
\]
then $\bar a=a$, $\bar b=b$, and both rescaled sources are tight in
$B_{\rho/\delta_n}$.
\end{lemma}
\begin{proof}
Local convergence and positivity give $x=\bar a-a\ge0$ and
$y=\bar b-b\ge0$. The identity $ab=2(a+b)$ from
Theorem~\ref{thm:known-entire} gives
\[
 \bar a\bar b-2(\bar a+\bar b)=(b-2)x+(a-2)y+xy
\]
with left side nonpositive. Since $a,b>2$, this forces $x=y=0$.
For each fixed $R$, subtract the two source
masses in the rescaled ball $B_R$ from their respective totals in the core.
The limits are the tail masses of the entire profile, both of which tend
to zero as $R\to\infty$.
\end{proof}

\begin{proposition}
\label{prop:Pohozaev-tightness-conditions}
Put $w_n=q_nu_n/A_n$ and $z_n=p_nv_n/B_n$. Write
\[
 \mu_n=\frac{q_n}{A_n}v_n^{p_n},\qquad
 \nu_n=\frac{p_n}{B_n}u_n^{q_n},
\]
so $-\Delta w_n=\mu_n$, $-\Delta z_n=\nu_n$.
Assume local convergence and fix $\rho_0>0$ with
$B_{\rho_0}(\xi_n)\subset\Omega$. Suppose that for every $r\in(0,\rho_0]$,
\[
 \int_{B_r(\xi_n)}\mu_n\dd x\longrightarrow2\pi\bar a,
 \qquad
 \int_{B_r(\xi_n)}\nu_n\dd x\longrightarrow2\pi\bar b,
 \qquad 0<\bar a,\bar b<\infty.
\]
Assume also
\[
 \sup_{B_{\rho_0}(\xi_n)}u_n/A_n\leq1+o(1),\qquad
 \sup_{B_{\rho_0}(\xi_n)}v_n/B_n\leq1+o(1),
\]
and suppose that, after translation by $\xi_n$, the gradients of $w_n$
and $z_n$ converge uniformly on each closed annulus in
$B_{\rho_0}\setminus\{0\}$ to
\[
 \nabla[-\bar a\log|x|+H_u(x)],\qquad
 \nabla[-\bar b\log|x|+H_v(x)],
\]
respectively, where $H_u,H_v$ are $C^1$ near zero. Then the inequality
in Lemma~\ref{lem:Pohozaev-no-additional-mass} holds. In particular the
sources are tight on the scale $\delta_n$ in $B_{\rho_0}(\xi_n)$.
\end{proposition}
\begin{proof}
For the normalized equations the primitive is
\[
 F_n=\frac{p_n}{p_n+1}\frac{v_n}{B_n}\mu_n
       +\frac{q_n}{q_n+1}\frac{u_n}{A_n}\nu_n.
\]
Its partial derivatives with respect to $z_n$ and $w_n$ are $\mu_n$ and $\nu_n$, respectively, and
$0\le F_n\le(1+o(1))(\mu_n+\nu_n)$.
The cross Pohozaev identity gives
\[
 r\int_{\partial B_r(\xi_n)}
 (\partial_\nu w_n\partial_\nu z_n
   -\partial_\tau w_n\partial_\tau z_n+F_n)
 =2\int_{B_r(\xi_n)}F_n.
\]
Drop $F_n\ge0$ from the boundary integral. First let $n\to\infty$
at fixed $r$, using the assumed gradient convergence, then let
$r\downarrow0$. The boundary derivative term tends to
$2\pi\bar a\bar b$, whereas the right side has upper limit at
most $4\pi(\bar a+\bar b)$. The preceding lemma applies.
\end{proof}

\begin{lemma}\label{lem:bridge-log-inverse}
Fix $\kappa\in I$ and put $\ell(y)=1+\log(1+|y|)$. Let $X$ consist of
the continuous pairs on $\R^2$ for which
$\|f\|_X=\sup_y (|f_1(y)|+|f_2(y)|)/\ell(y)$ is finite.
For a scalar function the same norm is $\sup_y |f(y)|/\ell(y)$.
For a scalar source define
\[
 \mathcal G g(y)=-\frac1{2\pi}\int_{\mathbb R^2}
       \log\frac{|y-z|}{|z|}\,g(z)\,dz.
\]
For some $m>2$, suppose the coefficients $c_{j,n}$ are measurable,
$0\leq c_{j,n}(y)\leq C(1+|y|)^{-m}$, and
$c_{1,n}\to e^V$, $c_{2,n}\to e^U$ locally uniformly, where
$(U,V)=(U_{s_\kappa},V_{s_\kappa})$ and $V(0)=0$.
Set $K_nf=(\mathcal G(c_{1,n}f_2),\mathcal G(c_{2,n}f_1))$
and $Kf=(\mathcal G(e^V f_2),\mathcal G(e^U f_1))$.
For all sufficiently large $n$ and pairs $f,h\in X$, differentiable
at zero, which satisfy $f=K_nf+h$ and $f_1(0)=f_2(0)=0$, one has
\begin{equation}\label{eq:bridge-log-inverse}
 \|f\|_X\leq C\bigl(\|h\|_X+
       |\nabla h_2(0)|+|\nabla f_2(0)|\bigr).
\end{equation}

\end{lemma}
\begin{proof}
Splitting off $|y-z|<1$ gives
\begin{equation}\label{eq:bridge-log-potential-bound}
 \|\mathcal G g\|_X\leq C\left(\|g\|_\infty+
             \int(1+|\log|z||)|g(z)|\,dz\right).
\end{equation}
For $|g(z)|\leq C(1+|z|)^{-m}\ell(z)$, splitting the integral into
$|z|\leq |y|/2$, $|y-z|<|y|/2$, and their complement also shows
\[
 \frac{\mathcal Gg(y)}{\ell(y)}
       +\frac1{2\pi}\int g\longrightarrow0
 \quad (|y|\to\infty),
\]
uniformly over this class of sources. On bounded sets the logarithmic
potentials are equicontinuous, so $K$ is compact on $X$.
Truncating the sources outside a large
ball and then using local uniform convergence proves $K_n\to K$ in
operator norm. The same argument with the kernel $z/|z|^2$ proves
convergence of $f\mapsto\nabla(K_nf)_2(0)$ in operator norm.

If~\eqref{eq:bridge-log-inverse} failed, we could normalize
$\|f_n\|_X=1$ with $\|h_n\|_X+|\nabla(h_n)_2(0)|+|\nabla(f_n)_2(0)|\to0$.
Compactness then gives a subsequential limit $f=Kf$ with $\|f\|_X=1$
and $f(0)=0$. Passing to the limit in the gradient of
$f_n-h_n=K_nf_n$ at zero gives $\nabla f_2(0)=0$.
Since $f\in X$, it satisfies the growth bound
$|f(y)|\leq C_\tau(1+|y|)^\tau$ for any $0<\tau<1$.
The matrix $A=\left(\begin{smallmatrix}0&1\\1&0\end{smallmatrix}\right)$
is symmetric, entrywise nonnegative, irreducible and invertible. Since $f(0)=0$,
the sublinear-growth assertion of~\cite[Theorem~2.1(1)]{LZkernel}
implies that $f$ is a linear combination of the translation modes.
Their coefficients vanish because $\nabla f_2(0)=0$ and
$D^2V(0)=-e^{U(0)}\mathrm{Id}/2$, a contradiction.
\end{proof}

\begin{lemma}\label{lem:multicore-entry}
Let $p_n,q_n\to\infty$, with $\kappa_n=q_n/p_n$ in a fixed
compact interval $I\Subset(0,\infty)$, and let $(u_n,v_n)$ be
positive solutions. Suppose that for distinct interior points
$\xi_i^*$ and positive constants $\theta_i^u,\theta_i^v$,
\begin{equation}\label{eq:multicore-energy-concentration}
 P_nu_n^{q_n+1}\dd x\rightharpoonup
       \sum_{i=1}^k\theta_i^u\delta_{\xi_i^*},\qquad
 P_nv_n^{p_n+1}\dd x\rightharpoonup
       \sum_{i=1}^k\theta_i^v\delta_{\xi_i^*}
 \quad\hbox{in }\mathcal M(\overline\Omega).
\end{equation}
No critical-point or nondegeneracy condition is assumed on
$(\xi_1^*,\ldots,\xi_k^*)$.
Choose $\rho>0$
so small that the closed balls $\overline B_{8\rho}(\xi_i^*)$ are
pairwise disjoint and contained in $\Omega$. For all sufficiently
large $n$, let $\xi_{i,n}$ be a maximum point of $v_n$ on
$\overline B_{4\rho}(\xi_i^*)$, and set
\begin{equation}\label{eq:multicore-entry-normalization}
 B_{i,n}=v_n(\xi_{i,n}),\qquad
 A_{i,n}=\kappa_n^{1/(q_n+1)}
                 B_{i,n}^{(p_n+1)/(q_n+1)},\qquad
 \delta_{i,n}^2=\frac{A_{i,n}}{q_nB_{i,n}^{p_n}}.
\end{equation}
Then $\xi_{i,n}\to \xi_i^*$, $\delta_{i,n}\to0$, and these quantities
satisfy both identities in~\eqref{eq:identification-prefactors}.
For
\[
 U_{i,n}(y)=q_n\left(\frac{u_n(\xi_{i,n}+\delta_{i,n}y)}{A_{i,n}}-1\right),
 \qquad
 V_{i,n}(y)=p_n\left(\frac{v_n(\xi_{i,n}+\delta_{i,n}y)}{B_{i,n}}-1\right),
\]
one has, for each fixed $R<\infty$,
\begin{equation}\label{eq:multicore-entry-local-profile}
 (U_{i,n},V_{i,n})-(U_{s_{\kappa_n}},V_{s_{\kappa_n}})
       \longrightarrow0\quad\hbox{in }C^2(\overline B_R),
 \qquad V_{i,n}(0)=0,\quad\nabla V_{i,n}(0)=0.
\end{equation}
The amplitudes and scales satisfy
\begin{equation}\label{eq:multicore-entry-amplitudes}
 A_{i,n}-A_{\kappa_n}\to0,\qquad
 B_{i,n}-B_{\kappa_n}\to0,\qquad
 \frac1{p_n}\log\frac1{\delta_{i,n}}-\lambda_{\kappa_n}\to0.
\end{equation}
The sources
$f_{i,n}=(1+V_{i,n}/p_n)^{p_n}$ and
$g_{i,n}=(1+U_{i,n}/q_n)^{q_n}$ are tight in each fixed physical
core:
\begin{equation}\label{eq:multicore-entry-tightness}
 \lim_{R\to\infty}\limsup_{n\to\infty}
 \int_{R<|y|<2\rho/\delta_{i,n}}(f_{i,n}+g_{i,n})\,dy=0.
\end{equation}
For every fixed
\[
 2<m_0<\min_{\kappa\in I}\min\{a_\kappa,b_\kappa\},
\]
there is $C$, independent of $i$ and $n$, such that, after discarding
finitely many terms,
\begin{equation}\label{eq:multicore-entry-pointwise-tail}
 U_{i,n}(y),\ V_{i,n}(y)
       \le C-m_0\log(1+|y|),\qquad |y|\le\rho/\delta_{i,n}.
\end{equation}
In particular, both normalized sources on this smaller core are
bounded by $C(1+|y|)^{-m_0}$.

All the weights in~\eqref{eq:multicore-energy-concentration} are
$8\pi e$. Finally, with $S=\{\xi_1^*,\ldots,\xi_k^*\}$,
\begin{align}
 p_nu_n-2\pi A_{\kappa_n}b_{\kappa_n}
                \sum_{i=1}^kG(\cdot,\xi_i^*)&\longrightarrow0,
       \label{eq:multicore-entry-outer-u}\\
 p_nv_n-2\pi B_{\kappa_n}b_{\kappa_n}
                \sum_{i=1}^kG(\cdot,\xi_i^*)&\longrightarrow0
       \label{eq:multicore-entry-outer-v}
\end{align}
in $C^1_{\rm loc}(\overline\Omega\setminus S)$.
\end{lemma}

\begin{proof}
By \eqref{eq:multicore-energy-concentration}, $E_n=O(p_n^{-1})$.
Proposition~\ref{prop:pde-energy-maximum-growth} therefore bounds both
components uniformly, and H\"older's inequality gives
\begin{equation}\label{eq:multicore-entry-source-bound}
 \alpha_n:=\int_\Omega v_n^{p_n}=O(p_n^{-1}),\qquad
 \beta_n:=\int_\Omega u_n^{q_n}=O(p_n^{-1}).
\end{equation}
For each compact $K\subset\overline\Omega\setminus S$,
Lemma~\ref{lem:local-green-smallness} gives
\begin{equation}\label{eq:multicore-entry-exterior}
 \|u_n\|_{L^\infty(K)}+\|v_n\|_{L^\infty(K)}=O(p_n^{-1}).
\end{equation}
Pass to a subsequence with $\kappa_n\to\kappa\in I$. Since $p_n/P_n$
then has a positive limit, Proposition~\ref{prop:all-path-source-robin}
gives constants $\alpha_i,\beta_i>0$ such that
\begin{equation}\label{eq:multicore-entry-source-measures}
 p_nv_n^{p_n}\,dx\rightharpoonup\sum_i\alpha_i\delta_{\xi_i^*},
 \qquad
 p_nu_n^{q_n}\,dx\rightharpoonup\sum_i\beta_i\delta_{\xi_i^*}.
\end{equation}
The corresponding potentials satisfy
\begin{equation}\label{eq:multicore-entry-preliminary-green}
 p_nu_n\longrightarrow\sum_i\alpha_iG(\cdot,\xi_i^*),\qquad
 p_nv_n\longrightarrow\sum_i\beta_iG(\cdot,\xi_i^*)
       \quad\hbox{in }C^1_{\rm loc}(\overline\Omega\setminus S).
\end{equation}

Fix $i$, and suppress this index temporarily. Set
$M_n=\max_{\overline B_{4\rho}(\xi_i^*)}u_n$ and
$N_n=\max_{\overline B_{4\rho}(\xi_i^*)}v_n$.
The positive energy weights imply $M_n,N_n\ge c>0$, whereas the
uniform bound gives $M_n,N_n\le C$. For instance,
$|B_{4\rho}|N_n^{p_n+1}\ge c/P_n$ for all large $n$.
Together with~\eqref{eq:multicore-entry-exterior}, this shows that
both maxima are interior and all their maximum points converge to
$\xi_i^*$.

Suppose first that $q_n\ge p_n$, put
$r_n=(q_n+1)/(p_n+1)$, and let
$\ell_n=r_n^{-1/(p_n+1)}=1+O(p_n^{-1})$.
The lower inequality in Lemma~\ref{lem:pde-peak-comparison} gives
$v_n\ge\ell_nu_n^{r_n}$ throughout $\Omega$.
There is also the following local upper comparison:
\begin{equation}\label{eq:multicore-entry-local-comparison}
 v_n\le M_n^{r_n-1}u_n+C/p_n
       \quad\hbox{on }B_{4\rho}(\xi_i^*).
\end{equation}
To prove it, let $h_n=v_n-M_n^{r_n-1}u_n$. On $\{h_n>0\}$,
\[
 -\Delta h_n=u_n^{q_n}-M_n^{r_n-1}v_n^{p_n}<0,
\]
because $u_n\le M_n$ and
$(r_n-1)(p_n+1)=q_n-p_n$. On the boundary,
$h_n\le C/p_n$ by~\eqref{eq:multicore-entry-exterior}.
The maximum principle proves~\eqref{eq:multicore-entry-local-comparison}.
Evaluating the lower comparison at a maximum point of $u_n$, and
the upper comparison at $\xi_{i,n}$, gives
\[
 \ell_nM_n^{r_n}\le N_n\le M_n^{r_n}+C/p_n,
 \qquad u_n(\xi_{i,n})=M_n(1+O(p_n^{-1})).
\]
If $q_n<p_n$, apply the same comparison with the components interchanged
and keep $\xi_{i,n}$ at a maximum of $v_n$. With
$t_n=(p_n+1)/(q_n+1)$ it gives
\[
 t_n^{-1/(q_n+1)}N_n^{t_n}\le M_n
       \le N_n^{t_n}+C/p_n,
 \qquad
 u_n(\xi_{i,n})\ge t_n^{-1/(q_n+1)}N_n^{t_n}.
\]
Thus in either case the amplitudes in
\eqref{eq:multicore-entry-normalization} satisfy
\begin{equation}\label{eq:multicore-entry-comparable-peaks}
 c\le A_{i,n},B_{i,n}\le C,\qquad
 A_{i,n}/M_n=1+O(p_n^{-1}),\qquad
 u_n(\xi_{i,n})/A_{i,n}=1+O(p_n^{-1}).
\end{equation}
On the rescaled ball, $U_{i,n}\le C$ and $V_{i,n}\le0$.
At its center $|U_{i,n}(0)|\le C$.

If $p_nN_n^{p_n}$ were bounded on a subsequence, then
$P_nv_n^{p_n+1}\le C$ on $B_{4\rho}(\xi_i^*)$ on that subsequence.
Its weak limit there could not have a positive atom at $\xi_i^*$.
Consequently $p_nN_n^{p_n}\to\infty$ and
$\delta_{i,n}\to0$. Substitution of~\eqref{eq:multicore-entry-normalization}
gives both normalization identities in~\eqref{eq:identification-prefactors}.

The normalized equations have right sides bounded by $1$ and $e^C$.
The upper bounds just obtained and the bounded center values give
two-sided bounds on each fixed rescaled ball, by the inhomogeneous
Harnack inequality applied to $C-U_{i,n}$ and $-V_{i,n}$ (with a
fixed positive constant added if necessary). Interior elliptic
estimates then give subsequential $C^2_{\rm loc}$ convergence.
The global source bounds and~\eqref{eq:multicore-entry-comparable-peaks}
give a uniform bound for the integrals of each normalized source
over $B_{2\rho/\delta_{i,n}}$. Thus the limiting entire pair has
finite positive masses. By Theorem~\ref{thm:known-entire}, it is
radial about a common center and its masses $a,b$ satisfy
$a,b>2$ and $ab=2(a+b)$. Since $V\le0$ and $V(0)=0$, this center
is the origin.

Pass to a further subsequence with $(A_{i,n},B_{i,n})\to(A_i^*,B_i^*)$.
For every fixed $0<r\le2\rho$, the source measures in
\eqref{eq:multicore-entry-source-measures} give
\[
 \frac{q_n}{A_{i,n}}\int_{B_r(\xi_{i,n})}v_n^{p_n}
       \longrightarrow\frac{\kappa\alpha_i}{A_i^*}
          =2\pi\bar a_i,\qquad
 \frac{p_n}{B_{i,n}}\int_{B_r(\xi_{i,n})}u_n^{q_n}
       \longrightarrow\frac{\beta_i}{B_i^*}
          =2\pi\bar b_i.
\]
By~\eqref{eq:multicore-entry-preliminary-green}, the gradients of $q_nu_n/A_{i,n}$ and
$p_nv_n/B_{i,n}$, after translation by $\xi_{i,n}$, converge on
fixed punctured annuli to those of
$-\bar a_i\log|x|+H_i^u(x)$ and
$-\bar b_i\log|x|+H_i^v(x)$, respectively. The functions $H_i^u,H_i^v$
are smooth near zero because the other poles lie outside the ball.
By~\eqref{eq:multicore-entry-comparable-peaks} and the choice of $\xi_{i,n}$,
\[
 \sup_{B_{2\rho}(\xi_{i,n})}\frac{u_n}{A_{i,n}}
       \le1+O(p_n^{-1}),\qquad
 \sup_{B_{2\rho}(\xi_{i,n})}\frac{v_n}{B_{i,n}}\le1.
\]
Proposition~\ref{prop:Pohozaev-tightness-conditions} now gives
$\bar a_i\bar b_i\le2(\bar a_i+\bar b_i)$. Hence
Lemma~\ref{lem:Pohozaev-no-additional-mass} gives
$\bar a_i=a$, $\bar b_i=b$ and
\eqref{eq:multicore-entry-tightness}.

The circle $\partial B_{2\rho}(\xi_{i,n})$ is separated from $S$,
so~\eqref{eq:multicore-entry-exterior} and the amplitude lower
bounds give the vanishing averages in Assumption~\ref{def:simple-bubble}
of Appendix~\ref{sec:necessary}. Theorem~\ref{thm:necessary} then gives
\[
 a=a_\kappa,\quad b=b_\kappa,\quad
 A_i^*=A_\kappa,\quad B_i^*=B_\kappa,\quad
 p_n^{-1}\log(1/\delta_{i,n})\to\lambda_\kappa.
\]
The masses, the center and the normalization $V(0)=0$ determine the
profile $(U_{s_\kappa},V_{s_\kappa})$ uniquely. The bounds
in~\eqref{eq:multicore-entry-comparable-peaks} give
\eqref{eq:necessary-relative-height}, so both local energies,
multiplied by $p_n$, converge to $2\pi e b_\kappa$.
As $P_n/p_n\to2\kappa/(1+\kappa)$, the corresponding weights in
\eqref{eq:multicore-energy-concentration} equal $8\pi e$.
The source masses are
\[
 \alpha_i=2\pi A_\kappa a_\kappa/\kappa
          =2\pi A_\kappa b_\kappa,\qquad
 \beta_i=2\pi B_\kappa b_\kappa.
\]
Substitution in~\eqref{eq:multicore-entry-preliminary-green} gives
the two Green limits on this subsequence.

To estimate the sources away from the center, extend $f_{i,n}$ by zero outside
$B_{2\rho/\delta_{i,n}}$. For $|y|\le\rho/\delta_{i,n}$, the
center-subtracted Green representation gives
\begin{equation}\label{eq:multicore-entry-centered-potential}
 U_{i,n}(y)-U_{i,n}(0)
   =\frac1{2\pi}\int\log\frac{|z|}{|y-z|}f_{i,n}(z)\,dz
       +\mathcal H_{i,n}(y),\qquad
 |\mathcal H_{i,n}(y)|\le C.
\end{equation}
Indeed, the regular part of the Green function on this fixed
interior ball has bounded oscillation, and its normalized total
source mass is bounded. The source outside $B_{2\rho}(\xi_{i,n})$
is a distance at least $\rho$ from the smaller physical ball;
its Green contribution and its center value are bounded after
multiplication by $q_n/A_{i,n}$. This includes the other cores.
The identical representation holds for $V_{i,n}$ and $g_{i,n}$.

Given $\varepsilon>0$, choose $R\ge1$ so that, for all sufficiently
large $n$, the source mass outside $B_R$ is at most $\varepsilon$
and its mass inside $B_R$ is at least
$2\pi a_\kappa-\varepsilon$. For $|y|\ge2R$, the latter part of
the logarithmic integral is at most
\[
 -(2\pi a_\kappa-\varepsilon)\log|y|+C_R.
\]
For the remaining part use
\[
 \log\frac{|z|}{|y-z|}
 \le \log(1+|y|)
       +1_{\{|y-z|<1\}}|\log|y-z||.
\]
Since $0\le f_{i,n}\le1$, this gives the upper bound
$\varepsilon\log(1+|y|)+C$ for the remaining integral.
Together with~\eqref{eq:multicore-entry-centered-potential}, it
proves $U_{i,n}\le C-m_0\log(1+|y|)$ when $m_0<a_\kappa$ and
$\varepsilon$ is sufficiently small. For $V_{i,n}$ use
$0\le g_{i,n}\le e^C$ and $m_0<b_\kappa$.
The already proved upper bounds cover $|y|\le2R$.
Finally $(1+t/j)^j\le e^t$ for $t>-j$ gives the source decay.

Every subsequence admits a further subsequence on which $\kappa_n\to\kappa\in I$
and the preceding limits hold at all $k$ points. The limiting profile
and its parameters are uniquely determined by $\kappa$ and depend
continuously on it. Hence~\eqref{eq:multicore-entry-local-profile},
\eqref{eq:multicore-entry-amplitudes} and the outer Green limits hold
along the full sequence with parameter $\kappa_n$. If tightness failed,
or if the constants in~\eqref{eq:multicore-entry-pointwise-tail} were
unbounded for some admissible $m_0$, applying the same argument to a
violating subsequence would give a contradiction.
\end{proof}

\begin{proposition}\label{prop:bounded-energy-finite-cores}
Fix $I\Subset(0,\infty)$. Let $p_n,q_n\to\infty$,
$q_n/p_n\in I$, and let $(u_n,v_n)$ be positive solutions
of~\eqref{eq:LE} with $\sup_nP_nE_n<\infty$.
Every subsequence has a further subsequence for which there are an
integer $k\ge1$ and distinct points $\xi_1^*,\ldots,\xi_k^*\in\Omega$
such that, as measures on $\overline\Omega$,
\[
 P_nu_n^{q_n+1}\,dx\rightharpoonup8\pi e\sum_{i=1}^k\delta_{\xi_i^*},
 \qquad
 P_nv_n^{p_n+1}\,dx\rightharpoonup8\pi e\sum_{i=1}^k\delta_{\xi_i^*}.
\]
The configuration $\x^*=(\xi_1^*,\ldots,\xi_k^*)$ satisfies
$\nabla\Phi_k(\x^*)=0$. The core and exterior conclusions
of Lemma~\ref{lem:multicore-entry} hold on that subsequence.
In particular, if $P_nE_n\to8\pi e k_0$
for a fixed positive integer $k_0$, then every such extracted
configuration has exactly $k_0$ points.
\end{proposition}
\begin{proof}
By Proposition~\ref{prop:common-concentration-all-paths}, the two
limiting energy measures have the same nonempty finite support in
$\Omega$ after passage to a subsequence. Lemma~\ref{lem:multicore-entry}
gives mass $8\pi e$ at each point and the stated convergence near
and away from the peaks. Testing against the constant function one gives
$P_nE_n\to8\pi e k$, so a limit of $8\pi e k_0$ forces $k=k_0$.

By the exterior limits of Lemma~\ref{lem:multicore-entry}, each
component has the same source mass at every point. Canceling $\gamma_i\eta_i>0$
in \eqref{eq:all-path-weighted-balance} gives
$\nabla R(\xi_i^*)=2\sum_{j\ne i}\nabla_xG(\xi_i^*,\xi_j^*)$, hence
$\nabla\Phi_k(\x^*)=0$ by \eqref{eq:Phi-gradient}.
\end{proof}

\begin{proof}[Proof of Theorem~\ref{thm:multicore-identification}]
Proposition~\ref{prop:bounded-energy-finite-cores} gives a subsequence
with the concentration and balance in \eqref{eq:bounded-energy-quantization}.
Fix its limiting configuration $\x^*$ and pass, if necessary, to a
subsequence with $\kappa_n\to\kappa_0\in I$. We compare each peak
with the radial solution having the same central values.

Use the centers, amplitudes and scales from Lemma~\ref{lem:multicore-entry},
\[
 B_{i,n}=v_n(\xi_{i,n}),\qquad
 A_{i,n}=\kappa_n^{1/(q_n+1)}B_{i,n}^{(p_n+1)/(q_n+1)},\qquad
 \delta_{i,n}^2=\frac{A_{i,n}}{q_nB_{i,n}^{p_n}},\qquad
 L_{i,n}=\log(1/\delta_{i,n}).
\]
Let $(U_{i,n},V_{i,n})$ be the corresponding inner functions in
\eqref{eq:identification-inner-variables}, and put $s_{i,n}=U_{i,n}(0)$.
Thus $V_{i,n}(0)=0$ and $\nabla V_{i,n}(0)=0$. The lemma gives
\begin{equation}\label{eq:multicore-leading}
 s_{i,n}-s_{\kappa_n}\to0,\qquad
 L_{i,n}/p_n-\lambda_{\kappa_n}\to0,\qquad
 A_{i,n}\to A_{\kappa_0}>0,\quad B_{i,n}\to B_{\kappa_0}>0.
\end{equation}
Decrease the radius supplied by Lemma~\ref{lem:multicore-entry}
and choose $\rho$ smaller than half that radius, with
$B_{8\rho}(\xi_{i,n})$ disjoint and interior. For a common $m_0>2$
the same lemma gives
\begin{equation}\label{eq:multicore-actual-tail}
 U_{i,n}(y),V_{i,n}(y)\leq C-m_0\log(1+|y|)
       \quad (|y|\leq2\rho/\delta_{i,n}),
\end{equation}
and $u_n,v_n=O(p_n^{-1})$ outside the union of the fixed balls around the centers.
For the rest of this proof we usually omit $n$, writing $p=p_n$, $q=q_n$
and $\kappa=\kappa_n$. Constants may depend on the sequence and the
fixed compact sets.

Let $(U_i^r,V_i^r)=(U_{p,\kappa,s_i},V_{p,\kappa,s_i})$ be the
exact radial solution with the same center values. By
\eqref{eq:multicore-leading}, its parameters belong to the compact
range of Proposition~\ref{prop:finite-expansion}. It satisfies the
same logarithmic bound, after decreasing $m_0$ if needed.
On $D_i=B_{\rho/\delta_i}$ put $w_i=(U_i-U_i^r,V_i-V_i^r)$.
Define measurable coefficients on the whole plane by
\[
 c_{1,i}=1_{D_i}\int_0^1F_p'(V_i^r+t(V_i-V_i^r))\,dt,
 \qquad
 c_{2,i}=1_{D_i}\int_0^1F_q'(U_i^r+t(U_i-U_i^r))\,dt.
\]
For a fixed $2<m<m_0$ they are bounded by $C(1+|y|)^{-m}$ and
converge locally to $e^{V_{s_{\kappa_0}}},e^{U_{s_{\kappa_0}}}$.
Let $K_i f=(\mathcal G(c_{1,i}f_2),\mathcal G(c_{2,i}f_1))$,
with $\mathcal G$ and $X$ as in Lemma~\ref{lem:bridge-log-inverse}.

The centered Green formulas give
\begin{equation}\label{eq:multicore-centered-equation}
 w_i=K_iw_i+h_i+\tau_i\quad\hbox{on }D_i.
\end{equation}
The function $h_i$ contains the regular part of the Green potential
and the logarithmic potentials from $B_\rho(\xi_j)$ for $j\ne i$.
Before extension its first component is
\begin{align*}
 (h_i)_1(y)={}&-\frac q{A_i}\int_\Omega
 [H(\xi_i+\delta_i y,z)-H(\xi_i,z)]v(z)^p\,dz\\
 &-\frac q{2\pi A_i}\sum_{j\ne i}\int_{B_\rho(\xi_j)}
       \log\frac{|\xi_i+\delta_i y-z|}{|\xi_i-z|}\,v(z)^p\,dz.
\end{align*}
The second component uses $p/B_i$ and $u^q$.
The source mass in each ball is $O(p^{-1})$ by tightness and the
amplitude bounds. The total mass is also $O(p^{-1})$.
Smoothness of $H$ in the first variable and separation of the cores
therefore give bounded physical first derivatives on $B_{2\rho}(\xi_i)$.
Extend $h_i$ by a fixed physical cutoff equal to one on $B_\rho(\xi_i)$.
Then
\begin{equation}\label{eq:multicore-regular-forcing}
 h_i(0)=0,\qquad |h_i(y)|\leq C\min\{\delta_i|y|,1\},\qquad
 |\nabla h_i(0)|\leq C\delta_i.
\end{equation}

The term $\tau_i$ is the difference of two centered potentials. The
first comes from the source of the given solution outside the union
of the balls $B_\rho(\xi_j)$, the second from the radial source outside
$D_i$. For the first, $u,v\leq C/p$, the identities
in~\eqref{eq:identification-prefactors} and $L_i=O(p)$ give
$\exp[-c p\log p+Cp]$ for its rescaled supremum norm, mass and
absolute logarithmic moment. The radial tail is $O(r^{-m_0})$.
Consequently, choosing a fixed
$0<\gamma<\min\{1,m-2\}$ sufficiently small,
\begin{equation}\label{eq:multicore-tail-forcing}
 \|\tau_i\|_X+|\nabla(\tau_i)_2(0)|\leq C\delta_i^\gamma.
\end{equation}
Here the sources of the given solution are extended by zero outside $\Omega$.

Extend $w_i$ outside $D_i$ by the right side of
\eqref{eq:multicore-centered-equation}. Because the coefficients of
$K_i$ vanish there, the equation holds on the whole plane without
altering $w_i$ on $D_i$. Set $f_i=w_i-h_i$. It satisfies
\[
 f_i=K_if_i+K_ih_i+\tau_i,\qquad f_i(0)=0,\qquad
 \nabla(f_i)_2(0)=-\nabla(h_i)_2(0).
\]
The last identity holds since $\nabla V_i(0)=\nabla V_i^r(0)=0$.
Splitting at $r=\delta_i^{-1}$,
the coefficient decay and~\eqref{eq:multicore-regular-forcing} imply
\[
 \|c_{j,i}(h_i)_{3-j}\|_\infty+
 \int(1+|\log|y||)c_{j,i}|(h_i)_{3-j}|\,dy
 \leq C\delta_i^\gamma.
\]
The center derivative integral is bounded by
$C\delta_i\int(1+|y|)^{-m}dy$. Apply
Lemma~\ref{lem:bridge-log-inverse} to obtain
\begin{equation}\label{eq:multicore-radial-error}
 \|w_i-h_i\|_X\leq C\delta_i^\gamma.
\end{equation}
The estimate on $h_i$ in~\eqref{eq:multicore-regular-forcing} allows
values of order one at a fixed physical distance from the center.

Let $f_i^a=1_{D_i}F_p(V_i)$ and
$g_i^a=1_{D_i}F_q(U_i)$. The mean-value formula, the preceding
estimates and the radial tails outside $D_i$ give
\begin{equation}\label{eq:multicore-source-error}
 \|f_i^a-F_p(V_i^r)\|_\infty+
 \int_{\mathbb R^2}(1+|\log|y||)|f_i^a-F_p(V_i^r)|\,dy
 \leq C\delta_i^\gamma,
\end{equation}
and the analogous bound for $g_i^a-F_q(U_i^r)$.
On $D_i$ the source difference is $c_{j,i}(w_i)_{3-j}$ for $j=1,2$.
We have already estimated the part involving $h_i$. The other part
is bounded by $C\delta_i^\gamma(1+r)^{-m}(1+\log(1+r))$.

Put $d_n=\max_i\delta_{i,n}^\gamma$. By
\eqref{eq:multicore-leading}, $d_n\leq e^{-c p_n}$.
Write $a_i=a_{p,\kappa}(s_i)$ and $b_i=b_{p,\kappa}(s_i)$ for the
logarithmic slopes, and $c_i=c_{p,\kappa}(s_i)$ and $d_i=d_{p,\kappa}(s_i)$
for the constant terms in the radial tails.
In the Green formulas at $\xi_i$, the error in the mass from
$B_\rho(\xi_i)$ is multiplied by $L_i=O(p)$. In the regular part
of this integral and in the integrals over $B_\rho(\xi_j)$, $j\ne i$,
replacing the source point by its center gives an error bounded using
\begin{equation}\label{eq:multicore-truncated-moment}
 \int_{|y|<\rho/\delta_j}\min\{\delta_j|y|,1\}(1+|y|)^{-m}\,dy
       \leq C\delta_j^\gamma.
\end{equation}
Polar integration bounds the integral by $O(\delta_j)$ for $m>3$,
$O(\delta_j|\log\delta_j|)$ for $m=3$, and $O(\delta_j^{m-2})$
for $2<m<3$. Each bound is $O(\delta_j^\gamma)$. Replacing the source
masses by the radial masses using~\eqref{eq:multicore-source-error} gives
\begin{align}
 q+c_i-a_iL_i+2\pi a_iR(\xi_i)
 -2\pi\sum_{j\ne i}\frac{A_j}{A_i}a_jG(\xi_i,\xi_j)
       &=O(pd_n),\label{eq:multicore-matching-u}\\
 p+d_i-b_iL_i+2\pi b_iR(\xi_i)
 -2\pi\sum_{j\ne i}\frac{B_j}{B_i}b_jG(\xi_i,\xi_j)
       &=O(pd_n).\label{eq:multicore-matching-v}
\end{align}
Here the scales and amplitudes come from the given solution.
Since $L_j-L_i=o(p)$ by~\eqref{eq:multicore-leading}, the exact amplitude
formulas give
\[
 \frac{A_j}{A_i}
 =\exp\left(\frac{2(p+1)}{pq-1}(L_j-L_i)\right)=1+o(1),\qquad
 \frac{B_j}{B_i}=1+o(1).
\]
The interaction terms in~\eqref{eq:multicore-matching-u}--
\eqref{eq:multicore-matching-v} are therefore $O(1)$.
Subtracting $\kappa$ times the second equation from the first gives
$(a_i-\kappa b_i)L_i=O(1)$, since $pd_n=o(1)$.
The expansion of the finite-exponent profile and the bounds $cp\le L_i\le Cp$ yield
$a(s_i)-\kappa b(s_i)=O(p^{-1})$.
Because $s_i-s_\kappa\to0$ and
$a'(s_\kappa)-\kappa b'(s_\kappa)$ is uniformly nonzero on $I$,
\[
 s_i-s_\kappa=O(p^{-1}).
\]
The second equation then gives $L_i-p/b_\kappa=O(1)$.
Thus $\ell_i=L_i-p/b_\kappa$ and $t_i=p(s_i-s_\kappa)$ are bounded.
Bounded scale ratios follow at this point, and the amplitude ratios
improve to $1+O(p^{-1})$.

Set $J(s)=\int_{\mathbb R^2}(1+U_{p,\kappa,s}/q)_+^{q+1}\,dy$.
Its integrand equals $(1+U_{p,\kappa,s}/q)F_q(U_{p,\kappa,s})$.
The logarithmic profile bound and the integrable power tail in
Proposition~\ref{prop:finite-expansion} give $J(s_i)=2\pi b_\kappa+O(p^{-1})$
and $|J'(s)|\le C$ on the compact parameter range. The derivative of
$(1+t/q)_+^{q+1}$ is $(1+1/q)F_q(t)$, bounded by $C(1+r)^{-m}$, $m>2$,
between $U_i$ and $U_i^r$. Integrating their difference as in
\eqref{eq:multicore-radial-error}--\eqref{eq:multicore-source-error},
including the radial tails, gives
\begin{equation}\label{eq:multicore-energy-integral}
 p\int_{B_\rho(\xi_i)}u^{q+1}=A_iB_iJ(s_i)+O(e^{-cp}).
\end{equation}
Inserting $L_i=p/b_\kappa+O(1)$ in \eqref{eq:Ai}--\eqref{eq:Bi} gives
$\log(A_iB_i)=1-(1+\kappa^{-1})(\log p)/p+O(p^{-1})$.
The exterior energy is superexponentially small. Sum over $i$ and
use $(P_n/p)2\pi e b_\kappa=8\pi e$, $2/P_n=1/p+1/q$ and
$\log(P_n/p)=O(1)$ to obtain \eqref{eq:quantized-energy-correction}.
If $P_nE_n\to8\pi e k_0$, every concentrating subsequence has $k=k_0$.
If the remainders multiplied by $P_n$ were unbounded, one could choose a subsequence
on which their absolute values tend to infinity. The estimate just proved
bounds them on a further subsequence. Thus~\eqref{eq:quantized-energy-correction}
holds along the full sequence in this case.

The uniform expansions~\eqref{eq:Mu-expanded}--\eqref{eq:Mv-expanded}
place $(\ell,t)$ within $O(p^{-1})$ of the limiting matching point.
Let $(L_i^*,s_i^*)$ be the exact matched parameters at the same
configuration. The full matching Jacobian on a convex neighborhood
of this point is its uniformly invertible block diagonal limit plus
$O(p^{-1})$. Integrating the Jacobian along the segment between the
two parameter vectors and using the preceding estimates gives
\begin{equation}\label{eq:multicore-parameter-accuracy}
 \max_i\bigl(|L_i-L_i^*|+p|s_i-s_i^*|\bigr)\leq Cpd_n.
\end{equation}
This Jacobian includes the dependence of $A_i$ and $B_i$ on $L_i$
in~\eqref{eq:Ai}--\eqref{eq:Bi}.

Split each source of the given solution over the disjoint balls and their
complement. On $\Omega$ compare each source restricted to its ball with
the corresponding radial source. For a rescaled source
difference $F_i$, set $\Omega_i=(\Omega-\xi_i)/\delta_i$.
The logarithmic Green bound gives
\[
 \sup_{x\in\Omega}\left|
   \int_{\Omega_i}G(x,\xi_i+\delta_i y)F_i(y)\,dy\right|
 \leq C\bigl((1+L_i)\|F_i\|_1+\|F_i\|_\infty\bigr).
\]
Indeed split $|y-(x-\xi_i)/\delta_i|<1$ and use the integrability
of the logarithmic singularity. Apply this to
\eqref{eq:multicore-source-error}, multiply by $A_i/q$ or $B_i/p$,
and sum over the fixed number of cores. The exterior source is
superexponentially small. Consequently
\[
 \left\|(u,v)-\sum_i(P\widehat u_i,P\widehat v_i)\right\|_\infty
       \leq Cd_n
\]
at the parameters $(L_i,s_i)$. In the bounded matching range,
the estimates for the radial profiles and their projections give
\[
 \|\partial_{L_i}(P\widehat u_i,P\widehat v_i)\|_\infty\leq C/p,
 \qquad
 \|\partial_{s_i}(P\widehat u_i,P\widehat v_i)\|_\infty\leq C.
\]
Here bounded radial fluxes control the scale derivative, while
the logarithmic parameter norm and $\log(1+|y|)=O(p)$ on the
rescaled physical domain control the shape derivative.
Writing $\x_n=(\xi_{1,n},\ldots,\xi_{k,n})$ and using
\eqref{eq:multicore-parameter-accuracy}, we obtain
\begin{equation}\label{eq:multicore-global-neighborhood}
 \|(u_n,v_n)-\mathcal Z_{\x_n}\|_\infty
       \leq Cd_n\leq Ce^{-c p_n}=o(p_n^{-2}).
\end{equation}
Since $\x_n\to\x^*$, Theorem~\ref{thm:tube-uniqueness}
gives a unique ordered configuration $\widehat{\x}_n$ near $\x^*$ for
which the projected solution equals $(u_n,v_n)$. By~\eqref{eq:modulation-bound}
its distance from $\x_n$ tends to zero. Thus
\begin{equation}\label{eq:multicore-branch-equality}
 (u_n,v_n)=z_{\widehat{\x}_n},\qquad
 \mathcal F_{p_n,\kappa_n}(\widehat{\x}_n)=0,\qquad
 \widehat{\x}_n\to\x^* .
\end{equation}
If the energy measures converge to the limit in
\eqref{eq:bounded-energy-quantization} along the original sequence,
every subsequence has a further subsequence with the same limiting
points. Fixing their order therefore gives~\eqref{eq:multicore-branch-equality}
for all sufficiently large $n$.
Uniqueness of the reduced zero near a nondegenerate critical point
follows from Corollary~\ref{cor:unique-reduced-zero}.
\end{proof}

\begin{corollary}\label{cor:robin-energy-gap}
Under the hypotheses of Theorem~\ref{thm:multicore-identification}, along
a subsequence concentrating at $\x^*=(\xi_1^*,\ldots,\xi_k^*)$, one has
\begin{equation}\label{eq:robin-energy-gap-identity}
 P_n^2\bigl(E_n-kE_{\min,n}\bigr)
 \longrightarrow 64\pi^2e\bigl(\Phi_k(\x^*)-k\min_\Omega R\bigr).
\end{equation}
In particular for $P_n E_n\to8\pi e$, one has $E_n-E_{\min,n}=o(P_n^{-2})$
precisely when every concentration point of the sequence is a global Robin
minimum. No nondegeneracy of the limiting configurations is required.

Suppose, for a fixed positive integer $k$ and a real number $\ell$, that
\[
 P_n^2(E_n-kE_{\min,n})\longrightarrow
 64\pi^2e\,(\ell-k\min_\Omega R).
\]
If $\ell$ is the critical value of exactly one unordered $k$-point
configuration and that configuration is nondegenerate, the original
sequence eventually equals its branch at the same exponents.
\end{corollary}
\begin{proof}
Write $p=p_n$, $q=q_n$, and let $L_i^*,s_i^*$ be the matched parameters
at the centers $\x_n=(\xi_{i,n})$. By \eqref{eq:multicore-energy-integral}
and \eqref{eq:multicore-parameter-accuracy},
\[
 pE_n=\sum_{i=1}^k A(L_i^*)B(L_i^*)J(s_i^*)+O(e^{-cp}).
\]
Here $A,B$ are the amplitudes in \eqref{eq:Ai}--\eqref{eq:Bi}. Outside
the balls, both components are $O(p^{-1})$, so the exterior energy is
absorbed in the remainder.

Choose a least-energy solution at the same exponents. After passing to a subsequence, its
center $\zeta_n$ tends to a global Robin minimum by
Proposition~\ref{prop:least-energy-robin-minimum}. Denote its matched
parameters by $L_g,s_g$. Applying \eqref{eq:matching-solution} to both
solutions gives
\[
 L_i^*-L_g=2\pi\bigl(\varphi_i(\x_n)-R(\zeta_n)\bigr)+O(p^{-1}),
 \qquad s_i^*-s_g=O(p^{-2}).
\]
The difference of the shape parameters has order $p^{-2}$ because $T_\kappa$
in \eqref{eq:matching-leading} is common to all the peaks. Since
$\partial_L\log(AB)=2(p+q+2)/(pq-1)$, division by the corresponding
single-peak energy gives
\[
 \frac{E_n}{E_{\min,n}}= k+
 4\pi\frac{p+q+2}{pq-1}\bigl(\Phi_k(\x_n)-kR(\zeta_n)\bigr)+O(p^{-2}).
\]
Use $P_n(p+q+2)/(pq-1)\to2$ and $P_nE_{\min,n}\to8\pi e$ to obtain
\eqref{eq:robin-energy-gap-identity}. The limit is independent of the
choice of further subsequence. In the single-peak case apply the same argument
to every subsequence to get the equivalence.
For the last assertion the finite scaled gap first gives $P_nE_n\to8\pi e k$.
By \eqref{eq:robin-energy-gap-identity} every limiting configuration has
value $\ell$. Theorem~\ref{thm:multicore-identification} now applies to
each subsequence at the unique configuration.
\end{proof}

\begin{proof}[Classification of least-energy solutions in Corollary~\ref{thm:groundstate-branches-main}]
The set of global minima of $R$ is compactly contained in $\Omega$,
since $R$ tends to $+\infty$ at the boundary. Its points are isolated
by nondegeneracy, so this set is finite. Construct the single-peak
branch at each of these points on the same compact ratio interval.
The branches are distinct for large $p$, since their concentration
points are distinct.

If some least-energy solution failed to belong to this finite set
at arbitrarily large $p$, choose a sequence of such solutions and
extract a convergent-ratio subsequence. By
Theorem~\ref{thm:general-energy-main}, a further subsequence
concentrates at one of the global minima, say $\xi_j^{\min}$, and has normalized energy
tending to $8\pi e$. Theorem~\ref{thm:multicore-identification}
then identifies it with $z_{p,\kappa}^{\,j}$, a contradiction.
Since the least energy is attained at every pair of exponents,
it equals the minimum of the energies of these branches. This proves
\eqref{eq:groundstate-finite-selection} uniformly for $\kappa\in I$.

Nondegeneracy follows from Theorem~\ref{thm:main-properties}.
For $\ell=1$ the set in~\eqref{eq:groundstate-finite-selection} has one
member. The index assertion follows from Theorem~\ref{thm:relative-index-main}\textup{(i)}.
\end{proof}

For the scalar problem on a planar annulus, Gladiali~\cite{GladialiAnnulus}
obtained nonradial positive solutions by bifurcation. On an annulus we
use rotations to classify the single-peak solutions and to construct
solutions with peaks at the vertices of a regular polygon.

\begin{corollary}\label{cor:annulus-orbit}
Let $\Omega=\{x:r_-<|x|<r_+\}$ with $0<r_-<r_+$, and fix
$0<\eta<1$. For all sufficiently large $p$, uniformly for
$\kappa=q/p\in I$, the positive solutions with
$E(u,v)\le(2-\eta)E_{\min}(p,q)$ form a single orbit under rotations.
They all have least energy. At each such solution the linearized problem has a one-dimensional kernel,
spanned by the derivative under rotation. For each $k\ge2$ and all
sufficiently large $p$, the annulus also has a positive $k$-peak solution
with centers at the vertices of a regular polygon (antipodal centers for
$k=2$). Its energy $E_k$ satisfies
\[
 E_k<kE_{\min}(p,q),\qquad E_k/E_{\min}(p,q)\longrightarrow k
\]
uniformly for $\kappa\in I$. In particular, $E<2E_{\min}$ alone
allows two peaks.
\end{corollary}
\begin{proof}
Write $R(x)=R_0(|x|)$. The function $R_0$ has a unique critical radius
$r_*$, with $R_0''(r_*)>0$. See Chen--Lin~\cite[Lemma~3.3]{ChenLinAnnulus}
in dimension two and Grossi--Vujadinovi\'c~\cite[Theorem~1.3]{GVannulus}.
For $k=1$ carry out the projection on a closed annular neighborhood
of $|x|=r_*$ in $\Omega$. The Green function is invariant under
simultaneous orthogonal transformations, the radial data and cutoffs
are invariant, and the two translation weights transform as a vector.
Uniqueness of the matched parameters and of the projected correction
therefore gives $z_{g\xi}(gx)=z_{\xi}(x)$ for every orthogonal map $g$.
The stress integral gives $\mathcal F_{p,\kappa}(g\xi)=g\mathcal F_{p,\kappa}(\xi)$.
Reflection in the line through $\xi$ makes this vector radial.
With $e_1=(1,0)$, write $\mathcal F_{p,\kappa}(r e_1)=f_{p,\kappa}(r)e_1$.
By~\eqref{eq:reduced-C1}, $f_{p,\kappa}\to R_0'$ in $C^1$ uniformly
on this interval. After shrinking the interval, $f_{p,\kappa}$ has a
unique simple zero for large $p$. Its rotations give one circle of
reduced zeros. The derivative of the reduced map there has just the
tangential kernel, so Theorem~\ref{thm:constructed-nondegenerate}
and equivariance give the stated kernel of the linearized problem.

If solutions under the stated bound lay outside this orbit for
arbitrarily large $p$, Theorem~\ref{thm:multicore-identification}
would give a subsequence with $1\le k\le 2-\eta$, hence $k=1$.
The limiting Robin critical point lies on $|x|=r_*$. The centers must
then lie on the circle of zeros just found, a contradiction.
A least-energy solution exists for each pair of exponents, and the
energy is invariant under rotations.

For $k\ge2$, let $e_j$ be the unit vectors at angles $2\pi(j-1)/k$,
and put $\x(r)=(r e_j)_{j=1}^k$ and $h(r)=\Phi_k(\x(r))/k$.
Then $h=R_0-\sum_{j\ne1}G(r e_1,r e_j)$ tends to $+\infty$ at both
boundary radii and $h(r_*)<\min R$. Choose a component of a sublevel
set $\{h<\min R-c_0\}$ containing a minimizer, with $c_0>0$ small.
The mean value theorem gives two radii in this component at which $h'$
is negative and positive, respectively. Rotations, reflection about the
first radial line and relabeling give
$\mathcal F_{p,\kappa}(\x(r))_j=g_{p,\kappa}(r)e_j$.
The same symmetries give $\nabla_{\xi_j}\Phi_k(\x(r))=h'(r)e_j$ by the
chain rule. By~\eqref{eq:reduced-C1}, $g_{p,\kappa}$ changes sign
between the chosen radii. Its zero $r_p$ gives the required solution,
with $h(r_p)\le\min R-c_0$.

At these zeros of the reduced equations the centers stay separated. Integrating on the
balls around the centers as in~\eqref{eq:energy-limits-local} of
Subsection~\ref{sec:asymptotics} gives normalized energy
$8\pi e+o(1)$ per peak, and $u,v=O(p^{-1})$ on the complement. Thus
$PE_k\to8\pi e k$ and $E_k/E_{\min}\to k$. Every limiting configuration
satisfies $\Phi_k\le k(\min R-c_0)$. The limit
in~\eqref{eq:robin-energy-gap-identity} is therefore strictly negative
along every convergent subsequence, which gives $E_k<kE_{\min}$
for all large $p$, uniformly for $\kappa\in I$.
\end{proof}

\begin{lemma}\label{lem:finite-superlevel-energy}
Let $(u_n,v_n)$ be positive solutions of~\eqref{eq:LE} with
$p_n,q_n\to\infty$ and both component maxima uniformly bounded.
Suppose there is a finite set $S\Subset\Omega$ and a choice of one
component, $w_n=u_n$ or $w_n=v_n$, for which
\begin{equation}\label{eq:finite-superlevel-condition}
 \limsup_n\sup_{K\cap\Omega} w_n<1
 \quad(K\Subset\overline\Omega\setminus S,\ K\cap\Omega\ne\varnothing).
\end{equation}
Then $\sup_n P_nE_n<\infty$.
\end{lemma}
\begin{proof}
Take $w_n=v_n$, exchanging components if necessary. Write
$\alpha_n=\int v_n^{p_n}$ and $\beta_n=\int u_n^{q_n}$. Outside any
fixed neighborhood of $S$, the first source is exponentially small in
$p_n$. For each $a\in S$, the Green formula at $a$ and the bound on
$u_n(a)$ give $\int_{B_r(a)}v_n^{p_n}\le C/\log(1/r)$ for small $r$.
It follows that $\alpha_n\to0$. Splitting the Green integral at a
fixed distance from $S$ gives $u_n\to0$ locally uniformly off $S$,
up to the boundary. Thus the second source is exponentially small
there as well. Also $E_n\le\|v_n\|_\infty\alpha_n\to0$.

The lower bound $E_n\ge c/P_n$ and H\"older's inequality give
$\alpha_n+\beta_n\le CE_n$. Passing to a subsequence, write
\[
 E_n^{-1}v_n^{p_n}\dd x\rightharpoonup\sum_{a\in S}h_a\delta_a,
 \qquad E_n^{-1}u_n^{q_n}\dd x\rightharpoonup\sum_{a\in S}j_a\delta_a .
\]
Off $S$, $u_n/E_n$ and $v_n/E_n$ converge locally in $C^1$ to the
corresponding Green sums. This follows from the uniform exterior
source bounds and the Green representation. Both energy measures
divided by $E_n$ are supported on $S$ in the limit. They have the
same atom weights, since the difference of their integrals on a small
ball about $a$ is a boundary integral of
$(v_n\partial_\nu u_n-u_n\partial_\nu v_n)/E_n=O(E_n)$ for fixed $r$.
At least one weight is positive. At that point $h_a,j_a>0$ because
the component maxima are bounded. If $P_nE_n\to\infty$ on a
subsequence, divide the dilation Pohozaev identity on $B_r(a)$ by
$E_n^2$. Its volume term is $O(1/(P_nE_n))$ and the boundary
potential tends to zero. On first taking $n\to\infty$ and then
$r\downarrow0$, the boundary derivative term tends to
$h_a j_a/(2\pi)$ by the Green expansion, as in
Proposition~\ref{prop:all-path-source-robin}. This contradiction proves the bound.
\end{proof}

For comparable exponents, bounded normalized energy is equivalent to the
following condition. Every subsequence has a further subsequence on which
\eqref{eq:finite-superlevel-condition} holds for some finite set
$S\Subset\Omega$ and one component. Indeed, the component maxima are
bounded by~\cite[Theorem~1.1]{KS}, so the preceding lemma applies.
The converse follows from~\eqref{eq:multicore-entry-exterior}.

\begin{proof}[Proof of Corollary~\ref{cor:branch-separation}]
Suppose \eqref{eq:one-component-isolation} holds along a sequence of
distinct solutions. Pass to a subsequence on which the same component
realizes the minimum and the exponent ratio converges. The corresponding
constructed component is $O(1/p_n)$ off its limiting configuration $S$.
Thus the given component satisfies \eqref{eq:finite-superlevel-condition},
and both maxima are bounded by~\cite[Theorem~1.1]{KS}.
Lemma~\ref{lem:finite-superlevel-energy} gives the energy bound in
Theorem~\ref{thm:multicore-identification}. Every concentration point
belongs to $S$ by the exterior subunit bound. Conversely, near each
$a\in S$ the constructed component has limiting maximum $A_\kappa>1$
or $B_\kappa>1$. The given component there has a positive lower bound
because $d<1$. Estimate~\eqref{eq:multicore-entry-exterior} then forces
$a$ to be a concentration point. The two limiting configurations thus
agree up to ordering. Nondegeneracy and Theorem~\ref{thm:multicore-identification}
identify the solutions at the same exponents, a contradiction.

For \eqref{eq:branch-peak-separation}, pass to any subsequence on which
the ratio and the alternative solution's configuration converge. Its
configuration differs from $S$, since the branch at $S$ is unique.
At a point belonging to just one configuration, the two components of
that solution attain heights tending to $A_\kappa,B_\kappa$ at their
respective local maxima, while those of the other solution tend
uniformly to zero nearby. These give the lower bounds in
\eqref{eq:branch-peak-separation}. Positivity and convergence of both
solutions' global maxima to the same heights give the upper bounds.
\end{proof}

\subsection{Peak locations, heights and energies}
\label{sec:asymptotics}

At a zero of the reduced equations, the matched approximation
\eqref{eq:local-matched} and the correction estimate
\eqref{eq:nonlinear-correction-est} give, for $|y|\le\rho_0/\delta_i$,
\begin{equation}\label{eq:inner-error-detailed}
\begin{aligned}
q(u(\xi_i+\delta_i y)/A_i-1)
&=U_{p,\kappa,s_i}(y)+O(\delta_i|y|+\eps^{m-2}+p\eps^\eta),\\
p(v(\xi_i+\delta_i y)/B_i-1)
&=V_{p,\kappa,s_i}(y)+O(\delta_i|y|+\eps^{m-2}+p\eps^\eta).
\end{aligned}
\end{equation}
On each fixed inner ball the local equations give the corresponding
$C^2$ bounds (see~\eqref{eq:outer-correction} and
Lemma~\ref{lem:correction-spatial}). Since
$s_i=s_\kappa+O(p^{-1})$, Proposition~\ref{prop:finite-expansion}
gives~\eqref{eq:inner-main}.

For $|y|\leq\rho_0/\delta_i$, the geometric term in~\eqref{eq:inner-error-detailed}
is bounded and $p\eps^\eta\to0$. Proposition~\ref{prop:finite-expansion}
therefore bounds the rescaled sources by $C(1+|y|)^{-m}$, uniformly on $I$.
Since $m>2$, their tails tend to zero even after multiplication by
$1+\log(1+|y|)$. On a fixed small circle, \eqref{eq:outer-projected-limit}
gives~\eqref{eq:outer-background}. The upper bounds on the rescaled functions
follow from radial monotonicity and~\eqref{eq:inner-error-detailed}.
Thus Assumption~\ref{def:simple-bubble} holds along each subsequence
on which $\kappa\to\kappa_0$.

By the normalization~\eqref{eq:exact-prefactors-intro} and $q=\kappa p$,
\begin{equation}\label{eq:energy-prefactors}
p\delta_i^2B_i^p=\frac{A_i}{\kappa},\quad
p\delta_i^2A_i^q=B_i,\quad
p\delta_i^2B_i^{p+1}=\frac{A_iB_i}{\kappa},\quad
p\delta_i^2A_i^{q+1}=A_iB_i.
\end{equation}
Changing variables, using the integrable tails and then~\eqref{eq:ab-intro} gives, for each peak and along $\kappa\to\kappa_0$,
\begin{align}
p\int_{B_{\rho_0}(\xi_i)}v^p&\longrightarrow 2\pi b_{\kappa_0}A_{\kappa_0},&
p\int_{B_{\rho_0}(\xi_i)}u^q&\longrightarrow 2\pi b_{\kappa_0}B_{\kappa_0},\label{eq:source-limits}\\
p\int_{B_{\rho_0}(\xi_i)}v^{p+1}&\longrightarrow2\pi e b_{\kappa_0},&
p\int_{B_{\rho_0}(\xi_i)}u^{q+1}&\longrightarrow2\pi e b_{\kappa_0}.\label{eq:energy-limits-local}
\end{align}
The extra factors $v/B_i$ and $u/A_i$ in the energy integrals are
uniformly bounded and tend to one on compact sets in the inner variables.
Outside the fixed balls, $u,v=O(p^{-1})$. This gives the energy measures
in~\eqref{eq:energy-main} and the source measures with the masses
in~\eqref{eq:source-limits}. The projection formula gives the Green
limits away from the peaks. Testing the equations against $v$ and $u$
gives the equalities in~\eqref{eq:energy-total}.

In terms of the symmetric exponent $P_{p,q}$, this gives
\begin{equation}\label{eq:symmetric-energy}
\frac{2pq}{p+q}\int_\Om\nabla u\cdot\nabla v\longrightarrow8\pi e k.
\end{equation}
Here $P_{p,p}=p$. The limit is independent of $\kappa_0$ and all the
estimates are uniform for $\kappa\in I$, so~\eqref{eq:symmetric-energy}
holds along every sequence satisfying~\eqref{eq:ratio-range},
even when $\kappa$ has no limit. We also obtain
\begin{equation}\label{eq:self-energies}
p\int_\Om|\nabla u|^2\longrightarrow2\pi b_{\kappa_0}A_{\kappa_0}^2 k,\qquad
p\int_\Om|\nabla v|^2\longrightarrow2\pi b_{\kappa_0}B_{\kappa_0}^2 k
\end{equation}
along $\kappa\to\kappa_0$, by testing against the same component and using~\eqref{eq:source-limits}.

\begin{proposition}\label{prop:individual-peaks}
Let $(u,v)=z_{\x}$ at any zero of $\mathcal F_{p,\kappa}$ in a fixed
compact configuration neighborhood.
After decreasing $\rho_0$ if necessary, each of $u$ and $v$ has exactly
one critical point in $B_{\rho_0}(\xi_i)$ for every large $p$.
These points, denoted by $x_i^u,x_i^v$, are nondegenerate local maxima
and satisfy, uniformly for $\kappa\in I$,
\begin{equation}\label{eq:peak-point-rate}
 |x_i^u-\xi_i|+|x_i^v-\xi_i|\leq Cp\delta_i\eps^\eta.
\end{equation}
At these maximum points the Hessians satisfy
\begin{equation}\label{eq:peak-Hessians}
 \frac{q\delta_i^2}{A_i}D^2u(x_i^u)
       =-\tfrac12\mathrm{Id}+o(1),\qquad
 \frac{p\delta_i^2}{B_i}D^2v(x_i^v)
       =-\tfrac12 e^{s_\kappa}\mathrm{Id}+o(1).
\end{equation}

\end{proposition}
\begin{proof}
The entire radial Hessians at zero are respectively
$-\frac12\mathrm{Id}$ and $-\frac12e^{s_\kappa}\mathrm{Id}$, uniformly
negative on the compact ratio interval. On a sufficiently small fixed
inner ball the rescaled solutions are strictly concave by
Proposition~\ref{prop:finite-expansion}, the matched local formula and
Lemma~\ref{lem:correction-spatial}. Their gradients point inward on its
boundary for large $p$. Each component therefore has a unique critical
point there, with negative definite Hessian. On any fixed inner annulus
outside this ball, uniform convergence of the gradients and strict radial
decrease of $U_{s_\kappa},V_{s_\kappa}$ exclude further critical points.

For a large fixed $R$, the radial fluxes of the finite-exponent profiles
have uniform positive lower bounds for $r/\delta_i\geq R$. Hence
\[
 \partial_r\widehat u_i\leq-\frac{c}{pr},\qquad
 \partial_r\widehat v_i\leq-\frac{c}{pr},
 \qquad R\delta_i\leq r\leq\rho_0.
\]
By~\eqref{eq:E-lipschitz} the geometric terms contribute at most $C/p$
to the radial derivative. The corresponding bounds for the harmonic
remainder and the correction are $C\eps^{m-2}/p$ and $C\eps^\eta/r$,
respectively, by Lemma~\ref{lem:projection} and
\eqref{eq:annular-correction-gradient}. First choose $\rho_0$ so that
$C\rho_0<c/4$, and then choose $p$ so that $Cp\eps^\eta<c/4$.
The radial derivative of each full solution is then strictly negative
throughout these annuli.

At the origin of inner coordinates the exact radial gradient is zero.
The normalized gradient perturbation is bounded by
$C(\delta_i+\eps^{m-2}+p\eps^\eta)\leq Cp\eps^\eta$.
The uniformly invertible negative Hessian on the small inner ball
bounds the displacement of its critical point by this same quantity.
Returning to physical variables proves~\eqref{eq:peak-point-rate}.
The Hessian limits follow from inner $C^2$ convergence.
\end{proof}

Write
\begin{equation}\label{eq:local-maxima}
 M_i^u=\max_{B_{\rho_0}(\xi_i)}u,\qquad
 M_i^v=\max_{B_{\rho_0}(\xi_i)}v.
\end{equation}
The local approximation and~\eqref{eq:peak-point-rate} give
\begin{equation}\label{eq:max-vs-amplitude}
 M_i^u=A_i(1+s_i/q)+O(\eps^\eta),\qquad
 M_i^v=B_i+O(\eps^\eta).
\end{equation}
For instance, the error in the normalized maximum value is at most
$C(p\eps^\eta+\delta_i+\eps^{m-2})$ on a fixed inner ball. Dividing
by $q$ or $p$ gives the displayed physical error.

With $\Lambda_\kappa,T_\kappa$ as in~\eqref{eq:Jkappa}--\eqref{eq:Lambda-T-system},
write
\begin{equation}\label{eq:ell-star}
\ell_i^*=2\pi\varphi_i(\x)+\Lambda_\kappa.
\end{equation}

\begin{theorem}\label{thm:fine}
Let $\x$ be a zero of $\mathcal F_{p,\kappa}$ in a fixed compact
configuration neighborhood $\K\Subset\Cc$. For $(u,v)=z_{\x}$, the
matched scale at the $i$th peak satisfies
\begin{equation}\label{eq:scale-fine}
\log\frac1{\delta_i}
=\frac{pq}{2(p+q)}+2\pi\varphi_i(\x)+\Lambda_\kappa+O(p^{-1}),
\end{equation}
and the local maximum values satisfy
\begin{align}
M_i^u&=A_\kappa\left[1+
\frac{-\log p+2\lambda_\kappa+2\ell_i^*+s_\kappa}{\kappa p}
+O\left(\frac{(\log p)^2}{p^2}\right)\right],\label{eq:peak-u-fine}\\
M_i^v&=B_\kappa\left[1+
\frac{-\log p-\log\kappa+2\lambda_\kappa/\kappa+2\ell_i^*}{p}
+O\left(\frac{(\log p)^2}{p^2}\right)\right].\label{eq:peak-v-fine}
\end{align}
The initial value of the radial profile at this peak satisfies
\begin{equation}\label{eq:shape-fine}
s_i=s_\kappa+\frac{T_\kappa}{p}+O(p^{-2}).
\end{equation}
The remainders as $p\to\infty$ are uniform over $\kappa\in I$ and all
such zeros in $\K$.
\end{theorem}
\begin{proof}
Formula~\eqref{eq:scale-fine} is Proposition~\ref{prop:matching} together with $p\lambda_\kappa=pq/[2(p+q)]$, and~\eqref{eq:shape-fine} follows from the definition of $s_i$. Expanding the exact amplitude formulas gives
\begin{align}
\log A_i&=\frac1{1+\kappa}
+\frac{-\log p+2\lambda_\kappa+2\ell_i}{\kappa p}
+O(\log p/p^2),\label{eq:logA-expanded}\\
\log B_i&=\frac\kappa{1+\kappa}
+\frac{-\log p-\log\kappa+2\lambda_\kappa/\kappa+2\ell_i}{p}
+O(\log p/p^2).\label{eq:logB-expanded}
\end{align}
Exponentiating gives an error of order $(\log p)^2/p^2$.
By~\eqref{eq:matching-solution}, replacing $\ell_i$ by $\ell_i^*$ in
the first-order terms costs $O(p^{-2})$.
Formula~\eqref{eq:max-vs-amplitude} then gives the two peak heights,
with the additional term $s_i/q=s_\kappa/(\kappa p)+O(p^{-2})$
in the first component.
\end{proof}

\begin{proof}[Proof of Theorems~\ref{thm:construction} and~\ref{thm:main-properties}]
Subsection~\ref{sec:locations} gives the positive solutions and the
convergence of their centers, including the nonzero-degree case of
Corollary~\ref{cor:centers-degree}. Proposition~\ref{prop:matching} gives
the matched parameters. The inner and outer limits and the energy measures
follow from the estimates at the start of Subsection~\ref{sec:asymptotics}.
Proposition~\ref{prop:individual-peaks} locates the component peak points,
and Theorem~\ref{thm:fine} gives their heights.

For Theorem~\ref{thm:main-properties}, Corollary~\ref{cor:unique-reduced-zero}
and Theorem~\ref{thm:constructed-nondegenerate} give nondegeneracy.
Theorem~\ref{thm:tube-uniqueness} gives local uniqueness.
Corollary~\ref{cor:center-first-correction} and
Remark~\ref{rem:peak-location-first-correction} give the displacement
estimates for the centers and the component peak points.
\end{proof}

\begin{remark}\label{rem:scale-normalization}
The scale in~\eqref{eq:scale-fine} is defined by
\eqref{eq:exact-prefactors-intro} with $V_i(0)=0$. If instead
$\mu_i=(p(M_i^v)^{p-1})^{-1/2}$, then
\begin{equation}\label{eq:scale-comparison}
\frac{\delta_i^2}{\mu_i^2}
=\frac{pA_i}{qB_i}\left(\frac{M_i^v}{B_i}\right)^{p-1}
\longrightarrow\frac{A_{\kappa_0}}{\kappa_0B_{\kappa_0}}
\end{equation}
along $\kappa\to\kappa_0$. At $\kappa_0=1$ the two scales have ratio
one. For other ratios, the factor in~\eqref{eq:scale-comparison}
enters the constant term in the logarithm of the scale.
\end{remark}

\subsection{Dependence on the exponent ratio}\label{sec:regimes}
\label{app:component-comparison}

\begin{lemma}\label{lem:component-comparison}
Suppose $(u,v)$ is a positive solution of~\eqref{eq:LE},
$\|u\|_\infty+\|v\|_\infty\leq M$, and $q/p$ lies in a fixed compact subset of $(0,\infty)$. Then
\begin{equation}\label{eq:component-comparison}
\|u-v\|_\infty\leq C_M\left|\frac qp-1\right|,
\end{equation}
where the constant can also depend on that compact ratio interval. In particular, bounded exponent difference gives $\|u-v\|_\infty=O(p^{-1})$.
\end{lemma}
\begin{proof}
Assume first $q\geq p$, and set $\alpha=p/q\leq1$. At an interior positive maximum of $u-v$, the equation gives $v^p-u^q\geq0$, so $u\leq v^\alpha$ and
$u-v\leq v^\alpha-v$. At an interior positive maximum of $v-u$, one has $u^q-v^p\geq0$, so $u\geq v^\alpha$ and $v-u\leq v-v^\alpha$. Boundary maxima contribute zero. Consequently,
\[
\|u-v\|_\infty\leq\sup_{0\leq t\leq M}|t^\alpha-t|.
\]
The derivative with respect to the exponent is $t^\gamma\log t$, which is uniformly bounded for $0\leq t\leq M$ and $\gamma$ in a compact positive interval. The mean value theorem gives $C_M|1-\alpha|\leq C_M|q/p-1|$. If $q<p$, exchange the equations and components. The same conclusion follows, with the compact ratio bound absorbing the reciprocal factor.
\end{proof}

For $\kappa\in I$ and large $p$, the bound on the two maxima in
Lemma~\ref{lem:component-comparison} follows from~\cite[Theorem~1.1]{KS}.
When $q-p$ stays bounded, the matched peak heights give the
first-order difference in~\eqref{eq:common-height-limit}.

\begin{corollary}\label{cor:bounded-gap}
Let $q=p+\theta_p$ with $|\theta_p|\leq\Theta$. Then the preceding construction gives
\begin{equation}\label{eq:bounded-gap-scale}
\delta_i=e^{-p/4}\exp\left[-2\pi\varphi_i(\x)-\frac32\log2-\frac34
-\frac{\theta_p}{8}+O(p^{-1})\right],
\end{equation}
and
\begin{align}
M_i^u&=\sqrt e\left[1+\frac{-\log p+4\pi\varphi_i(\x)+3\log2+2-\theta_p/4}{p}
+O\left(\frac{(\log p)^2}{p^2}\right)\right],\label{eq:bounded-gap-u}\\
M_i^v&=\sqrt e\left[1+\frac{-\log p+4\pi\varphi_i(\x)+3\log2+2+\theta_p/4}{p}
+O\left(\frac{(\log p)^2}{p^2}\right)\right].\label{eq:bounded-gap-v}
\end{align}
All errors are uniform for bounded signed $\theta_p$.
\end{corollary}
\begin{proof}
Here $\kappa=1+\theta_p/p$. The smooth dependence of the radial coefficients,~\eqref{eq:Lambda-scalar}, and~\eqref{eq:mass-derivative-symmetric} give
$s_\kappa=O(p^{-1})$, $\Lambda_\kappa=\Lambda_1+O(p^{-1})$, and
$p\lambda_\kappa=p/4+\theta_p/8+O(p^{-1})$.
Also
$A_\kappa=\sqrt e(1-\theta_p/(4p)+O(p^{-2}))$ and
$B_\kappa=\sqrt e(1+\theta_p/(4p)+O(p^{-2}))$.
Substitution in Theorem~\ref{thm:fine} gives the formulas.
\end{proof}

With the same Green-function and scale conventions, these constants agree
with~\cite{CLZ2}; the remainders follow from our finite-exponent estimates and matching equations.

If $\theta_p\to\theta$, normalizing both components by $B_i$ gives
\begin{equation}\label{eq:common-height-limit}
p\left(\frac{u(\xi_i+\delta_i y)}{B_i}-1\right)\longrightarrow W(y)-\frac\theta2,
\qquad
p\left(\frac{v(\xi_i+\delta_i y)}{B_i}-1\right)\longrightarrow W(y).
\end{equation}
The limiting equations in this normalization are
\[
-\Delta\widetilde U=e^{\widetilde V},\qquad
-\Delta\widetilde V=e^{\theta/2}e^{\widetilde U}.
\]
Adding $\theta/2$ to the first component recovers $(W,W)$ and the normalized cross system.

Theorem~\ref{thm:construction} also applies when
\begin{equation}\label{eq:intermediate-gap}
|\theta_p|=|q-p|\longrightarrow\infty,\qquad \theta_p=o(p).
\end{equation}
Since $\kappa\to1$, the two separately normalized profiles tend to $(W,W)$.
The difference of the peak heights satisfies
\begin{equation}\label{eq:unbounded-first-difference}
\frac{p(M_i^v-M_i^u)}{\theta_p}\longrightarrow\frac{\sqrt e}{2}.
\end{equation}
To check this, expand $B_\kappa-A_\kappa=(\sqrt e/2)(\kappa-1)+O((\kappa-1)^2)$. The difference of the two order-$p^{-1}$ terms in~\eqref{eq:peak-u-fine}--\eqref{eq:peak-v-fine} is $O(|\kappa-1|\log p/p)$, since it vanishes at $\kappa=1$ and all coefficient functions are smooth on a fixed compact interval. The remaining error contributes $O((\log p)^2/(p|\theta_p|))$ after multiplication by $p/\theta_p$, and tends to zero.

In this range we use the scale
\begin{equation}\label{eq:exact-reference-scale}
\eps=\exp\left[-\frac{pq}{2(p+q)}\right].
\end{equation}
Replacing its exponent by $-p/4-\theta_p/8$ gives an error of order
$O(\theta_p^2/p)$ in the logarithm. The exact exponent applies also when
$\theta_p$ is not $o(\sqrt p)$.

For $q/p\to\kappa_0\ne1$, the limiting masses and peak heights
are given by~\eqref{eq:ab-intro}--\eqref{eq:constants-intro}.
The two profiles differ. As the ratio tends to an endpoint, the smaller
logarithmic slope tends to two. The limiting radial profiles are studied
in Appendix~\ref{sec:endpoint-profiles} and the disk solutions in
Appendix~\ref{sec:disk-all-paths}.

At $p=q$, the components coincide by the difference test used
in the introduction. If $p\ne q$ and $u=v$, the equations would force
$u\equiv1$, contrary to the boundary condition. Thus the finite-exponent
components differ even when their separately normalized limits agree.

On the unit disk, for $k=1$,
\[
R(\xi)=-\frac1{2\pi}\log(1-|\xi|^2),\qquad
D^2R(0)=\frac1\pi\mathrm{Id}.
\]
Thus the origin satisfies~\eqref{eq:nondegenerate-configuration} for
$k=1$, and Theorem~\ref{thm:construction} applies on every compact
interval of positive ratios.

\subsection{The reduced and relative Morse indices}
\label{sec:relative-morse}

At a positive solution,
the second variation of
\[
 \int_\Om\nabla u\cdot\nabla v
       -\frac1{q+1}\int_\Om u^{q+1}
       -\frac1{p+1}\int_\Om v^{p+1}
\]
is the quadratic form on $H_0^1(\Om)^2$
\begin{equation}\label{eq:relative-quadratic-form}
 \mathfrak h(f,g)=2\int_\Om\nabla f\cdot\nabla g
       -\int_\Om qu^{q-1}f^2-\int_\Om pv^{p-1}g^2.
\end{equation}
Let $X_n$ be the span of the first $n$ Dirichlet eigenfunctions of
$-\Delta$, counting multiplicities. Subtracting the $n$ negative
directions of the free form on $X_n\times X_n$ gives the relative index
\begin{equation}\label{eq:relative-index-convention}
 m_{\rm rel}(u,v)=\lim_{n\to\infty}
       \left[n_-(\mathfrak h|_{X_n\times X_n})-n\right].
\end{equation}
Here $n_-$ counts strictly negative eigenvalues, with multiplicities.
For a quadratic form, the same notation denotes the maximal dimension
of a subspace on which the form is negative definite.
At a nondegenerate solution the difference in brackets is constant for
all sufficiently large $n$. The free form has relative index zero.

Fix a positive solution $(u,v)$ at finite exponents $p,q$. Set
\[
 c=\tfrac12(pv^{p-1}+qu^{q-1}),\qquad
 d=\tfrac12(qu^{q-1}-pv^{p-1}),\qquad C=-\Delta+c
\]
with zero Dirichlet boundary data for $C$.

\begin{lemma}
\label{lem:dirichlet-schur-reduction}
For $f,g\in H_0^1(\Om)$, set $s=(f+g)/\sqrt2$, $t=(f-g)/\sqrt2$
and $z=C^{-1}(ds)$. The Hessian~\eqref{eq:relative-quadratic-form}
has the decomposition
\begin{equation}\label{eq:relative-square-completion}
 \mathfrak h(f,g)=\mathcal Q(s)
       -\int_\Om\left(|\nabla(t+z)|^2+c(t+z)^2\right),
 \qquad
 \mathcal Q(s)=\int_\Om(|\nabla s|^2-cs^2)+\int_\Om ds\,C^{-1}(ds).
\end{equation}
The scalar form $\mathcal Q$ on $H_0^1(\Om)$ has finite negative index.
Its kernel is isomorphic to that of the linearized problem
at $(u,v)$. If the solution is nondegenerate, then
$m_{\rm rel}(u,v)=n_-(\mathcal Q)$.
\end{lemma}
\begin{proof}
Since $c\geq0$, the Dirichlet problem $Cz=ds$ has a unique weak
solution. Substituting $f=(s+t)/\sqrt2$ and $g=(s-t)/\sqrt2$
in~\eqref{eq:relative-quadratic-form} and completing the square in $t$
gives~\eqref{eq:relative-square-completion}.
The compact embedding $H_0^1(\Om)\hookrightarrow L^2(\Om)$ makes
$\mathcal Q$ a compact perturbation of the Dirichlet form, so it has
finite negative index. For $s$ in its kernel, set $t=-C^{-1}(ds)$.
Then $f=(s+t)/\sqrt2$, $g=(s-t)/\sqrt2$ solve
$-\Delta f=pv^{p-1}g$, $-\Delta g=qu^{q-1}f$ with zero boundary values.
Conversely, adding and subtracting these equations gives $s$ in the
kernel of $\mathcal Q$ and $t=-C^{-1}(ds)$.

To compute the limit in~\eqref{eq:relative-index-convention}, equip
$H_0^1(\Omega)$ with its Dirichlet inner product
$\langle f,g\rangle_D=\int_\Omega\nabla f\cdot\nabla g$.
Let $T_b h$ solve $-\Delta(T_bh)=bh$, with zero boundary
values, for $b=c,d$. These are compact symmetric operators and $T_c\geq0$.
The operator representing $\mathcal Q$ in this inner product is
\[
 F=\mathrm{Id}-T_c+T_d(\mathrm{Id}+T_c)^{-1}T_d.
\]
Let $\Pi_n$ denote the orthogonal projection onto $X_n$.
Completing
the square in $X_n^2$ and extending the finite Schur form by the identity
on $X_n^\perp$ gives
\[
 F_n=\mathrm{Id}-\Pi_nT_c\Pi_n+
 \Pi_nT_d\Pi_n(\mathrm{Id}+\Pi_nT_c\Pi_n)^{-1}\Pi_nT_d\Pi_n,
 \qquad n_-(\mathfrak h|_{X_n^2})-n=n_-(F_n).
\]
Compactness gives $F_n\to F$ in operator norm. The inverses in this
formula have norm at most one. If the solution is nondegenerate, then
$F$ is an invertible compact perturbation of the identity. The min--max
principle therefore gives $n_-(F_n)=n_-(F)=n_-(\mathcal Q)$ for large $n$.
This proves
\begin{equation}\label{eq:relative-schur-index}
 m_{\rm rel}(u,v)=n_-(\mathcal Q)
       \qquad\text{if the solution is nondegenerate}.
\end{equation}
The same proof applies to projections onto the spans of any complete
orthonormal basis of $H_0^1(\Om)$ with its Dirichlet inner product.

\end{proof}

For the index of ground states in Hamiltonian systems see
\cite[Remark~5.19]{BMT2014}. We give a proof using the Green quotient
of Section~\ref{sec:all-paths-energy}. It also applies when the linearized
problem has a nontrivial kernel.

\begin{proof}[Proof of Theorem~\ref{thm:relative-index-main}\textup{(i)}]
Put $a=qu^{q-1}$, $b=pv^{p-1}$ and $T=(-\Delta_D)^{-1}$.
By \eqref{eq:least-energy-quotient-identity}, the source $f=v^p$
attains the Green quotient \eqref{eq:green-variational-quotient}.
Let $h$ be bounded and compactly supported in $\Omega$, with
$\int_\Omega vh=0$. Write $r=(p+1)/p$, $s=q+1$ and
$E=\int u^{q+1}=\int v^{p+1}$.
Twice differentiating
\[
 \frac1r\log\int_\Omega|f+th|^r
       -\frac1s\log\int_\Omega|u+tTh|^s
\]
at its minimum $t=0$ gives
\begin{equation}\label{eq:groundstate-weighted-stability}
 \frac1p\int_\Omega v^{1-p}h^2
       \ge q\int_\Omega u^{q-1}(Th)^2.
\end{equation}
Both first derivatives vanish since $\int u^qTh=\int vh=0$.
The support of $h$ lies in a compact subset of $\Omega$, where $v^p$
is bounded away from zero. This justifies the second derivative of
the first integral even though $v^{1-p}$ is singular at the boundary.

On real $L^2(\Omega)$ define the compact operator
\[
 B=\sqrt a\,T\sqrt b,\qquad
 e_v=E^{-1/2}v^{(p+1)/2},\qquad
 e_u=E^{-1/2}u^{(q+1)/2}.
\]
Both $e_v$ and $e_u$ have norm one. Substituting $h=\sqrt b\,\psi$
in \eqref{eq:groundstate-weighted-stability} yields
$\|B\psi\|_2\le\|\psi\|_2$ for compactly supported bounded
$\psi\perp e_v$. For general $\psi\perp e_v$, take compactly supported
bounded approximations and enforce orthogonality by subtracting a
multiple of a fixed test function having nonzero inner product with $e_v$.
The equations also give
\[
 Be_v=\sqrt{pq}\,e_u,\qquad B^*e_u=\sqrt{pq}\,e_v.
\]
Thus $pq$ is a simple eigenvalue of $B^*B$. Its restriction to
$e_v^\perp$ is bounded above by the identity, so there are no
other eigenvalues greater than one.

To relate this eigenvalue to $n_-(\mathcal Q)$, multiply $a,b$
by $\tau\in[0,1]$. Completing the square in
\[
 \mathfrak h_\tau(f,g)=2\int\nabla f\cdot\nabla g
                         -\tau\int(af^2+bg^2)
\]
gives
\[
 \mathcal Q_\tau(s)=\int(|\nabla s|^2-\tau cs^2)
       +\tau^2\int ds\,(-\Delta_D+\tau c)^{-1}(ds),
 \qquad c=(a+b)/2,\quad d=(a-b)/2.
\]
In the Dirichlet inner product its operator is
\[
 F_\tau=\mathrm{Id}-\tau T_c+
          \tau^2T_d(\mathrm{Id}+\tau T_c)^{-1}T_d,
\]
a continuously differentiable family of symmetric compact
perturbations of the identity. For $\tau>0$, elements of its kernel
correspond to pairs satisfying $-\Delta f=\tau bg$, $-\Delta g=\tau af$
with zero boundary values. Setting $\psi=\sqrt b\,g$ gives
$B^*B\psi=\tau^{-2}\psi$.
Conversely, an eigenvector $\psi$ with eigenvalue $\tau^{-2}$ gives
$f=\tau T(\sqrt b\,\psi)$ and $g=\tau T(af)$, for which $\sqrt b\,g=\psi$.

Thus zero is an eigenvalue for just one $\tau\in(0,1)$,
$\tau_0=(pq)^{-1/2}$, and the kernel there is one-dimensional.
At each $\tau$ with a nontrivial kernel, for a nonzero element corresponding
to $(f,g)$, differentiation after eliminating the negative variable
gives the crossing form
\begin{equation}\label{eq:groundstate-negative-crossing}
 \langle F'_\tau s,s\rangle_D=-\int(af^2+bg^2)<0.
\end{equation}
The derivatives of the eliminated variable make no contribution,
since $(f,g)$ annihilates the full bilinear form at that parameter.
Split the energy space into the finite-dimensional kernel and its
orthogonal complement. Eliminating the invertible complementary block
leaves a finite matrix whose derivative on the kernel
is \eqref{eq:groundstate-negative-crossing}. Each zero therefore
crosses from positive to negative. Since $F_0=\mathrm{Id}$, the strict negative
index is one on $(\tau_0,1)$.

There may be a kernel at $\tau=1$. The same finite-dimensional
elimination shows that its small eigenvalues are positive immediately
to the left of $1$, because the crossing form is negative definite.
The already negative eigenvalue remains in the invertible complement.
Hence $n_-(\mathcal Q_1)=1$, even at a degenerate endpoint.
If the kernel is zero, \eqref{eq:relative-schur-index} identifies this
number with $m_{\rm rel}$.
\end{proof}

\begin{proof}[Proof of Theorem~\ref{thm:relative-index-main}\textup{(ii)}]
Let $J$ be the smallest closed interval containing $I$ and $1$.
We carry out the construction on $J$ and restrict it to $I$.
For fixed sufficiently large $p$, Corollary~\ref{cor:unique-reduced-zero}
gives a continuous family of solutions on $J$, all nondegenerate by
Theorem~\ref{thm:constructed-nondegenerate}.
Write $c_\kappa,d_\kappa,C_\kappa$ and $\mathcal Q_\kappa$ for $c,d,C$
and $\mathcal Q$ along this family. At fixed $p$ the exponents stay in
a compact subset of $(1,\infty)$. Since $(r,x)\mapsto x^{r-1}$ is
continuous there for bounded $x\ge0$, $c_\kappa$ and $d_\kappa$ vary
continuously in $L^\infty(\Om)$. The resolvent identity gives
\[
 C_\kappa^{-1}-C_{\kappa_0}^{-1}
 =C_\kappa^{-1}(c_{\kappa_0}-c_\kappa)C_{\kappa_0}^{-1}.
\]
Consequently the bounded perturbations
$-c_\kappa+d_\kappa C_\kappa^{-1}d_\kappa$ are continuous in operator
norm on $L^2(\Om)$. The min--max principle for the common Dirichlet form
domain implies continuity of each eigenvalue of $\mathcal Q_\kappa$.
The bound $\mathcal Q_\kappa(s)\geq\|\nabla s\|_2^2-
\sup_J\|c_\kappa\|_\infty\|s\|_2^2$ gives a uniform upper bound on
the number of negative eigenvalues for $\kappa\in J$ at this fixed $p$.
Since zero is never an eigenvalue, their negative count is constant on $J$.

At $\kappa=1$, testing the difference equation by $u-v$ gives $u=v=w_p$.
Thus $d=0$ and
\[
 \mathcal Q_1(s)=\int_\Om\bigl(|\nabla s|^2-pw_p^{p-1}s^2\bigr).
\]
Theorem~\ref{thm:construction} supplies the $k$ distinct concentration
points, the peak height $\sqrt e$, the scalar Liouville profile and
$p\int_\Om|\nabla w_p|^2\to8\pi e k$. Hence this is the scalar
$k$-peak family to which \cite[Theorem~1.1]{ILY} applies. Its
Kirchhoff--Routh function, defined in equation~(1.2) of that reference,
is exactly $\Ph$ with the present Green-function convention.
The scalar theorem gives $n_-(\mathcal Q_1)=k+n_-(D^2\Ph(\x^*))$.
Constancy on $J$ and~\eqref{eq:relative-schur-index} prove the result.
\end{proof}

For the branches of Theorem~\ref{thm:construction},
$P_{p,q}E\to8\pi e k$ uniformly on each compact ratio interval.
By Theorem~\ref{thm:general-energy-main}, a branch can contain
least-energy solutions for arbitrarily large $p$ only if $k=1$ and the
limiting point is a global Robin minimum. For every other branch the
energy is strictly above $E_{\min}$ for all sufficiently large $p$,
uniformly on that interval. On a smooth domain, if a branch contains
least-energy solutions for arbitrarily large $p$, the two index
formulas in Theorem~\ref{thm:relative-index-main} give
\[
 1=k+n_-(D^2\Ph(\x^*)).
\]
Thus $k=1$ and $D^2R(\xi_1^*)$ is positive definite by nondegeneracy.

\appendix

\section{Local matching on a common scale}
\label{sec:necessary}
We determine the limit of $q_n/p_n$ from the masses of the two sources
on a common scale.

\begin{assumption}
\label{def:simple-bubble}
Let $p_n,q_n\to\infty$ and let $(u_n,v_n)$ solve~\eqref{eq:LE}.
Suppose $\xi_n\to\xi\in\Om$, $\delta_n>0,\delta_n\to0$, and $A_n,B_n>0$ satisfy
\begin{equation}\label{eq:necessary-prefactors}
 \delta_n^2q_nB_n^{p_n}/A_n=1,\qquad
 \delta_n^2p_nA_n^{q_n}/B_n=1.
\end{equation}
For a fixed $\rho>0$ with $B_{2\rho}(\xi_n)\Subset\Om$, set
\begin{equation}\label{eq:necessary-rescalings}
 U_n(y)=q_n\left(\frac{u_n(\xi_n+\delta_ny)}{A_n}-1\right),\qquad
 V_n(y)=p_n\left(\frac{v_n(\xi_n+\delta_ny)}{B_n}-1\right).
\end{equation}
Suppose the following conditions hold.
\begin{enumerate}[label=(\roman*)]
\item $(U_n,V_n)$ converges in $C^2_{\mathrm{loc}}(\R^2)$ to a pair
$(U,V)$.
\item The rescaled sources $f_n=(1+V_n/p_n)^{p_n}$ and $g_n=(1+U_n/q_n)^{q_n}$
satisfy
\begin{equation}\label{eq:log-tightness}
 \lim_{R\to\infty}\limsup_{n\to\infty}
 \int_{R<|y|<\rho/\delta_n}(f_n+g_n)\dd y=0.
\end{equation}
\item The circle averages of $u_n/A_n$ and $v_n/B_n$ tend to zero,
\begin{equation}\label{eq:outer-background}
 h_n^u:=\frac1{2\pi\rho A_n}\int_{\partial B_\rho(\xi_n)}u_n\,dS\longrightarrow0,
 \qquad
 h_n^v:=\frac1{2\pi\rho B_n}\int_{\partial B_\rho(\xi_n)}v_n\,dS\longrightarrow0.
\end{equation}
\end{enumerate}
Condition (ii) requires only the unweighted masses, and (iii) allows
any rate of decay of the averages.
\end{assumption}

One may take $B_n=v_n(\xi_n)$ at a local maximum of $v_n$ and determine
$A_n,\delta_n$ from~\eqref{eq:necessary-prefactors}. Then $V_n(0)=0$.
The limiting masses are invariant under translations and common dilations.

\begin{theorem}\label{thm:necessary}
Under Assumption~\ref{def:simple-bubble}, the ratio $q_n/p_n$ converges
to some $\kappa\in(0,\infty)$. The limit $(U,V)$ is a finite-mass
solution of~\eqref{eq:entire-intro} with
\begin{equation}\label{eq:necessary-masses}
 \frac1{2\pi}\int_{\R^2}e^V=2(1+\kappa),\qquad
 \frac1{2\pi}\int_{\R^2}e^U=2(1+\kappa^{-1}).
\end{equation}
The scale and the two amplitudes satisfy
\begin{equation}\label{eq:necessary-limits}
 \frac1{p_n}\log\frac1{\delta_n}\longrightarrow\lambda_\kappa,
 \qquad A_n\longrightarrow A_\kappa,\qquad B_n\longrightarrow B_\kappa.
\end{equation}
In particular, $u_n(\xi_n)\to A_\kappa$ and $v_n(\xi_n)\to B_\kappa$.
The limiting components satisfy $U=V$ if and only if $\kappa=1$.
If, in addition, there is a constant $C$ independent of $n$ such that
\begin{equation}\label{eq:necessary-relative-height}
 \sup_{B_\rho(\xi_n)}
       \left(\frac{u_n}{A_n}+\frac{v_n}{B_n}\right)\leq C,
\end{equation}
then the local energies satisfy
\begin{equation}\label{eq:necessary-energy}
 p_n\int_{B_\rho(\xi_n)}v_n^{p_n+1}\dd x\longrightarrow2\pi e b_\kappa,
 \qquad
 p_n\int_{B_\rho(\xi_n)}u_n^{q_n+1}\dd x\longrightarrow2\pi e b_\kappa.
\end{equation}
\end{theorem}
\begin{proof}
By the choice of scale, $-\Delta U_n=f_n$ and $-\Delta V_n=g_n$.
Local convergence and tightness imply
$a_n=(2\pi)^{-1}\int_{B_{\rho/\delta_n}}f_n\to a$ and
$b_n=(2\pi)^{-1}\int_{B_{\rho/\delta_n}}g_n\to b$,
where $2\pi a$ and $2\pi b$ are the positive finite integrals of
$e^V$ and $e^U$, respectively.
Theorem~\ref{thm:known-entire} gives $a,b>2$ and $ab=2(a+b)$.

Set $L_n=\log(1/\delta_n)$. Splitting into $B_1$,
$B_R\setminus B_1$ and the remaining annulus gives
\begin{equation}\label{eq:log-moment-over-L}
 \frac1{L_n}\int_{B_{\rho/\delta_n}}
       |\log|y||\,(f_n+g_n)\,dy\longrightarrow0.
\end{equation}
On $B_1$ the sources are uniformly bounded and $|\log|y||$ is integrable.
On the middle annulus the integral is $O(\log R)$. On the outer annulus
$\log|y|\le2L_n$, so (ii) applies after first letting $n\to\infty$ and
then $R\to\infty$. The Green representation at the center of the disk gives
\begin{equation}\label{eq:necessary-green}
 q_n+U_n(0)=q_nh_n^u+a_n(L_n+\log\rho)
       -\frac1{2\pi}\int_{B_{\rho/\delta_n}}\log|y|f_n(y)\,dy.
\end{equation}
Moving the boundary term to the left gives
$(q_n/L_n)(1-h_n^u)=a_n+o(1)$, and similarly for $p_n$.
Since both relative averages vanish,
\begin{equation}\label{eq:necessary-linear-matching}
 q_n=a_nL_n+o(L_n),\qquad p_n=b_nL_n+o(L_n).
\end{equation}
Thus $q_n/p_n\to\kappa=a/b$ and $L_n/p_n\to1/b$.
The mass identity gives~\eqref{eq:necessary-masses}.
Taking logarithms in the two normalization equations and solving gives
\begin{align}
 \log A_n&=\frac{2(p_n+1)L_n-p_n\log p_n-\log q_n}{p_nq_n-1},
       \label{eq:necessary-logA}\\
 \log B_n&=\frac{2(q_n+1)L_n-q_n\log q_n-\log p_n}{p_nq_n-1}.
       \label{eq:necessary-logB}
\end{align}
Their limits are $1/(1+\kappa)$ and $\kappa/(1+\kappa)$.
Local convergence at $y=0$ gives the limits of $u_n(\xi_n)$ and $v_n(\xi_n)$.
Equal components have equal masses. Conversely, when $\kappa=1$ both
masses are $8\pi$, so uniqueness up to translation and dilation identifies
$(U,V)$ with a common translate and dilation of $(W,W)$.

Under~\eqref{eq:necessary-relative-height}, changing variables gives
\[
 p_n\int v_n^{p_n+1}
 =\frac{p_n}{q_n}A_nB_n\int(1+V_n/p_n)f_n,\qquad
 p_n\int u_n^{q_n+1}
 =A_nB_n\int(1+U_n/q_n)g_n,
\]
with integration over $B_\rho(\xi_n)$ on the left and $B_{\rho/\delta_n}$
on the right. The factors multiplying $f_n$ and $g_n$ are nonnegative,
uniformly bounded and converge locally to one. The tightness in (ii)
then gives~\eqref{eq:necessary-energy}.
\end{proof}

\begin{lemma}
\label{lem:energy-boundary-average}
Let $(u_n,v_n)$ be positive solutions of~\eqref{eq:LE} with
$p_n,q_n\to\infty$. Put $P_n=2p_nq_n/(p_n+q_n)$ and suppose
\[
 P_n\int_\Om v_n^{p_n+1}\dd x
 =P_n\int_\Om u_n^{q_n+1}\dd x\leq C.
\]
Then
\[
 P_n\int_\Om v_n^{p_n}\dd x\leq C+o(1),\qquad
 P_n\int_\Om u_n^{q_n}\dd x\leq C+o(1).
\]
For fixed $\rho$ and centers in a compact subset of
$\{\xi:\overline B_\rho(\xi)\subset\Omega\}$, the circle averages satisfy
\[
 \frac1{2\pi\rho}\int_{\partial B_\rho(\xi_n)}u_n\,dS\leq\frac{C_\rho}{P_n},\qquad
 \frac1{2\pi\rho}\int_{\partial B_\rho(\xi_n)}v_n\,dS\leq\frac{C_\rho}{P_n}.
\]
Thus~\eqref{eq:outer-background} holds if $P_nA_n\to\infty$ and
$P_nB_n\to\infty$, in particular if both amplitudes are bounded below
by a positive constant.
\end{lemma}
\begin{proof}
H\"older's inequality and $P_n\le2p_n$ give
$P_n\int v_n^{p_n}\le
C^{p_n/(p_n+1)}(P_n|\Omega|)^{1/(p_n+1)}=C+o(1)$. Use $P_n\le2q_n$ for the other component.
For $D>\operatorname{diam}\Omega$, Green comparison gives
$0\le G(x,z)\le(2\pi)^{-1}\log(D/|x-z|)$.
The circle average of $\log|x-z|$ is
$\log\max\{\rho,|z-\xi_n|\}$, so
the average of $G(\cdot,z)$ on the same circle is at most
$(2\pi)^{-1}\log(D/\rho)$, uniformly in $z$. Averaging the two Green
representations and applying the source bounds gives the result.
\end{proof}

In the rescaled equations the source masses carry the factors $q_n/A_n$ and
$p_n/B_n$. The energy estimate controls the masses multiplied by $P_n$.
On the disk the energy can stay bounded after normalization while one
source has asymptotically all its mass outside every fixed rescaled ball.

\begingroup
\section{Radial profiles as the exponent ratio tends to zero or infinity}
\label{sec:endpoint-profiles}
As $\kappa\to\infty$, the mass of $e^{V_{s_\kappa}}$ diverges. We
determine how much of this mass lies beyond a given radius.

\begin{proposition}
\label{prop:profile-endpoints}
Let $s_*>0$ be the endpoint of the finite-mass initial-value interval
in Proposition~\ref{prop:sc-interval}. As $\kappa\to\infty$,
$s_\kappa\to-s_*$ and $(U_{s_\kappa},V_{s_\kappa})$ converges in
$C^2_{\mathrm{loc}}(\R^2)$ to the regular radial solution
$(U_-,V_-)=(U_{-s_*},V_{-s_*})$. This solution satisfies
\begin{equation}\label{eq:endpoint-masses}
 \int_0^\infty r e^{U_-}\dd r=2,\qquad
 \int_0^\infty r e^{V_-}\dd r=\infty.
\end{equation}
There are constants $\gamma_-,c_-$ such that, for every $N>0$,
\begin{align}
 V_-(r)&=-2\log r+\log4+O(r^{-N}),\label{eq:endpoint-V}\\
 U_-(r)&=-2(\log r)^2+\gamma_-\log r+c_-+O(r^{-N})
 \qquad(r\to\infty).\label{eq:endpoint-U}
\end{align}
For the finite-mass profiles, the constants in
\eqref{eq:entire-tail-u}--\eqref{eq:entire-tail-v} obey
\begin{equation}\label{eq:endpoint-tail-constants}
 d(s_\kappa)=\log4+O(\kappa^{-1}),\qquad
 c(s_\kappa)=\kappa^2+O(\kappa)
 \qquad(\kappa\to\infty).
\end{equation}
With $m_\kappa=2/\kappa$, for every fixed $x>0$,
\begin{equation}\label{eq:endpoint-mass-distribution}
 \frac1{a_\kappa}
 \int_{\exp(x/m_\kappa)}^\infty r e^{V_{s_\kappa}(r)}\dd r
 \longrightarrow e^{-x}.
\end{equation}
For $\kappa\to0$, interchange the components and dilate both to restore
the normalization $V(0)=0$.
\end{proposition}
\begin{proof}
The endpoint initial values and local convergence follow from
Proposition~\ref{prop:sc-interval}. Set
$u(t)=U_-(e^t)+2t$, $v(t)=V_-(e^t)+2t$. Then
$u''=-e^v$, $v''=-e^u$ and $u'v'+e^u+e^v=4$.
The endpoint masses give $v'>0$, $v'\to0$ and $u'\to-\infty$.
Thus $u(t)\le-Mt+C_M$ for every $M>0$ at large $t$, and
$v'(t)=\int_t^\infty e^{u(\tau)}\,d\tau$ decays faster than any
fixed exponential. In particular $v$ has a finite limit $d_-$, with
$v=d_-+O(e^{-Mt})$ for every $M>0$. Since $u''=-e^v$, we have
$u'=-e^{d_-}t+O(1)$. Taking the limit in the first integral gives
$e^{d_-}=4$. Integrating $u''=-4+O(e^{-Mt})$ and returning to $r=e^t$
gives~\eqref{eq:endpoint-V}--\eqref{eq:endpoint-U}.

For $\kappa\ge1$, shooting gives $U_{s_\kappa}\le W$ and bounded
$s_\kappa$. Hence the constant
$d_\kappa=d(s_\kappa)=\int_0^\infty r\log r\,e^{U_{s_\kappa}}\,dr$
is uniformly bounded and converges by dominated convergence to
$\log4$. With $m_\kappa=2/\kappa$, the radial representation is
\begin{equation}\label{eq:V-tail-uniform-endpoint}
 V_{s_\kappa}(r)=-(2+m_\kappa)\log r+d_\kappa-I_\kappa(r),
 \qquad
 I_\kappa(r)=\int_r^\infty t\log(t/r)e^{U_{s_\kappa}(t)}\,dt.
\end{equation}
Here $0\le I_\kappa(r)\le Cr^{-2}$ for $r\ge1$, uniformly.
Integrating $r e^{V_{s_\kappa}}$ and $r\log r\,e^{V_{s_\kappa}}$ gives
\[
 a_\kappa=\frac{e^{d_\kappa}}{m_\kappa}+O(1),\qquad
 c(s_\kappa)=\frac{e^{d_\kappa}}{m_\kappa^2}+O(1).
\]
On $(1,\infty)$ the errors are bounded by the integral of
$Cr^{-3-m_\kappa}(1+\log r)$. The initial values and the integrals on
$(0,1)$ are uniformly bounded. Since
$a_\kappa=2+4/m_\kappa$, this proves
\eqref{eq:endpoint-tail-constants}. The same estimate gives, for $R\ge1$,
\begin{equation}\label{eq:endpoint-tail-mass-uniform}
 \int_R^\infty r e^{V_{s_\kappa}(r)}\,dr
 =\frac{e^{d_\kappa}}{m_\kappa}R^{-m_\kappa}
       +O(R^{-2-m_\kappa}).
\end{equation}
Taking $R=\exp(x/m_\kappa)$ proves the mass-distribution formula.
The symmetry~\eqref{eq:sc-swap} gives the assertion for $\kappa\to0$.
\end{proof}

\section{Peak heights on the disk for noncomparable exponents}
\label{sec:disk-all-paths}
\subsection{The disk solution and its energy}

\begin{proposition}
\label{prop:disk-radial-all-exponents}
\label{lem:disk-all-positive-symmetry}
For every $p,q\geq2$, the problem
\begin{equation}\label{eq:disk-power-system}
 \begin{cases}
 -\Delta u=v^p,\quad -\Delta v=u^q&\text{in }B_1,\\
 u,v>0&\text{in }B_1,\\
 u=v=0&\text{on }\partial B_1
 \end{cases}
\end{equation}
has exactly one positive classical solution. It is radial, strictly
decreasing in $0<r<1$, and has least energy.
\end{proposition}
\begin{proof}
Proposition~\ref{prop:least-energy-all-exponents} gives a positive
least-energy solution. Every positive solution is radial by the
cooperative moving-plane theorem~\cite{Troy}, and the radial solution
is unique by~\cite[Theorem~1(i)]{KormanShi}. Since
$-ru'(r)=\int_0^r tv(t)^p\,dt>0$ for $r>0$, $u$ decreases strictly.
The same identity with $u,v$ and $p,q$ exchanged applies to $v$.
\end{proof}

Write
\[
 \begin{gathered}
 M=u(0),\qquad N=v(0),\qquad
 a=\int_0^1rv^p\,dr,\qquad b=\int_0^1ru^q\,dr,\\
 P=\frac{2pq}{p+q},\qquad m=\min\{p,q\}.
 \end{gathered}
\]
By~\eqref{eq:intro-common-energy}, $E=\int_{B_1}u^{q+1}=\int_{B_1}v^{p+1}$.

\begin{corollary}
\label{prop:disk-all-path-energy}
\label{prop:disk-source-concentration}
Along every sequence $p,q\to\infty$,
\begin{equation}\label{eq:disk-all-path-energy}
 PE=8\pi e+O\left(\frac{\log m}{m}\right),\qquad
 Pu^{q+1}\,dx\rightharpoonup8\pi e\delta_0,\qquad
 Pv^{p+1}\,dx\rightharpoonup8\pi e\delta_0.
\end{equation}
The normalized source measures satisfy
\begin{equation}\label{eq:disk-source-probabilities}
 \frac{v^p\,dx}{\int_{B_1}v^p}\rightharpoonup\delta_0,
 \qquad
 \frac{u^q\,dx}{\int_{B_1}u^q}\rightharpoonup\delta_0,
\end{equation}
and, for every fixed $0<\rho<1$,
\begin{equation}\label{eq:disk-own-mass-green}
 \frac{u(r)}a\longrightarrow\log\frac1r,\qquad
 \frac{v(r)}b\longrightarrow\log\frac1r
 \quad\text{in }C^1([\rho,1]).
\end{equation}
At the endpoint $q/p\to\infty$,
\begin{equation}\label{eq:disk-endpoint-energy}
 pE\longrightarrow4\pi e,\qquad
 pa\longrightarrow2,\qquad pb\longrightarrow2e,
 \qquad M\longrightarrow1.
\end{equation}
The analogous conclusions hold after exchanging the components.
\end{corollary}
\begin{proof}
The energy estimate is Proposition~\ref{prop:least-energy-all-exponents}.
By Propositions~\ref{prop:common-concentration-all-paths}
and~\ref{prop:all-path-source-robin}, every subsequence has a further
subsequence with a single concentration point. Radial symmetry places
that point at the origin, so the measures converge along the full sequence.
The radial flux formulas then give~\eqref{eq:disk-own-mass-green}.
At $q/p\to\infty$, use
Corollary~\ref{cor:general-domain-endpoint-source-coefficients} and
Proposition~\ref{prop:pde-energy-maximum-growth}, noting that
$\int_{B_1}v^p=2\pi a$ and $\int_{B_1}u^q=2\pi b$.
\end{proof}

\subsection{The sharp boundedness criterion}

\begin{proposition}\label{cor:disk-bounded-peak-criterion}
There are absolute constants $0<c<C$ such that, for $q\geq p\geq2$,
\begin{equation}\label{eq:disk-uniform-maximum-bounds}
 1<M\leq C,\qquad
 c\left(1+\frac{\log q}{p}\right)
 \leq N\leq C\left(1+\frac{\log q}{p}\right).
\end{equation}
Consequently, along any sequence $p_n,q_n\to\infty$, both maxima
remain bounded if and only if
$\log\max\{p_n,q_n\}=O(\min\{p_n,q_n\})$.
For every sequence $p_n,q_n\to\infty$ and every $0<\rho<1$,
\begin{equation}\label{eq:disk-all-path-outer-vanishing}
 \|u\|_{C^2(\overline B_1\setminus B_\rho)}+
 \|v\|_{C^2(\overline B_1\setminus B_\rho)}
 \leq\frac{C_\rho}{m}.
\end{equation}
\end{proposition}
\begin{proof}
The energy bound gives $pE\leq C$ when $q\geq p\geq2$.
Proposition~\ref{prop:pde-energy-maximum-growth} therefore proves
both upper bounds in~\eqref{eq:disk-uniform-maximum-bounds}.
The radial Green formulas give
$M\leq N^p/4$ and $N\leq M^q/4$, hence
\begin{equation}\label{eq:disk-elementary-peak-lower}
 M\geq4^{(p+1)/(pq-1)}>1,\qquad
 N\geq4^{(q+1)/(pq-1)}>1.
\end{equation}

For the lower bound on $N$, suppose $-\Delta w=f(r)\geq0$,
$w(1)=0$, and $f$ is decreasing. Then
$F(r)=\int_0^r tf(t)\,dt$ satisfies $2F(r)\geq r^2f(r)$.
Thus $F(r)/r^2$ decreases and
$w(r)\leq F(r)(1-r^2)/(2r^2)$. Since $w'=-F/r$,
$(w/(1-r^2))'\leq0$. Apply this to $u$ and $v$. For
$\theta_\varepsilon=(1-\varepsilon^2)/(1-\varepsilon^2/4)$,
comparison of $B_{\varepsilon/2}$ with $B_1\setminus B_\varepsilon$
gives
\begin{equation}\label{eq:disk-source-tail-u}
 \frac{\int_{B_1\setminus B_\varepsilon}u^q}
      {\int_{B_1}u^q}
 \leq\frac4{\varepsilon^2}\theta_\varepsilon^q.
\end{equation}
Choose $\varepsilon^2=8\log q/q$ for large $q$.
As $\log\theta_\varepsilon\leq-3\varepsilon^2/4$, the right-hand
side is at most $q^{-5}/(2\log q)$. Substituting this bound in $N=\int_0^1r\log(1/r)u^q\,dr$ gives
\begin{equation}\label{eq:disk-moment-growth}
 \frac Nb\geq\left(\frac12-o(1)\right)\log q,
 \qquad
 \frac Ma\geq\left(\frac12-o(1)\right)\log p,
\end{equation}
where the second bound follows by exchange of the components.
Also $v(r)\leq b\log(1/r)$, so
\[
 M=\int_0^1r\log(1/r)v^p\,dr
 \leq b^p\frac{\Gamma(p+2)}{2^{p+2}}.
\]
By~\eqref{eq:disk-elementary-peak-lower} and Stirling's formula,
\[
 b\geq\left(\frac{2^{p+2}}{\Gamma(p+2)}\right)^{1/p}
 \geq\frac{c_0}{p}\qquad(p\geq2).
\]
Combining this with~\eqref{eq:disk-moment-growth} and $N>1$ gives the
lower bound for large $q$. Decreasing $c$ covers the remaining $q$.
Exchanging the components proves the equivalence in the statement.

Finally, H\"older's inequality and $E\leq C/m$ give
$\int u^q+\int v^p\leq C/m$. Radial integration implies
$|u'(r)|\leq C/(mr)$ and $u(r)\leq(C/m)\log(1/r)$, and similarly
for $v$. Monotonicity gives
$u(\rho)^q\leq(\pi\rho^2)^{-1}\int u^q\leq C_\rho/m$,
with the analogous bound for $v^p$. The radial equations now
bound the second derivatives and prove
\eqref{eq:disk-all-path-outer-vanishing}.
\end{proof}

\subsection{Peak heights and the two source measures at the endpoint}

\begin{proposition}
\label{prop:disk-endpoint-actual-inner}
Suppose $p_n,q_n\to\infty$ and $q_n/p_n\to\infty$. For the disk
solutions write $M_n=u_n(0)$, $N_n=v_n(0)$,
$b_n=\int_0^1ru_n^{q_n}\,dr$ and $L_n=(\log q_n)/p_n$.
Then $M_n\to1$ and
\begin{equation}\label{eq:disk-endpoint-height-identity}
 \frac{2N_n}{p_nb_n}=L_n+\log N_n+O(p_n^{-1}).
\end{equation}
If $L_n\to L<\infty$, then $N_n\to H_L$, where $H_L\geq e$
is the unique solution of
\begin{equation}\label{eq:disk-endpoint-implicit-height}
 H_L/e-\log H_L=L.
\end{equation}
In particular $H_0=e$, whereas $H_L>e$ for $L>0$.
If $L_n\to\infty$, then
\begin{equation}\label{eq:disk-endpoint-unbounded-height}
 N_n/L_n\longrightarrow e.
\end{equation}

On the central scale
\begin{equation}\label{eq:disk-endpoint-central-normalization}
 \varepsilon_n^2=\frac{M_n}{q_nN_n^{p_n}},\qquad
 z_n(y)=q_n\left(\frac{u_n(\varepsilon_n y)}{M_n}-1\right),\qquad
 w_n(y)=p_n\left(\frac{v_n(\varepsilon_n y)}{N_n}-1\right),
\end{equation}
the normalized $u_n^{q_n}$ measures are tight, also after multiplication
by the absolute logarithm of the rescaled radius. For every fixed $R>0$,
\begin{equation}\label{eq:disk-endpoint-other-source-escape}
 \frac{\int_{B_{R\varepsilon_n}}v_n^{p_n}\,dx}
      {\int_{B_1}v_n^{p_n}\,dx}\longrightarrow0.
\end{equation}

\end{proposition}
\begin{proof}
The energy and peak estimates on the disk give
\begin{equation}\label{eq:disk-endpoint-inputs}
 M_n\to1,\quad p_na_n\to2,\quad p_nb_n\to2e,\quad
 p_nE_n\to4\pi e,\quad
 c(1+L_n)\leq N_n\leq C(1+L_n),
\end{equation}
where $a_n=\int_0^1rv_n^{p_n}\,dr$.
Since $E_n\leq2\pi N_na_n$, we also have $\liminf N_n\geq e$.
With $F_m$ as in~\eqref{eq:Fm}, put
\begin{equation}\label{eq:disk-endpoint-central-tau}
 \tau_n=\frac{p_nM_n^{q_n+1}}{q_nN_n^{p_n+1}}.
\end{equation}
Extend $u_n,v_n$ beyond $r=1$ by their negative logarithmic
continuations. The normalized pair is then a global regular radial
solution of
\begin{equation}\label{eq:disk-endpoint-normalized-ode}
 -\Delta z_n=F_{p_n}(w_n),\qquad
 -\Delta w_n=\tau_nF_{q_n}(z_n),\qquad z_n(0)=w_n(0)=0.
\end{equation}
At $R_n=\varepsilon_n^{-1}\to\infty$ the components equal
$-q_n,-p_n$ and both sources vanish thereafter. Their total fluxes are
\begin{equation}\label{eq:disk-endpoint-normalized-fluxes}
 A_n:=\int_0^\infty rF_{p_n}(w_n)\,dr
     =\frac{q_na_n}{M_n}\longrightarrow\infty,\qquad
 B_n:=\tau_n\int_0^\infty rF_{q_n}(z_n)\,dr
     =\frac{p_nb_n}{N_n},
\end{equation}
with $\limsup B_n\leq2$.

Because $w_n\leq0$, radial integration gives $z_n\geq-r^2/4$.
Hence
\[
 J_n:=\int_0^\infty rF_{q_n}(z_n)\,dr
 \geq\int_0^{2\sqrt{q_n}}
      r\left(1-\frac{r^2}{4q_n}\right)^{q_n}\,dr
 =\frac{2q_n}{q_n+1}.
\]
Thus $\tau_n=B_n/J_n$ is bounded. On any subsequence with
$\tau_n\to\tau\geq0$, the bounds
$-r^2/4\leq z_n\leq0$ and $-Cr^2/4\leq w_n\leq0$
and the radial integral equations give
\begin{equation}\label{eq:disk-endpoint-local-auxiliary-limit}
 (z_n,w_n)\to(z,w)\quad\text{in }C^2_{\rm loc},\qquad
 -\Delta z=e^w,\quad-\Delta w=\tau e^z,\qquad z(0)=w(0)=0.
\end{equation}
Fatou's lemma gives $\tau\int_0^\infty r e^z\,dr\le2$ when $\tau>0$. If $\tau=0$,
then $w=0$, $z=-r^2/4$. If $\tau>0$, the flux bound gives
$w(r)\geq w(1)-2\log r$ for $r\geq1$.
In either case the $z$-flux $\int_0^rte^{w(t)}\,dt$ tends to infinity.

Choose a fixed $R$ where $-Rz'(R)>4$. Local convergence and
monotonicity of the flux imply
$z_n(r)\leq C_R-3\log r$ for $r\geq R$ and all sufficiently
large $n$ on this subsequence. Since $F_{q_n}(z_n)\leq e^{z_n}$,
this bounds $r(1+|\log r|)F_{q_n}(z_n)$ by an integrable function
on the whole half-line. Near zero use $F_{q_n}(z_n)\leq1$.
Dominated convergence gives
\begin{equation}\label{eq:disk-endpoint-JK-limits}
 J_n\longrightarrow\int_0^\infty re^z\,dr>0,
 \qquad K_n:=\int_0^\infty r\log r\,F_{q_n}(z_n)\,dr
       \longrightarrow\int_0^\infty r\log r\,e^z\,dr.
\end{equation}
Every subsequence has a further subsequence on which $\tau_n$ converges.
Hence the bounds $0<c\leq J_n\leq C$ and $|K_n|\leq C$ hold along the
original sequence, and $K_n/J_n=O(1)$. The same argument with the
$r^{-3}$ bound gives tightness with the logarithmic weight as well.

The radial formula at $R_n$ gives the exact identity
$p_n=B_n\log R_n-\tau_nK_n$. Using $B_n=\tau_nJ_n$ and
$2\log R_n=\log q_n+p_n\log N_n-\log M_n$, we obtain
\begin{equation}\label{eq:disk-endpoint-exact-height-identity}
 \frac{2N_n}{p_nb_n}
 =L_n+\log N_n-\frac{\log M_n}{p_n}-\frac{2K_n}{p_nJ_n}.
\end{equation}
This proves~\eqref{eq:disk-endpoint-height-identity}. For finite
$L$, the bounds in~\eqref{eq:disk-endpoint-inputs} make $N_n$
bounded, and every subsequential limit $H\geq e$ satisfies $H/e-\log H=L$.
The left side is strictly increasing for $H>e$ and is zero at $e$,
so the limit is unique. If $L_n\to\infty$, those bounds instead
give $cL_n\leq N_n\leq CL_n$ and $\log N_n=o(L_n)$.
Divide~\eqref{eq:disk-endpoint-height-identity} by $L_n$ and use
$p_nb_n\to2e$ to obtain~\eqref{eq:disk-endpoint-unbounded-height}.
The fraction in~\eqref{eq:disk-endpoint-other-source-escape}
equals
$A_n^{-1}\int_0^RrF_{p_n}(w_n)\,dr\leq R^2/(2A_n)$,
which tends to zero by~\eqref{eq:disk-endpoint-normalized-fluxes}.
\end{proof}

For $q=p^2$ the two peak heights tend to $1$ and $e$. Given any $H>e$,
choosing $q=\exp[p(H/e-\log H)]$ gives $(M,N)\to(1,H)$.
For $q=\exp(p^2)$ we have $M\to1$ and $N/p\to e$.
In all three cases the energy concentrates at the origin and $PE\to8\pi e$.

\subsection*{Code availability}
The Lean 4 formalization accompanying this paper is available at \url{https://github.com/kfkeyan2026/planar-lane-emden-lean/tree/015123e393d5014f7fa09592f4c03f8fdc50cf4d}. The repository contains the formalized statements and proofs, specifies the versions of Lean and the required libraries, and provides instructions for reproducing the verification.

\endgroup
\end{document}